\documentclass[reqno]{amsart}
\usepackage{etex}
\usepackage{amsfonts}
\usepackage{amscd}
\usepackage{amsbsy}
\usepackage{mathtools}
\usepackage{amsxtra}
\usepackage{amssymb}
\usepackage{xspace}
\usepackage{epsfig}
\usepackage{epic,eepic}
\usepackage{graphicx}
\usepackage[all]{xy}
\usepackage{xypic}
\usepackage{psfrag}
\usepackage{amsmath}
\usepackage{amsthm}
\usepackage{setspace}
\usepackage{hyperref}
\usepackage{url}
\usepackage{here}
\usepackage{multirow}
\usepackage{todonotes}
\usepackage{cleveref}
\usepackage{aliascnt}
\usepackage{comment}
\usepackage{nameref}
\crefformat{equation}{(#2#1#3)}

\AtBeginDocument{\renewcommand{\ref}[1]{\Cref{#1}}}

\usepackage{pgf,tikz}
\usetikzlibrary{matrix,arrows,calc}
\usetikzlibrary{positioning}
\usetikzlibrary{decorations.pathreplacing,decorations.markings,decorations.pathmorphing}
\usetikzlibrary{positioning,arrows,patterns}
\usetikzlibrary{cd}
\usetikzlibrary{intersections}
\tikzset{
	every loop/.style={very thick},
	comp/.style={circle,fill,black,,inner sep=0pt,minimum size=5pt},
	order bottom left/.style={pos=.05,left,font=\tiny},
	order top left/.style={pos=.9,left,font=\tiny},
	order bottom right/.style={pos=.05,right,font=\tiny},
	order top right/.style={pos=.9,right,font=\tiny},
	order node dis/.style={text width=.75cm},
	circled number/.style={circle, draw, inner sep=0pt, minimum size=12pt},
	below left with distance/.style={below left,text height=10pt},
    below right with distance/.style={below right,text height=10pt}
	}

\usepackage{pdfpages}
\usepackage[style=alphabetic,
            isbn=false,
            doi=false,
            url=false,
            backend=bibtex,
            maxnames=5,
            maxalphanames=5,
            giveninits=true
           ]{biblatex}

\defbibheading{bibliography}[\bibname]{%
  \section*{References}%
}

\DeclareFieldFormat[article]{title}{{\it #1}}
\DeclareFieldFormat{journaltitle}{{\rm #1}}
\renewbibmacro{in:}{%
  \ifentrytype{article}{}{\printtext{\bibstring{in}\intitlepunct}}}
\DeclareFieldFormat[incollection]{title}{{\it #1}}
\DeclareFieldFormat{journaltitle}{{\rm #1}}
\bibliography{sources}

\def\={\;=\;}  \def\+{\,+\,}

\def\be{\begin{equation}}   \def\ee{\end{equation}}     \def\bes{\begin{equation*}}    \def\ees{\end{equation*}}
\def\ba{\be\begin{aligned}} \def\ea{\end{aligned}\ee}   \def\bas{\bes\begin{aligned}}  \def\eas{\end{aligned}\ees}

\definecolor{Mgreen}{RGB}{140,180,0} %

\newcommand*{\wt}{\widetilde}

\newcommand{\aj}{\mathsf{aj}}

\renewcommand{\tilde}{\widetilde}

\newcommand*{\Aut}{\operatorname{Aut}}

\newcommand*{\Ext}{\operatorname{Ext}}

\newcommand*{\lcm}{\operatorname*{lcm}}

\newcommand*{\Pic}{\operatorname{Pic}}

\newcommand*{\Res}{\operatorname{Res}}

\newcommand*{\Spec}{\operatorname{Spec}}
\newcommand*{\Ann}{\operatorname{Ann}}

\newcommand*{\hyp}{\operatorname{hyp}}

\newcommand*{\lev}{\operatorname{lev}}
\newcommand*{\nh}{\operatorname{non-hyp}}

\newcommand{\rom}[1]{\textup{\uppercase\expandafter{\romannumeral#1}}}

\newcommand{\Char}{\operatorname{char}}

\newcommand{\coker}{\operatorname{coker}}

\newcommand{\ol}{\overline}

\newcommand*{\calC}{\mathcal C}

\newcommand*{\calE}{\mathcal E}
\newcommand*{\calF}{\mathcal F}

\newcommand*{\calH}{\mathcal H}

\newcommand*{\calL}{\mathcal L}
\newcommand{\calM}{{\mathcal M}}
\newcommand{\calO}{{\mathcal O}}

\newcommand*{\calS}{\mathcal S}

\newcommand*{\calX}{\mathcal X}

\newcommand{\calY}{{\mathcal Y}}

\newcommand{\CC}{{\mathbb{C}}}
\newcommand{\GG}{{\mathbb{G}}}
\newcommand{\HH}{{\mathbb{H}}}
\newcommand{\FF}{{\mathbb{F}}}

\newcommand{\PP}{{\mathbb{P}}}
\newcommand{\QQ}{{\mathbb{Q}}}

\newcommand{\ZZ}{{\mathbb{Z}}}
\newcommand{\TT}{{\mathbb{T}}}

\newcommand{\NN}{{\mathbb{N}}}

\newcommand{\LL}{{\mathbb{L}}}

\newcommand{\bfs}{{\boldsymbol{s}}}

\newcommand{\bfz}{{\boldsymbol{z}}}

\newcommand{\barmoduli}[1][g]{{\overline{\mathcal M}}_{#1}}
\newcommand{\moduli}[1][g]{{\mathcal M}_{#1}}
\newcommand{\omoduli}[1][g]{{\Omega\mathcal M}_{#1}}

\DeclareDocumentCommand{\teich}{ O{\Sigma} O{\bfs}}{{\mathcal T}_{(#1,#2)}}

\DeclareDocumentCommand{\Pteich}{ O{\Sigma} O{\bfs} O{\mu}}{\mathcal{T}_{(#1,#2)}(#3)}
\DeclareDocumentCommand{\bigPteich}{ O{\Sigma} O{\bfs} O{\mu}}{\mathcal{T}^+_{(#1,#2)}(#3)}
\DeclareDocumentCommand{\Oteich}{ O{\Sigma} O{\bfs} O{\mu}}{\Omega \mathcal{T}_{(#1,#2)}(#3)}
\DeclareDocumentCommand{\bigOteich}{ O{\Sigma} O{\bfs} O{\mu}}{\Omega\mathcal{T}^+_{(#1,#2)}(#3)}
\DeclareDocumentCommand{\augteich}{ O{\Sigma} O{\bfs}}{{\overline{\mathcal T}}_{(#1,#2)}}

\DeclareDocumentCommand{\BSteich}{ O{\Sigma} O{\bfs}}{{\overline{\mathcal T}}^{\rm BS}_{(#1,#2)}}
\DeclareDocumentCommand{\Bteich}{ O{\Lambda} }{{{\mathcal T}}_{#1}}
\DeclareDocumentCommand{\BBSteich}{ O{\Lambda} }{{{\mathcal T}}^{\rm BS}_{#1}}
\DeclareDocumentCommand{\BBBSteich}{ O{\Lambda} }{{\widehat{{\mathcal T}}}^{\rm BS}_{#1}}
\DeclareDocumentCommand{\BPteich}{ O{\Lambda} O{\mu}}{\mathcal{T}_{#1}(#2)}
\DeclareDocumentCommand{\OBnoGRC}{ O{\Lambda} O{\mu}}{\Omega^{no} {{\mathcal T}}_{#1}(#2)}
\DeclareDocumentCommand{\OBteich}{ O{\Lambda} O{\mu}}{\Omega {{\mathcal T}}_{#1}(#2)}
\DeclareDocumentCommand{\OBBSteich}{ O{\Lambda} O{\mu}}{\Omega{{\mathcal T}}^{\rm BS}_{#1}(#2)}

\DeclareDocumentCommand{\flatMod}{ O{\Sigma} O{\bfs} O{\mu}}{\operatorname{Mod}_{(#1,#2)}(\mu)}
\DeclareDocumentCommand{\TNP}{ O{\Sigma} O{\bfs} O{\mu}}{\operatorname{TNP}_{(#1,#2)}(\mu)}
\newcommand{\eG}{\Gamma}       % enhanced level graph
\newcommand{\eL}{\Lambda}                   % enhanced multicurve
\DeclareDocumentCommand{\pin}{ O{z} O{\omega}}{P^{\rm in}_{#1}}
\DeclareDocumentCommand{\pout}{ O{z} O{\omega}}{P^{\rm out}_{#1}}
\DeclareDocumentCommand{\sTwi}{ O{\Lambda} O{i}}{\mathrm{Tw}_{#1,#2}^{sv}}  %ith simple twist group
\DeclareDocumentCommand{\kmoduli}{ O{\mu} O{g} O{n} }{\mathcal{M}_{#2,#3}(#1)}
\DeclareDocumentCommand{\barkmoduli}{ O{\mu} O{g} O{n} }{\mathcal{\overline{M}}_{#2,#3}(#1)}
\DeclareDocumentCommand{\obarkmoduli}{ O{\mu} O{g} O{n} }{\Omega\mathcal{\overline{M}}_{#2,#3}(#1)}

\DeclareDocumentCommand{\LMS}{ O{\mu} O{g,n}} {\Xi\overline{\mathcal{M}}_{#2}(#1)}
\DeclareDocumentCommand{\RBLMS}{ O{\mu} O{g,n}}
{\Xi\widehat{\mathcal{M}}_{#2}(#1)}

\DeclareDocumentCommand{\MDstratum}{ O{\Lambda} O{\Lambda'}}{\mathcal{MD}_{#1}^{#2}}
\DeclareDocumentCommand{\OMDstratum}{  O{\Lambda} O{\Lambda'}}{\Omega\mathcal{MD}_{#1}^{#2}}

\DeclareDocumentCommand{\MDstratums}{ O{\Lambda} O{\Lambda'}}{\mathcal{MD}_{#1}^{s,#2}}

\DeclareDocumentCommand{\PDstratum}{ O{\Lambda} O{\Lambda'}}{\mathcal{PD}_{#1}^{#2}}

\DeclareDocumentCommand{\ptwT}{ O{\Lambda} O{\mu}}{{\Omega\mathcal{T}^{pm}_{#1}(#2)}}
\DeclareDocumentCommand{\ptwTm}{ O{\Lambda} O{\mu}}{{\Omega\mathcal{T}^{pm}_{#1}(#2)^-}}

\DeclareDocumentCommand{\kptwT}{ O{\Lambda} O{\mu}}{{\Omega^{k}\mathcal{T}^{pm}_{#1}(#2)}}

\DeclareDocumentCommand{\ocpM}{ O{g} O{\mu}}{\Omega{\overline{\mathcal{M}}_{#1}({#2})}}
\DeclareDocumentCommand{\cpM}{ O{g} O{\mu}}{{\overline{\mathcal{M}}_{#1}({#2})}}  %compactification
\DeclareDocumentCommand{\Oaugteich}{ O{\Sigma} O{\bfs} O{\mu}}{\Omega \overline{\mathcal{T}}_{(#1,#2)}(#3)}
\DeclareDocumentCommand{\Okaugteich}{ O{\Sigma} O{\bfs} O{\mu}}{\Omega^{k} \overline{\mathcal{T}}_{(#1,#2)}(#3)}
\DeclareDocumentCommand{\Paugteich}{ O{\Sigma} O{\bfs} O{\mu}}{\PP \Omega \overline{\mathcal{T}}_{(#1,#2)}(#3)} %Augmented Teich. space of canonical divisors

\DeclareDocumentCommand{\Dstratum}{ O{\Lambda} O{\Lambda'}}{{\PP\Xi\mathcal D}_#1^{#2}}
\DeclareDocumentCommand{\Dstratums}{ O{\Lambda} O{\Lambda'}}{{\PP\Xi\mathcal D}_#1^{#2,s}}
\DeclareDocumentCommand{\ODstratum}{ O{\Lambda} O{\Lambda'}}{{\Xi\mathcal D}_#1^{#2}}
\DeclareDocumentCommand{\ODstratums}{ O{\Lambda} O{\Lambda'}}{{\Xi\mathcal D}_#1^{#2,s}}
\DeclareDocumentCommand{\ODstratumso}{ O{\Lambda} O{\Lambda'}}{{\Xi\mathcal D}_{#1,\circ}^{#2,s}}
\DeclareDocumentCommand{\ODstratumo}{ O{\Lambda} O{\Lambda'}}{{\Xi\mathcal D}_{#1,\circ}^{#2}}

\DeclareDocumentCommand{\sMSfmark}{ O{\mu} O{\eL}}{\mathbf{MS}^s_{(#1,#2)}}
\DeclareDocumentCommand{\MSfmark}{ O{\mu} O{\eL}}{\mathbf{MS}_{(#1,#2)}}
\DeclareDocumentCommand{\sMSfun}{ O{\mu} }{\mathbf{MS}^s_{#1}}
\DeclareDocumentCommand{\MSfun}{ O{\mu} }{\mathbf{MS}_{#1}}
\DeclareDocumentCommand{\MSfun}{ O{\mu} }{\mathbf{MS}_{#1}}
\DeclareDocumentCommand{\MSgrp}{ O{\mu} }{\mathcal{MS}_{#1}}
\DeclareDocumentCommand{\GMS}{ O{\mu} }{\mathcal{GMS}_{#1}}
\DeclareDocumentCommand{\GSMS}{ O{\mu} O{g,n}} {G\Xi\overline\calM_{#2}(#1)}

\DeclareDocumentCommand{\sMDfmark}{ O{\mu} O{\eL}}{\mathbf{MD}^s_{(#1,#2)}}
\DeclareDocumentCommand{\MDfmark}{ O{\mu} O{\eL}}{\mathbf{MD}_{(#1,#2)}}
\DeclareDocumentCommand{\MDfun}{ O{\mu} O{\eG}}{\mathbf{MD}_{(#1,#2)}}

\newcommand{\wh}[1]{{\widehat{#1}}}

\DeclareDocumentCommand{\Thick}{ O{(X,\bfz)} O{\epsilon}}{#1_{#2}}

\newcommand{\on}[1]{\operatorname{#1}}

\newcommand{\ca}[1]{{\mathcal{#1}}}
\newcommand{\bd}[1]{{\mathbf{#1}}}
\newcommand{\ul}[1]{{\underline{#1}}}

\newcommand{\Span}[1]{\left<#1\right>}

\newcommand{\mynewtheorem}[4]{
  \if\relax\detokenize{#3}\relax %#3 empty
    \if\relax\detokenize{#4}\relax %#4 empty
      \newtheorem{#1}{#2}
    \else
      \newtheorem{#1}{#2}[#4]
    \fi
  \else
    \newaliascnt{#1}{#3}
    \newtheorem{#1}[#1]{#2}
    \aliascntresetthe{#1}
  \fi
  \expandafter\def\csname #1autorefname\endcsname{#2}
}

\mynewtheorem{theorem}{Theorem}{}{section}
\mynewtheorem{lemma}{Lemma}{theorem}{}
\mynewtheorem{thm}{Theorem}{lemma}{}
\mynewtheorem{proposition}{Proposition}{lemma}{}
\mynewtheorem{corollary}{Corollary}{lemma}{}

\mynewtheorem{question}{Question}{lemma}{}
\mynewtheorem{assumption}{Assumption}{lemma}{}
\mynewtheorem{conjecture}{Conjecture}{lemma}{}

\theoremstyle{definition}
\mynewtheorem{remark}{Remark}{lemma}{}
\mynewtheorem{example}{Example}{lemma}{}
\mynewtheorem{dfx}{Definition}{lemma}{}

\newcommand{\lra}{\longrightarrow}
\newcommand{\hra}{\hookrightarrow}
\newcommand{\sub}{\subseteq}

\newcommand{\iso}{\stackrel{\sim}{\lra}}

\usepackage{letltxmacro}
\LetLtxMacro{\phiorig}{\phi}
\renewcommand{\phi}{\varphi}

\newcommand{\Mbar}{\overline{\calM}}

\newcommand{\isom}{\iso}

\newcommand{\cat}[1]{\bd{#1}}
\newcommand{\Rub}{\cat{Rub}}

\newcommand{\trop}{\mathsf{trop}}

\newcommand{\gp}{\mathsf{gp}}

\newcommand{\Picabs}{\mathfrak{Pic}}

\newcommand{\M}{\mathsf{M}}
\newcommand{\ghost}{\overline{\mathsf{M}}}

\numberwithin{equation}{section}

\makeatletter \let\@wraptoccontribs\wraptoccontribs
\def\@setauthors{%
  \begingroup
  \def\thanks{\protect\thanks@warning}%
  \trivlist
  \centering\footnotesize \@topsep30\p@\relax
  \advance\@topsep by -\baselineskip
  \item\relax
  \author@andify\authors
  \def\\{\protect\linebreak}%
  \MakeUppercase{\authors}%
  \ifx\@empty\contribs
  \else
    \linebreak \@setcontribs
    \@closetoccontribs
  \fi
  \endtrivlist
  \endgroup
}
\makeatother

\author[Grushevsky]{Samuel Grushevsky}
\address{Mathematics Department, Stony Brook University,
Stony Brook, NY 11794-3651, USA}
\email{sam@math.stonybrook.edu}
\thanks{Research of S.G. was supported in part by the National Science Foundation under the grant DMS-21-01631.}

\author[Holmes]{David Holmes}
\address{Mathematisch Instituut, Leiden University,  Einsteinweg 55, 2333 CC Leiden, Netherlands}
\email{holmesdst@math.leidenuniv.nl}
\thanks{Research of D.H. is supported by the European Union (ERC, EAGL, 101169685) and by grant VI.Vidi.193.006 of the Dutch Research Council (NWO), grant id 10.61686/QEGDC82490. Views and opinions expressed are however those of the authors only and do not necessarily reflect those of the European Union or the European Research Council. Neither the European Union nor the granting authority can be held responsible for them. 
}

\author[M\"oller]{Martin M\"oller}
\address{Institut f\"ur Mathematik, Goethe-Universit\"at Frankfurt,
Robert-Mayer-Str. 6-8,
60325 Frankfurt am Main, Germany}
\email{moeller@math.uni-frankfurt.de}
\thanks{Research of M.M.\ is supported by the DFG-project MO 1884/3-1 and by the Collaborative Research Centre TRR 326 ``Geometry and Arithmetic of Uniformized Structures''.}

\tikzset{
  symbol/.style={
    draw=none,
    every to/.append style={
      edge node={node [sloped, allow upside down, auto=false]{$#1$}}}
  }
}

\title[The irreducible components of strata]{The irreducible components of strata of curves with a differential in positive characteristic}

\begin{document}

\begin{abstract}
We construct a proper moduli stack containing the strata of abelian differentials on curves, defined in every characteristic, in which the strata are dense away from an explicit finite set of primes. In characteristic zero it coincides with the multi-scale compactification of \cite{LMS}. We show that our new compactification is smooth with normal crossings boundary away from this finite set of primes. The main technical step is to make sense of the global residue condition in arbitrary characteristic.
  \par
  We use the compactification to determine the number of connected components of strata of abelian differentials in large enough positive characteristic.
  \par
  In the special case of the genus one strata of type $(p,-p)$ we retrieve Katz-Mazur's proper integral model of the modular curves $X_1(p)$ from a new viewpoint.
\end{abstract}
\maketitle

\tableofcontents

%%%%%%%%%%%%%%%%%%%%%%%%%%%%%%%%%
% !TEX root = multi_pos_char.tex
%%%%%%%%%%%%%%%%%%%%%%%%%%%%%%%%%%%%%%%%%%%%%%%%%%%%%%%%%%
\section{Introduction}
%%%%%%%%%%%%%%%%%%%%%%%%%%%%%%%%%%%%%%%%%%%%%%%%%%%%%%%%%%

Fix non-negative integers $g$ and $n$, and a tuple $\mu = (m_1,\ldots,m_n) \in \ZZ^n$ summing to $2g - 2$. 
We let $\omoduli[g,n](\mu)$ be the moduli stack of abelian differentials of type $\mu$: it is an algebraic stack (over~$\Spec \ZZ$) whose objects are tuples consisting of a smooth proper curve $X$ of genus $g$, with $n$ distinct markings $p_1, \dots, p_n\in X$, and a rational differential 1-form $\eta$ on $X$ with $\on{div}\eta = \sum_i m_i p_i$. We write $\PP\omoduli[g,n](\mu)$ for the quotient by the natural action of $\GG_m$ scaling the differential.

This moduli stack $\PP\omoduli[g,n](\mu)$ is algebraic, and is smooth over $\ZZ[1/M]$ for an integer $M$ which will be made explicit in \ref{eq:Mpm} (see \ref{intro:smooth} and \ref{cor:smoothCharLarge}). It is a closed substack of the moduli stack $\calM_{g, n}$ of smooth marked curves, but is itself rarely proper, and is also generally not connected (see \ref{sec:componentschar0}). The theory of logarithmic rubber maps (\cite{MarcusWiseLog}, \cite{Holmes2017Extending-the-d}, reviewed in  \ref{sec:rub}) provides a compactification $\PP\omoduli[g,n](\mu) \hookrightarrow \PP\cat{Rub}_\calL$, but this compactification is far from smooth (even in characteristic $0$), and has many irreducible components that lie completely over the boundary of $\Mbar_{g,n}$ and do not meet the Zariski closure of $\PP\omoduli[g,n](\mu)$. 

\smallskip
The main goal of this paper is to construct a better compactification of $\PP\omoduli[g,n](\mu)$, and to understand when it is smooth. 

This problem was solved over $\CC$ in \cite{Bainbridge2018Compactificatio},\cite{LMS}, making heavy use of complex analytic methods to build the moduli space of \emph{multi-scale differentials} $\cat{MSD}(\mu)_{\CC}$. This moduli space is proper over $\CC$, contains $\PP\omoduli[g,n](\mu)_{\CC}$ as a dense open subset, and its boundary is a divisor with normal crossings. Moreover, $\cat{MSD}(\mu)_{\CC}$ can be identified with the Zariski closure of $\PP\omoduli[g,n](\mu)_{\CC}$ inside $\PP\cat{Rub}_{\calL, \CC}$ \cite{plog}, and is cut out inside $\PP\cat{Rub}_{\calL, \CC}$ by the vanishing of certain linear combinations of periods. These linear combinations are known as the ``global residue conditions'' (GRC), but we emphasize that they depend not only on residues (which are algebraic), but also on periods around vanishing cycles, which are not algebraic. 
\par
While of course one can define a compactification by taking the Zariski closure of $\PP\omoduli[g,n](\mu)$ inside $\PP\cat{Rub}_\calL$ over $\Spec\ZZ$ (and we will discuss this in detail in \ref{intro:proper}), taking the closure does not, by itself, provide geometric insight. One main deficiency is the lack of functoriality, or a natural modular interpretation. Said differently, while objects of $\PP\cat{Rub}_\calL$ can be interpreted via rubber maps, there is a priori no way to check algebraically whether a given object of $\PP\cat{Rub}_\calL$, given as a rubber map, lies in the Zariski closure of $\PP\omoduli[g,n](\mu)$. From the other point of view, given a point in the Zariski closure, we can think of it as a family of stable curves and a generalized abelian differential (see \ref{def:rub_L}), and then interpret it via rubber maps, but then it is not a priori clear what is special about such a rubber map that makes it lie in the closure.

We solve this problem, by suitably interpreting algebraically the period conditions that lead to GRC, and using them to define in \ref{def:MSDstack} the moduli stack $\cat{MSD}(\mu)$ of multi-scale differentials over $\Spec\ZZ$, which is a substack of $\PP\cat{Rub}_\calL$. This provides a geometrically meaningful algebraic compactification of the strata:

\begin{thm} \label{intro:proper}
  The stack of multi-scale differentials $\cat{MSD}(\mu)$ of type~$\mu$ is proper over $\Spec \ZZ$ and contains $\PP\omoduli[g,n](\mu)$ as an open substack.
  %%It is equal to the Zariski closure of $\PP\omoduli[g,n](\mu)$ inside $\cat{Rub}_\calL$. NEED TO ADD FOR PRIMES LARGE ENOUGH IF WE WANT TO STATE HERE.
\end{thm}

Indeed, $\cat{MSD}(\mu)\subset \PP\cat{Rub}_\calL$ is defined using an algebraic version of GRC, thus allowing one to see which objects of $\PP\cat{Rub}_\calL$ lie in the closure of the open stratum. Our main technical achievement in the construction of $\cat{MSD}(\mu)$ is to extend to positive characteristic the modular description of the Zariski closure given in characteristic zero via periods around vanishing cycles. To do this, we make use of the work of Gorchinskiy--Osipov \cite{GorOsi} and Neff--Wise \cite{NeffWise} who define periods around vanishing cycles as formal power series, in a manner valid in arbitrary characteristic. We extend their definitions to families of curves, and then show that suitable linear combinations of these periods, which appear in the global residue conditions, are algebraic functions, and in particular cut out an algebraic moduli stack $\cat{MSD}(\mu)$ within $\PP\cat{Rub}_\calL$. 

With this algebraic description of the Zariski closure of the open strata, we can investigate smoothness, connected components, etc. To this end, recall that the stack $\PP\omoduli[g,n](\mu)$ is smooth in characteristic 0 but not over $\Spec \ZZ$, and the same holds for $\cat{MSD}(\mu)$ (examples are given in \ref{sec:examples}), so we must invert some small primes. More explicitly, we denote 
\begin{equation}\label{eq:Mpm}
M^+ \coloneqq \sum_{j: m_j > 0} m_j,  \qquad M^- \coloneqq -\sum_{j: m_j < 0} m_j, \qquad \text{and} \quad M \coloneqq \prod_{p\le M^+ \atop \text{prime}} p\; ; %2g-2 = M^+ -M^-\,.
\end{equation}
in other words, $M$ is the product of all primes that are at most the sum of the zero orders. Combining techniques from \cite{kdiff} and \cite{HolmesSchmitt} yields the following, specifying also when $\cat{MSD}(\mu)$ is the closure of 
$\PP\omoduli[g,n](\mu)$.
\par
\begin{thm} \label{intro:smooth}
  The stack of multi-scale differentials $\cat{MSD}(\mu)$ of type~$\mu$ is smooth over $\Spec \ZZ[1/M]$. The complement of $\PP\omoduli[g,n](\mu)$ in $\cat{MSD}(\mu)$ is a relative normal crossings divisor over $\Spec \ZZ[1/M]$. In particular $\PP\omoduli[g,n](\mu)$ is dense in $\cat{MSD}(\mu)$ over $\Spec\ZZ[1/M]$. 
\end{thm}
\par
\smallskip
In characteristic zero, the connected components of the strata $\PP\omoduli[g,n](\mu)$ were determined  by Kontsevich and Zorich \cite{kozo1} for $\mu$ of holomorphic type (all~$m_j \geq 0$) and by Boissy \cite{boissymero} in general. Following the strategy of \cite{Deligne1969The-irreducibil} we can transfer these results to positive characteristic.

\begin{corollary} \label{intro:compcorollary}
For any algebraically closed field~$k$ of characteristic $p>M^+$, the number of connected components of~$\omoduli[g,n](\mu)_k$ is the same as in characteristic~$0$.
\end{corollary}
\par
\smallskip
The above results show that the situation in a sufficiently large characteristic is the same as in characteristic zero, with an explicit bound on the characteristic required. Our results are in fact more precise, as in \Cref{prop:tangentdim} we compute the dimension of the tangent space to the (open) stratum $\omoduli[g,n](\mu)$ at any point, and thus obtain an explicit condition for this tangent space to be of higher dimension. In \Cref{prop:ambientGamma} we further study the boundary strata of the stack of rubber maps, which leads to further results about the local structure of $\cat{MSD}(\mu)$ near the boundary. 

All of these show smoothness for sufficiently large characteristic, but in small characteristic, especially in characteristic $p=\Char(k)=2$, various interesting exceptional cases occur. In \Cref{sec:examples} we will explore several of these beautiful exceptional cases, which open a door to relations with arithmetic geometry literature. In particular, in \Cref{sec:katzmazur} we show that in genus 1, for the simplest case of modular curves, our stack $\cat{MSD}(p,-p)$ is isomorphic to the Katz-Mazur \cite{kama} stack $\calX_1(p)$ that is the level $p$ modular curve. In \Cref{sec:H22} we show that the open stratum $\omoduli[3](2,2)_{\overline{\FF}_2}$ has two irreducible components, with the hyperelliptic component being generically non-reduced, and intersecting the nonhyperelliptic component. This is of course contrary to the situation in characteristic zero, where $\omoduli[3](2,2)_\CC$ has two smooth disjoint irreducible components: the hyperelliptic (even) one, and the nonhyperelliptic (odd) one. In \ref{sec:furtherexample} we further discuss the very interesting example of $\omoduli[5,2](4,4)_{\overline{\FF}_2}$, which in particular has a generically non-reduced nonhyperelliptic irreducible component.
\par
\medskip
\paragraph{\textbf{Acknowledgements and AI-disclosure}} This project was started at the Simons Center Program ``Moduli of Meromorphic Quadratic Differentials'' in 2024 and continued at the AMS Summer Research Institute, Colorado, 2025. We thank these institutions for providing excellent working conditions. Most importantly, we thank Jonathan Wise for pointing out an error in our first attempt to work with Gorenstein contractions instead of the GRC. We also profited from discussions with Dawei Chen, Matthias Hippold, Adrien Neff, Michael Temkin, and Ilya Tyomkin. 
\par
AI assistance was used precisely for the examples in  \Cref{sec:examples}, and in a late stage of the project to simplify the argument and streamline the combinatorics in \Cref{sec:MSD1}, as well as for proof-reading and some error corrections. The rest of the proofs were found by us. The text is entirely human written.

%%%%%%%%%%%%%%%%%%%%%%%%%%%%%%%%

%%%%%%%%%%%%%%%%%%%%%%%%%%%%%%%%%
% !TEX root = multi_pos_char.tex
%%%%%%%%%%%%%%%%%%%%%%%%%%%%%%%%%%%%%%%%%%%%%%%%%%%%%%%%%%
\section{Background on rubber maps} \label{sec:background}
%%%%%%%%%%%%%%%%%%%%%%%%%%%%%%%%%%%%%%%%%%%%%%%%%%%%%%%%%%

This section summarizes known facts about moduli spaces of abelian differentials, their connected components, and the compactification by multi-scale differentials, mainly from the logarithmic viewpoint of rubber differentials developed in \cite{plog}.
\par
We fix $g,n$, and a tuple of integers $\mu = (m_1,\ldots,m_n)$ with $\sum_{j=1}^n m_j = 2g-2$. We abbreviate $\bfz = (z_1,\ldots,z_n)$. We denote by $P \coloneqq \{j : m_j < 0\} \subset \{1,\ldots,n\}$ the index set of poles. We often abbreviate $\mu \bfz := \sum_{j=1}^n m_jz_j$ and also write $(\mu+2)\bfz$ for $\sum_{j=1}^n (m_j+2)z_j$. 
\par
We let $\omoduli[g,n](\mu)$ be the moduli stack (over~$\Spec \ZZ)$ of abelian differentials of type~$\mu$, that is, the stack of $(X,\bfz,\eta)$ where $(X,\bfz)$ is a smooth curve of genus~$g$ with $n$ distinct numbered points, and $\eta$ is a rational differential 1-form on~$X$ with $\mathrm{div}(\eta) = \mu \bfz$.

%%%%%%%%%%%%%
\subsection{Component classification} \label{sec:componentschar0}
%%%%%%%%%%%%%

We start with a brief summary of the state of the art of component classification for strata of differentials \emph{in characteristic zero} in this subsection.
\par
For holomorphic abelian differentials these components were classified by Kontsevich and Zorich in \cite{kozo1}. The classifying invariants are the parity of the spin structure $h^0(X, \sum \tfrac{m_j}{2} z_j)$ if all~$m_j$ are even, and hyperellipticity, i.e.\ whether there exists an involution of a generic element~$X$ of the component permuting only zeros of the same order and such that the corresponding stratum of quotient quadratic differentials has the same dimension as the stratum of Abelian differentials. This happens only if $\mu = (2g-2)$ or $\mu = (g-1,g-1)$. Consequently, strata have up to three connected components, some of which are missing in low genus, see loc.\ cit.\ for the precise list.
\par
The classification was extended by Boissy in \cite{boissymero} to arbitrary meromorphic abelian differentials. For $g \neq 1$, the classifying invariants are still the parity of the spin structure and hyperellipticity. Hyperelliptic strata exist for up to two zeros and up to two poles. Again, strata have up to three connected components and loc.\ cit. has the precise list.
\par
For meromorphic abelian differentials in genus $g=1$ there is an additional invariant: letting $\gamma \coloneqq \gcd(\mu)$, the order of $\sum \tfrac{m_j}{\gamma} z_j \in \Pic^0(X)$ is an invariant of a connected component, and it can assume the value of any divisor $d$ of~$\gamma$, except in a few exceptional cases. 
\par
We also summarize the state of the art for $k$-differentials for higher~$k$. For $k=2$, the connected components of strata of quadratic differentials were classified by Lanneau \cite{LanneauQuad}. We remark that there are some components in low genus that are not distinguished by any of the above invariants. See \cite{CM_quadratic} for an interpretation of the extra invariant as torsion order and completion of Lanneau's results.
\par
The study of connected components of the strata of $k$-differentials for $k>2$ was initiated in \cite{ChenGendronTowards} and recently completed in \cite{AygunApisa}, based on the multi-scale compactification. Again, the components are distinguished by spin parity and hyperellipticity, with a number of exceptions in some low genera.

%%%%%%%%%%%%%
\subsection{Logarithmic rubber maps and generalized multi-scale differentials} \label{sec:rub}
%%%%%%%%%%%%%

We recall from \cite{plog} the definition of the space of logarithmic rubber maps. We work in the category of logarithmic schemes $\cat{LogSch}$  over $\Spec \ZZ$ and comment in~\ref{sec:algstack} on the corresponding functors on schemes. We refer to \cite{Kato2000Log-smooth-defo} for an introduction to log schemes; the summary on log curves in \cite[Section~2]{plog} suffices for the definitions in the current paper. The following abstract definition will become more concrete for nuclear log curves in \ref{sec:nuclear}.
\par
We write $\mathfrak M$ for the fibred category over $\cat{LogSch}$ whose objects are semistable log curves $\calX/B$, with the fibre functor taking $\calX/B$ to $B$, and we write $\Mbar_{g,n}$ for the fibred category over $\cat{LogSch}$ whose objects are stable log curves $\calX/B$, so that we have $\Mbar_{g,n}\hookrightarrow \mathfrak M$. We typically write $\alpha_{\calX} \colon \M_{\calX} \to \calO_{\calX}$ and $\alpha\colon \M_B \to \calO_B$ for the log structures on the source and target.
\par 
\begin{dfx}\label{def:rub}
$\Rub$ is the stack in groupoids over $\mathfrak M$, with objects being tuples
\begin{equation*} (\pi \colon \calX \to B, \, \beta\colon \calX \to \GG_{m,B}^\trop)
\end{equation*}
with $\calX/B$ a (semistable) log curve, satisfying two conditions on each strict geometric fibre:
\begin{enumerate}
\item The image of $\beta$ is fibrewise totally ordered, with largest element~$0$. 
\item Writing $R$ for the stack obtained from $\GG_m^\trop$ by subdividing at the image of~$\beta$, we require that the fibre product $\calX \times_{\beta, \GG_m^\trop} R$  is log smooth (and hence a log curve) away from the markings of $\calX$.
\end{enumerate}
The morphisms are defined by pullback.
\par
For~$n$ given, we define $\Rub_{\ul 0}$ to be the open-and-closed substack of $\Rub$ where the log curve has $n$~markings, and the outgoing slopes are all zero. Given a \emph{type} $\mu =(m_1,\ldots,m_n)\in\ZZ^n$, we define $\Rub_{\mu}$ to be the open-and-closed substack of $\Rub$ where the log curve has $n$~markings, and the outgoing slopes are equal to~$m_i$.
\end{dfx}
\par
Given $\beta \in \ghost_{\calX}^\gp(\calX)$,  taking its preimage in the standard exact sequence
\begin{equation}\label{eq:stdsequence}
1 \to \calO_{\calX}^\times \to \M_{\calX}^\gp \to \ghost_{\calX}^\gp \to 1
\end{equation}
yields the line bundle $\calO_{\calX}(\beta)$. In other words, it yields an Abel-Jacobi map $\aj\colon \Rub \to \Picabs$
to the Picard stack of the universal curve over $\mathfrak M$. On the other hand, for any log curve $\calX/B$ and any type~$\mu$ we define the line bundle
\begin{equation}\label{eq:defL}
\calL \,\coloneqq\, \calL_\mu \,\coloneqq\,\omega_{\calX/B}(-\mu\bfz)=
\omega_{\calX/B}\Big(-\sum_{j=1}^n m_j z_j\Big)\,,
\end{equation}
which induces a morphism $\phi_{\calL}\colon\Mbar_{g,n} \to  \mathfrak M \to \Picabs$.
\par
\begin{dfx}\label{def:rub_L}
  We define the \emph{stack of logarithmic rubber differentials} to be either of the two isomorphic fibre products 
\begin{equation}\label{eq:rub_L_def}
\Rub_\calL \coloneqq \Rub_{\ul 0} \times_{\Picabs, \phi_{\calL}} \Mbar_{g,n}\
  \= \Rub_{-\mu} \times_{\Picabs, \phi_{\omega}} \Mbar_{g,n}\,,
\end{equation}
where $\phi_\omega \colon \Mbar_{g,n} \to \Picabs$ is the map induced by the relative
dualizing sheaf (without twisting by~$-\sum m_jz_j$). The isomorphism sends $\beta$ to $\beta-\sum_j m_j\lambda_j$, where $\lambda_j$ is the PL function with slope~$1$ along the leg~$z_j$ and zero elsewhere, so that $\calO_\calX(\lambda_j)=\calO_\calX(-z_j)$; it preserves condition~(2) of \ref{def:rub}, since that condition ignores the markings.
\end{dfx}
The first fibre product was mainly used in \cite{plog}, and justifies notation.
Motivated by the main theorem of \cite{plog}, we also refer to $\Rub_\calL$ as the \emph{stack of generalized multi-scale differentials}, but we alert the reader that \cite{plog} gives a comparison only after base change to $\Spec\CC$. Objects in $\Rub_\calL$ are tuples $(\calX/B,\beta,\phi)$ consisting of $(\calX/B,\beta)$ in $\Rub_{\ul 0}(B)$ together with an isomorphism $\phi: \calO_\calX(\beta) \to \calL$. In the same way, twisting by the~$\lambda_j$ identifies $\Rub_\nu$ with $\Rub_{\ul 0}$ for every type~$\nu$; accordingly, when we write $\Rub_\mu$ below for the ambient stack of $\Rub_\calL$, we describe its objects with zero slopes at the markings.
\par
There is an action of $\GG_m$ on $\Rub_\calL$ given by postcomposing the
isomorphism~$\varphi$ with scalar multiplication. The quotient $\PP\Rub_\calL$ is the
stack of \emph{projectivized generalized multi-scale differentials}. Objects
in $\PP \Rub_\calL$ are tuples $(\calX/B, \beta, \calF, \phi)$ consisting
of $(\calX/B,\beta) \in \Rub_{\ul 0}(B)$, a line bundle~$\calF$ on~$B$, and
an isomorphism $\phi\colon \pi^*\calF\otimes\calO_\calX(\beta) \to \calL$; locally on~$B$, a trivialization of~$\calF$ turns this into an object of~$\Rub_\calL$, well-defined up to $\GG_m(B)$. Morphisms consist of morphisms of the underlying objects of~$\Rub_{\ul 0}$ together with isomorphisms of the line bundles~$\calF$ compatible with~$\phi$.
\par

%%%%%%%%%%%%%
\subsection{The map~$\beta$ on nuclear log curves} \label{sec:nuclear}
%%%%%%%%%%%%%

One should think that if the base log scheme~$B$ is `sufficiently small', then the family of log curves over it is nuclear. The precise definition of nuclear
is given in \cite[Definition~3.42]{Holmes2020Models-of-Jacob}. The properties we use are:
\begin{enumerate}
\item
For any family of log curves $\calX/B$ with $B$ locally Noetherian, there exists a strict \'etale cover $\bigsqcup_{i\in I} B_i \to B$ such that each $\calX \times_B B_i \to B_i$ is nuclear \cite[Lemma~3.45]{Holmes2020Models-of-Jacob}.
\item
For $\calX/B$ a nuclear log curve and for any $b \in B$, the curve $X_b$ has a well-defined dual graph $\Gamma_b$, with edges labelled by some non-zero elements~$\delta_e\in\ghost_{B,b}$, so that if a node $x \in X_b$ corresponds to the edge~$e$, then
    \begin{equation}\label{eq:smoothing_param_1}
        \ghost_{\calX,x} \cong \{(u,v) \in \ghost_{B,b}^2 \textrm{ such that } \delta_e \textrm{ divides } u-v\}.
    \end{equation}
  \item For $\calX/B$ nuclear, the base $B$ has a stratification where
$\ghost$  is locally constant on strata, with a unique closed stratum.
\item For $\calX/B$ nuclear and $b$, $b' \in B$, with $b$ in the (unique) closed stratum, there is a natural identification (of labelled graphs) of $\Gamma_{b'}$ with the graph obtained from $\Gamma_b$ by mapping every label to $\ghost_{B,b'}$, and then contracting all edges that are labelled by $0$. 
\end{enumerate}
For example, if $B$ is the spectrum of a Noetherian strictly Henselian local ring with atomic log structure, then by \cite[Lemma~3.45]{Holmes2020Models-of-Jacob} any log curve $\calX/B$ is nuclear, since every strict \'etale neighbourhood of the closed point of~$B$ admits a section. In the rest of this subsection we consider nuclear families~$(\calX/B, \beta)$. 
\par
We say the family is \emph{strongly nuclear} if it is nuclear and if for every edge $e$ of the graph over the closed stratum, the line bundle $\calO_B(\delta_e)$ is trivial on~$B$, and the cotangent line bundles to the node, restricted to the locus where this node persists, are trivial. This can be achieved by passing to a Zariski neighbourhood; all of the properties proven for nuclear families in \cite{Holmes2020Models-of-Jacob} also hold for strongly nuclear families. 
\par
\begin{remark}\label{rem:comb_PL}
    By \cite[Proposition~2.13]{plog}
giving~$\beta$ is equivalent to giving a map
\begin{equation}\label{eq:PL_literal}
\beta'\colon V(\Gamma_b) \to \ghost_{B, b}^\gp
\end{equation}
from the set of vertices of the dual graph $\Gamma_b$ (for~$b\in B$ in the unique closed stratum) satisfying the following conditions:
\begin{enumerate}
\item  For every edge~$e$ in $\Gamma_b$ connecting vertices $v_1,v_2 \in V$, the {\em slope}
$$\kappa_e \coloneqq \left|\beta'(v_2) - \beta'(v_1)\right|/ \delta_e  \qquad \text{is an element in $\NN$.} $$
\item The image of $\beta'$ is a totally ordered subset of $\ghost_{B, b}^\gp$ with largest element being $0$, inducing the level map
\[
\lev : V(\Gamma_b) \twoheadrightarrow \{0,-1, \ldots, -L\} \,=:\, \{0\} \sqcup L(\Gamma_b)
\]
onto the {\em set of levels} of $\Gamma_b$;
\item For every edge $e$ connecting vertices $v_1$ and $v_2$, with slope $\kappa_e$, and for every $y \in \on{Image}(\beta')$ with $\beta'(v_1) < y < \beta'(v_2)$, the monoid $\ghost_{B, b}$ contains the element $\frac{y - \beta'(v_1)}{\kappa_e}$. 
\end{enumerate}
\par
We refer to such maps $\beta'$ as {\em (combinatorial) PL maps}, referring to \cite{plog} for motivation for this name. When no confusion can arise, we will further abuse notation by writing $\beta$ instead of $\beta'$ for such a PL map.
\end{remark}
\par
The graph~$\Gamma_b$ together with the level map~$\lev$ and the `enhancement' data~$\kappa_e$ for every edge gives the datum of an enhanced level graph $(\Gamma_b,\lev,\{\kappa_e\}_e)$ as in \cite{LMS}, which we usually refer to just by~$\Gamma_b$. We refer to a fictional horizontal line separating the vertices of~$\Gamma_b$
at levels~$>-i$ and those at levels~$\leq -i$ as the \emph{$i$-th level passage}. We number the level passages~$1,\dots,L$ from the top down, and for a level passage $i$ define
\begin{equation}\label{eq:ailcm}
\ell_i \,\coloneqq\, \on{lcm}_e \kappa_e\,,
\end{equation}
where the $\on{lcm}$ runs over the set of all edges $e$ {\em crossing the~$i$-th level passage}, i.e.~such that $\lev(v_1) \le -i< \lev(v_2)$ for a suitable labeling of the two vertices at the ends of~$e$. We let $E^h(\Gamma)$ be the set of \emph{horizontal edges} in~$\Gamma$, i.e.\ edges starting and ending at vertices~$v_s$ and $v_e$ such that $\beta'(v_s) = \beta'(v_e)$, and refer to the set of remaining edges $E^v(\Gamma)\coloneqq E(\Gamma) \setminus E^h(\Gamma)$ as \emph{vertical edges}. We call a vertical edge {\em short} if it connects to some adjacent levels $i$ and $i+1$, and call it {\em long} otherwise, which is to say if it crosses more than one level passage.
\par
The divisibility conditions allow us to single out certain parameters in $\ghost_{B,b}$ that correspond in the multi-scale language to the level parameters and horizontal node parameters after choosing a log splitting. Let $(\calX/B, \beta)$ be a point of $\Rub_{\mu}$ with $\calX/B$ nuclear. Then for any choice of vertices~$v_i$ at level~$-i$ we set
$$
\sigma_i \coloneqq \beta(v_{i-1}) - \beta(v_i) \in \ghost_{B,b}\qquad
\text{and} \qquad \tau_i \coloneqq \sigma_i/\ell_i \in \ghost_{B,b}\,,
$$
see \cite[Section~4.2]{plog}. We let $\tilde P \coloneqq \NN\Span{p_{-1},\dots, p_{-L}}$ be the free monoid on $L=|L(\Gamma_b)|$ generators. Consequently, there
is a natural map
\begin{equation}\label{eq:psimap}
\psi \oplus \delta|_{E^h} : P \coloneqq \tilde P \oplus \NN \Span{E^h} \to \ghost_{B,b}
\end{equation}
sending $p_i \to \tau_i$ and each $e \in E^h$ to $\delta_e$.
\par
For the definition of persistent level passages in a nuclear family $\calX/B$ we fix an auxiliary lift $\tilde{\psi}: \tilde{P} \to \M_B$ of $\psi$, a \emph{log splitting} in the terminology of \cite{plog}. We call  $t_i = \alpha \circ \tilde{\psi}(p_{-i})$ the \emph{level rescaling parameter} and say that the \emph{$i$-th level passage is persistent} on~$B$ if $t_i = 0 \in \calO_B$. Obviously, this does not depend on the choice of the log splitting. If the $i$-th level passage is persistent, all the edges crossing the $i$-th level passage correspond to (global) nodes of the family~$\calX/B$. We
define $B_{i} \subseteq B$ to be the maximal subscheme over which the $i$-th level passage is persistent. It is the closed subscheme defined by the vanishing~of $t_i$.
\par
We frequently use from \cite[Lemma 2.4.1]{RSPWI} that if $Y$ denotes the normalization of an irreducible component of $X_b$ corresponding to a vertex $v$, and $\lambda$ is a PL map with values in $\ghost_B$ and integer slopes, then
 \begin{equation}\label{eq:OXbetaY}
   \calO_{\calX}(\lambda)|_{Y} \= \pi^*\calO_B(\lambda(v))\otimes_{\calO_Y}
   \calO_Y\Big(\sum_{e \vdash v}  \kappa_{e} q_e\Big)\,,
\end{equation}
 where the sum is over all half-edges~$e$ of~$\Gamma_b$ adjacent to~$v$ (not the legs), and~$\kappa_e$  is the incoming slope at~$v$ of such a half-edge (i.e.\ the slope of~$\lambda$ along~$e$ oriented towards~$v$). This applies in particular to the PL map $\lambda = \beta'$ associated with a nuclear family $\calX/B$ in $\Rub$.

Let $(\calX/B,\beta,\calF,\varphi)$ in $\PP\Rub_\calL$ be a nuclear family. Shrinking~$B$, we fix a trivialization of~$\calF$ and a log splitting~$\tilde\psi$. We recall from \cite[Section~5.4]{plog} the associated \emph{rescaled differentials} $\eta_{-i}$, for $0\leq i\leq L$. Let $U_{i}\subseteq\calX$ be the open subset obtained by removing from each fibre all components strictly above level~$-i$. The splitting~$\tilde\psi$ determines a generator of $\calO_B(\beta(v))$ for any vertex~$v$ at level~$-i$; see [loc.cit.] for details. Since $\beta(v)\geq\beta$ on $U_{i}$, this generator gives a section of $\calO_\calX(\beta)$ over $U_{i}$, and $\eta_{-i}\in H^0(U_{i},\omega_{\calX/B}(-\mu\bfz))$ is defined as its image under~$\varphi$. By construction
\[
\eta_{-i}|_{U_{j}} \= \prod_{k=i+1}^{j}t_k^{\ell_k}\cdot\eta_{-j} \qquad \text{for } i<j\,. 
\]
These~$\eta_i$ form a collection of generalized rescaled differentials as in \cite{LMS}, satisfying all the conditions of multi-scale differentials except for the global residue condition. 

 %%%%%%%%%%%%%
\subsection{The underlying algebraic stack of $\PP \Rub_\calL$} \label{sec:algstack}
%%%%%%%%%%%%%

We briefly review Gillam's theory of minimal log structures \cite{Gillam}, and
recall the characterization of the minimal log structure for $\Rub_\calL$. This will be used to relate our stacks to the multi-scale compactification and to apply the component classification for strata over the complex numbers.
\par
An object $(\calX/B, \beta)$ of $\Rub_{\mu}$ is called \emph{minimal} if every diagram in $\Rub_{\mu}$ consisting of the two solid arrows below:
\begin{equation}
 \begin{tikzcd}
  (\calX'/B', \beta') \arrow[rr]\arrow[dr] && (\calX/B, \beta)  \\
  & (\calX''/B'', \beta'') \arrow[ur, dashed]
\end{tikzcd}
\end{equation} 
with the induced maps $\ul B' \to \ul B$ and $\ul B' \to \ul B''$ on underlying schemes being isomorphisms, admits a unique dashed arrow making the diagram commute. Then \cite[Descent Lemma]{Gillam} states that underlying
any log structure on an object in $\Rub_\calL$ there is a minimal one.
There is an easy criterion for a log structure to be minimal:
\par
\begin{lemma}[{\cite[Lemma 4.5]{plog}}] \label{le:charminimal}
The object $(\calX/B, \beta)$ is minimal if and only if the natural map~$\psi\oplus \delta|_{E^h}$ defined in \ref{eq:psimap} is an isomorphism.
\end{lemma}
\par
Let $\Rub_{\mu}'$ be the full subcategory of $\Rub_{\mu}$ whose objects have minimal log structure, viewed as a fibred category over $\cat{Sch}$ via forgetting the log structure and the curve. Similarly we define the subcategories $\Rub'_\calL$ and $\PP \Rub'_\calL$. Gillam's theory gives by definition (see \cite[Theorem~4.7]{plog}):
\par
\begin{proposition}\label{prop:underlying_stack_of_rub}
The underlying algebraic stack of $\Rub_{\mu}$ is given by $\Rub_{\mu}'$. The same statement holds true for $\Rub_\calL$ and $\PP \Rub_\calL$.
\end{proposition}
\par

%%%%%%%%%%%%%%%%%%%%%%%%%%%%%%%%

%%%%%%%%%%%%%%%%%%%%%%
% !TEX root = multi_pos_char.tex
%%%%%%%%%%%%%%%%%%%%%%%%%%%%%%%%%%%%%%%%%%%%%%%%%%%%%%%%%%
\section{Properness of the space of multi-scale differentials} \label{sec:MSD1}
%%%%%%%%%%%%%%%%%%%%%%%%%%%%%%%%%%%%%%%%%%%%%%%%%%%%%%%%%%

The goal of this section is to define in \ref{def:MSDstack} a closed algebraic substack $\cat{MSD}(\mu)$ of $\PP \Rub_\calL$  that is proper over $\Spec \ZZ$ and such that the underlying algebraic stack of the fibre over~$\Spec \CC$ agrees with the multi-scale compactification of $\PP \omoduli(\mu)$, as we will prove in \ref{thm:MSDproper}.
\par
Recall that  the functor of multi-scale differentials  was defined  in \cite{LMS} as the subfunctor of generalized multi-scale differentials where the \emph{global residue conditions} (GRC) hold. This terminology is now standard, and we will also stick to it. However, it is slightly misleading, as these should rather be called \emph{global period conditions}. For example, already for a family over $B = \Spec (\CC[t]/t^n)$, the GRC requires the vanishing of certain periods (with values in $\CC[t]/t^n$), and not just the vanishing of the sum of certain residues in the special fibre (with values in~$\CC$).
\par
Consequently, the first main goal of this section is to define a general notion of residue along branches of degenerating families of curves that agrees with the usual residue when restricting to nodal curves and to the periods along vanishing cycles for families over the complex numbers. For any fixed characteristic and over Artinian base rings the existence of such a residue has been shown by Gorchinskiy and Osipov \cite{GorOsi} and Neff and Wise \cite{NeffWise}. Here we make this work in mixed characteristic and moreover show that certain linear combinations corresponding to the GRC make sense not only in the completed local rings but Zariski-locally.
\par
The subcategory $\cat{MSD}(\mu)$ is then defined by requiring that all the GRC-linear combinations vanish after any base change that makes the family nuclear. Algebraicity and properness of this definition are easy consequences of the setup.
\par

%%%%%%%%%%%%%%%%%%
\subsection{The global residue condition revisited} \label{ss:GRCrevisited}
%%%%%%%%%%%%%%%%%%

We recall the global residue condition from the complex-analytic setup \cite{LMS}, in order to generalize it to the mixed characteristic situation.
\par
 Let $(\calX/B,\beta,\calF,\varphi)$ in $\PP \Rub_\calL$  be a nuclear family, and choose an auxiliary log splitting; as recalled in \ref{sec:background} this yields a collection of differentials~$\eta_{i}$ indexed by the levels of the level graph~$\Gamma$. (Different choices of the log splitting result in a level-wise rescaling of the~$\eta_i$. These choices will not influence the validity of the GRC below.) Our next goal is to define the global residue condition for these $\eta_i$, after introducing some notation.
\par
For a vertical edge $e$ with endpoints at levels $-a_e > -b_e$, set
\be\label{eq:Te}
T_e \coloneqq \prod_{k=a_e+1}^{b_e} t_k^{\ell_k} \quad  \text{and} \quad T_e^{(i)} \coloneqq \prod_{k=i+1}^{b_e} t_k^{\ell_k}
\ee
(where we recall that $\ell_k$ are defined in \ref{eq:ailcm}). We write~$E_i$ for the set of edges of~$\Gamma$ crossing the $i$-th level passage, i.e.\ those with $a_e < i \leq b_e$, and, for any component~$\Pi$ of the subgraph of $\Gamma$ above the $i$-th level passage we write $E_i(\Pi) \subseteq E_i$ for those edges in~$E_i$ whose upper vertex lies in~$\Pi$. For every edge~$e$ we let $q_e^+$ be the preimage of the corresponding~node~$q_e$ on the upper level curve and let $q_e^-$ be the preimage on the lower level curve.
\par
The global residue condition, independent of the choice of the log splitting, is:
\begin{itemize}
\item[(GRC)]  For every level passage~$i$ of~$\Gamma$ and every connected component~$\Pi$ of the subgraph of $\Gamma$ above that level passage that does not contain a marked pole, the condition
\begin{equation}\label{eq:GRC}
  \Res_{i,\Pi} \,\coloneqq \,\sum_{e \in E_i(\Pi)} T_e^{(i)} \cdot
      \Res_{q_e^-}(\eta_{-b_e}) \= 0 
\end{equation}
\end{itemize}
\par
An application of Stokes' theorem (see \cite[Theorem~4.3]{Bainbridge2018Compactificatio}) shows:
\par
\begin{proposition}
If $(\calX/B,\beta,\calF,\varphi)$ in $\PP \Rub_\calL$ is a nuclear family over a  reduced irreducible base~$B$ in characteristic zero with smooth generic fibre, then the GRC holds.
\end{proposition}
\par

%%%%%%%%%%%%%
\subsection{Definition of the residues for families of curves in mixed characteristic}
%%%%%%%%%%%%%

The global residue condition in characteristic zero might more honestly be called a global \emph{period} condition; in particular it depends not only on the residues of a differential at a node on a curve over a field, but also on the periods around corresponding vanishing cycles over a larger base. This makes extension to positive characteristic more challenging. A key insight is provided by work of Neff and Wise \cite{NeffWise} who define the residue of a differential at a node on a curve over an \emph{Artinian local} base, even when the node does not persist over the whole base. In this section we use their ideas to extend the GRC over more general bases. We first upgrade their construction so that, rather than assuming the base is Artinian local, we only assume that it is complete with respect to the smoothing parameter of the node. Then we show that, even though the residues at individual nodes really live in the completion (and are in general {\em not} functions on the base), suitable \emph{linear combinations} of these residues \emph{are} functions on the base, hence we can make sense of the GRC.
\par
Throughout this section we fix the following setup. Let $\pi\colon \calX \to B$ be a prestable curve, $b$ a geometric point of~$B$, and~$e$ an edge of the dual graph of~$X_b$ joining different vertices. As before, $q_e^\pm$ denotes the preimages on the node~$q_e$ on the two branches.
\par
Our aim is to first define in \ref{le:normalformnode} a normal form of the node and use this in \ref{le:powerseries} to show that the completion of the local ring near the node in the direction of the branches and then localized at one of them is indeed the completion of a power series ring. The proofs are postponed to \ref{sec:tech_proofs}. See \ref{sec:nuclear} for comments on the existence of an \'etale cover that makes the family (strongly) nuclear.
\par
\begin{lemma} \label{le:normalformnode}
Suppose that $\calX/B$ underlies a family $(\calX/B,\beta)$ in $\Rub$ for which $e$ is a vertical edge. For any neighbourhood $\Spec R$ of~$b$ such that the base changed family $\pi_R: \calX_R \to \Spec R$ is strongly nuclear, there exists an affine Zariski neighbourhood $U = \Spec  A \subseteq \calX_R$ of~$q$,  and there exist functions $f\in R$ and $x$, $y\in A$ with the following properties: 
\begin{enumerate}
\item
$xy = f$;
\item The natural map $R/f \to A/(x,y,f)$ is an isomorphism; 
\item $A/x$ and $A/y$ are smooth curves over $R/f$. 
\end{enumerate}
\end{lemma}
\par
Compared to common versions of the normal form near the nodes in~(1), see e.g.\ \cite[Lemma~53.21.1]{stacks-project} we emphasize that we can work with a Zariski neighbourhood of the node in the total space thanks to the `different vertices' hypothesis, and that we do not work over a field.
\par
In the setup of \ref{le:normalformnode} we write~$\wh R$ for the completion of~$R$ along the ideal $\langle f \rangle$ and $\wh{A}$ for the completion of~$A$ along the ideal $\langle x,y \rangle$.
\par
\begin{lemma} \label{le:powerseries} 
  Let $x$, $y$ and $f$ be as in~\ref{le:normalformnode}. There exists an isomorphism of $\wh R$-algebras from the $f$-adic completion of $\wh{A}[1/y]$ to
$$\wh R((v))^\wedge \coloneqq \Bigl\{\sum_{n \in \ZZ} a_n v^n : a_n \in \wh R, \,\, a_n \to 0 \quad f\text{-adically as } n \to -\infty\Bigr\}$$
which  sends~$y$ to~$v$. 
\end{lemma}
\par
Observe that $\wh R((v)) \subseteq \wh R((v))^\wedge$ is the subring consisting of elements such that $a_n = 0$ for all $n$ sufficiently negative, which justifies the need for the bigger completion ring. Throughout the proofs, it will be essential to keep track carefully of which completion we are working in, though at the end we will argue that GRC linear combinations of residues do not require a completion at all.
\par
Assuming those two lemmas, consider  a neighbourhood $U' \subset U$ of the generic point of the branch~$\{x=0\}$. Let now $\eta \in \omega_\calX(U)$ be a section of the dualizing sheaf over~$U$. Since $dy$ is a local generator of $(\omega_\calX(U))_q$ after having inverted~$y$ (see the discussion around \cite[Lemma~3.3]{NeffWise}), we may write
\begin{equation}\label{eq:etaexp}
\eta \= \sum_{n \in \ZZ}  a_n v^n dv \qquad \text{with } a_n \to 0\quad f\text{-adically as } n \to -\infty
\end{equation}
under the isomorphism in \ref{le:powerseries}.
\par
\begin{dfx} \label{df:residue}
In the setup of \ref{le:normalformnode}, the \emph{residue} of~$\eta$ along the branch~$\{x=0\}$ of the node~$q$, i.e.\ at the point $y=0$ of that branch and computed in the coordinate~$y$, is defined to be the $(-1)$-st coefficient~$a_{-1}$ in~\ref{eq:etaexp}:
\begin{equation}
\Res_{y=0}(\eta) \coloneqq a_{-1} \quad \in \wh{R} \,.
\end{equation}
\end{dfx}
\par
We check that the formation of the residue commutes with maps of Noetherian
rings that are continuous for the relevant adic topologies. 
\par
\begin{proposition} \label{prop:stokes}
  The residue defined above does not depend on the choice of the local coordinates~$x$,$y$ in \ref{le:normalformnode}.
\end{proposition}
\par
\begin{proof} If it did depend, then this would also be true after base-change to some Artinian local ring. The main point of \cite{GorOsi}, see also the streamlined version in the appendix of \cite{NeffWise}, is the independence of choices in this situation, including in positive and mixed characteristic.
\end{proof}

%%%%%%%%%%%%%
\subsection{Residues for rubber families}
%%%%%%%%%%%%

We now specialize the general residue setup to the situation of a nuclear family $(\calX/B,\beta,\calF,\varphi)$. In particular for each node~$q$ corresponding to the edge~$e$ in a fibre $X_b$ over~$b \in B$ there is the branch of the upper level curve given by $\{y=0\}$, i.e., with the coordinate~$x$,  and there is the lower level curve given by $\{x=0\}$ with coordinate~$y$. In this situation we may moreover suppose that the parameter~$f_e := f$ from \ref{le:normalformnode} satisfies
\begin{equation}\label{eq:feTe}
f_e^{\kappa_e} \= T_e\,,
\end{equation}
where $T_e$ was defined in \ref{eq:Te}. As in \cite{LMS}, we call~$f_e$ a \emph{smoothing parameter} of the node~$e$. To justify this, recall that the smoothing parameter used in loc.~cit.\ satisfies \ref{eq:feTe}, see \cite[Equation~(5.16)]{plog}. On the other hand, any two parameters~$f$ satisfying the conditions in \ref{le:normalformnode} differ by a unit in~$R$, and we can multiply~$x$ by this unit instead.
\par
In the proofs below we will need to be very careful in tracking in which specific completions which residues are defined. To this end, starting with a Noetherian ring $R$, we will denote by $\wh R_i$ the completion with respect to $t_i$, and denote by $\wh R_e$ the completion with respect to $f_e$. Then $\wh R_i$ is complete with respect to $f_e$ for any $e\in E_i$, and there is a morphism $\wh R_e\to \wh R_i$ for any $e\in E_i$, which we will mostly suppress in the notation below, which is justified by the following observation.
\par
\begin{remark}\label{le:complmap} If $R$ is Noetherian and $\frak a$, $\frak b$ are ideals in $R$ such that for every~$m$
there is a~$k$ such that $\frak a^k \subseteq \frak b^m$, then there is a unique
$R$-algebra map between the completions $R^{\wedge\frak a} \to
R^{\wedge\frak b}$ with respect to $\frak a$ and $\frak b$.  In particular this applies when $\frak a \subseteq
\frak b$, and when $\frak a = \langle g\rangle $, $\frak b = \langle h\rangle $ with $g^c \in \langle h^d\rangle$ for
some $c,d \geq 1$. Moreover, if a Noetherian ring~$R$ is $\frak b$-adically complete, and $\frak a \subseteq \frak b$, then $R$ is automatically also $\frak a$-adically complete.
\par
Thus in our situation the completion~$\wh R_i$ is also complete with respect to $f_e$ for every edge $e\in E_i$. 
\end{remark}
\begin{dfx} \label{df:correctedGRCsum}
For a level passage~$i$ and a connected component~$\Pi$ of the subcurve above it, the \emph{GRC-sum} is defined as
\[ \wh\Res_{i,\Pi} \,\coloneqq \, \sum_{e \in E_i(\Pi)} T_e^{(i)} \cdot
\Res_{q_e^-}(\eta_{-b_e}) \in \wh R_i\,,
\] where each individual residue, as defined in \ref{df:residue}, lies in $\wh R_e$, but then since $f_e$ for $e\in E_i$ lies in the ideal $\langle t_i\rangle$, this gives a natural $R$-algebra homomorphism $\wh R_e\to\wh R_i$, and we take the sum of the images under these maps.
\end{dfx}
\par
The GRC-sums have the expected behaviour under specialization:  
\par
\begin{remark}\label{le:robustsum}
Let $\wh{S}$ be a Noetherian complete  local $\wh{R}$-algebra with $t_i \in \frak m_{\wh{S}}$.  Write $\Gamma_{b'}$ for the closed-stratum graph of the base-changed family, i.e.\ the contraction of $\Gamma_b$ along the edges whose smoothing parameters are units in~$\wh{S}$; its level passages correspond to the original level passages~$k$ of $\Gamma_b$ with $t_k \in \frak m_{\wh{S}}$, among them (the image of) passage~$i$.  Then for every component $\Pi$ of $\Gamma_b$ above level passage~$i$ without marked poles, with image~$\Pi'$ in $\Gamma_{b'}$,
\[
  \big(\wh\Res^{\,\Gamma_b}_{i,\Pi}\big)\big|_\wh{S}
  \= \wh\Res^{\,\Gamma_{b'}}_{i,\Pi'} \qquad \in \wh{S} \,.
\]
\end{remark}

%%%%%%%%%%%%%
\subsection{The algebraic unplumbing construction}
%%%%%%%%%%%%%

Our next goal is to show that the GRC holds in arbitrary (including mixed) characteristic for families over complete bases which are `generically smooth' in a certain very strong sense. We begin with a slight generalisation of \cite[Lemma~3.7]{NeffWise}, to the setting of complete local rings. 
\par
\begin{lemma}\label{le:nodeantisymmetry}
Let $x$, $y$, $f$, and $U$ be as in \ref{le:normalformnode}. Suppose moreover that the base $B = \Spec \wh R$ of the family is $f$-adically complete. If $\eta \in \omega_\calX(U)$, then the residues of~$\eta$ (from \ref{df:residue}) along the two branches
of the node~$q_e$ satisfy
\begin{equation}\label{eq:nodeantisymmetry}
   \Res_{q_e^+} \eta \; + \; \Res_{q_e^-} \eta \= 0\,.
\end{equation}
More precisely, writing $\eta = g \cdot dx/x$ near~$q$ with
$g = \sum_{m,j} g_{mj} x^m y^j$, both residues are equal, up to sign,
to the diagonal sum $\sum_{j \geq 0} g_{jj} f^j$.
\end{lemma}
\begin{proof}
Write $\eta$ in terms of $x$ and $y$ and use $xy = f$ for a direct computation. 
\end{proof}
\par
From now on we fix a nuclear family $(\calX/B,\beta,\calF,\varphi)$ in $\PP \Rub_\calL$ with $B$ affine and Noetherian, and use this lemma to compare the residues at the two ends of the node, computed with the differentials at the respective levels.
\par
\begin{lemma} \label{le:nodecomparisonlong}
Let $q_e$ be a node of~$X_b$ corresponding to an edge~$e$ joining a vertex at level~$-a_e$ to a vertex at level~$-b_e$, with $a_e<b_e$. In the normal form $xy = f_e$ of \ref{le:normalformnode}, let $\{y=0\}$ be the branch at level~$-a_e$ with coordinate~$x$, and $\{x=0\}$ the branch at level~$-b_e$ with coordinate~$y$.
\par
Assume moreover that $B = \Spec \wh R$ is $f_e$-adically complete.
Then
\begin{equation}\label{eq:nodecomparison}
   {\Res}_{q_e^+} (\eta_{-a_e}) \= - T_e \cdot {\Res}_{q_e^-} (\eta_{-b_e})
   \qquad \in R \,.
\end{equation}
\end{lemma}
\par
\begin{proof}
Apply \ref{le:nodeantisymmetry} to $\eta_{-a_e}$, then use the identity $\eta_{-a_e} = T_e \eta_{-b_e}$ that is valid on the locus $\{y\ne 0\}$.
\end{proof}
\par
Versions of the following proposition have been proven and used in \cite{Bainbridge2018Compactificatio,LMS} over~$\CC$ using Stokes' theorem. Here we give a characteristic-independent version, relying on the purely algebraic `unplumbing' construction that will be provided by \ref{le:unplumbing} below.
\par
\begin{proposition} \label{prop:levelresidueidentitylong}
Let $\Theta$ be a connected component of the level~$i$ subcurve of~$X_b$.  
Suppose that $\wh{R}$ is complete with respect to the smoothing parameter of every edge going up or down from $\Theta$. 
Write $J_\Theta \subseteq P$ for the set of marked poles lying on~$\Theta$.  Then
\begin{equation}\label{eq:levelresidueidentitylong}
 \sum_{e \text{ \rm down from } \Theta}
      T_e\cdot {\Res}_{e^-} (\eta_{-b_e})
  \=  \sum_{e \text{ \rm up from } \Theta} {\Res}_{e^-} (\eta_{-i})
   \; + \sum_{j \in J_\Theta} {\Res}_{z_j} (\eta_{-i})
  \qquad \in \wh{R}\,.
\end{equation}
\end{proposition}
\par
\begin{proof}
It suffices to prove the identity over every Artinian quotient of~$\wh{R}$.  Apply \ref{le:unplumbing} (after suitably shrinking the base to satisfy the assumptions of that lemma, but then doing this for all bases suffices to check this globally) for $U$ being the complement in~$X$ of all irreducible components not belonging to~$\Theta$, and for $D=-\sum_{j \in J_\Theta} m_j z_j$ (effective, as $m_j<0$). The residue theorem on the proper curve $\calY/S$ constructed in \ref{le:unplumbing} gives (see \cite[Appendix~B]{ConradGDandBC}; stated there for smooth curves, the nodal case follows in the same way since our poles are away from the nodes)
\[
 \sum_{e \text{ up from }\Theta}{\Res}_{q_e^-}(\eta_{-i})
 \;+\; \sum_{e \text{ down from }\Theta} {\Res}_{q_e^+}(\eta_{-i})
 \;+\; \sum_{j \in J_\Theta} {\Res}_{z_j}(\eta_{-i}) \= 0\,.
\]
Applying \ref{le:nodecomparisonlong} to each
downward edge~$e$ replaces the term ${\Res}_{e^+}(\eta_{-i})$ by
$-T_e {\Res}_{e^-}(\eta_{-b_e})$, and
\ref{eq:levelresidueidentitylong} follows.  
\end{proof}
\par
\begin{corollary} \label{cor:GRCinductivelong}
Let $\Pi$ be a connected component of the subcurve above the $i$-th level passage which contains no marked pole, and let $\Pi'_1,\ldots,\Pi'_p$ be the connected components of the subcurve above the $(i-1)$-st level passage contained in~$\Pi$.  Assume that $\wh{R}$ is complete and local, and the graph under consideration is the level graph over its closed point. Then
\begin{equation}\label{eq:GRCinductivelong}
   t_i^{\ell_i}\cdot \wh\Res_{i,\Pi} \= \sum_{k=1}^{p} \wh\Res_{i-1,\Pi'_k}
   \qquad \in \wh{R}\,,
\end{equation}
where for $i = 1$ the right hand side is the empty sum.
\end{corollary}
Here, the left-hand-side naturally sits in $\wh R_i$, while the right-hand-side is naturally in $\wh R_{i-1}$. But since $\wh{R}$ is complete with respect to both $t_{i-1}$ and $t_i$, both of these completions map to $\wh{R}$.
\begin{proof}
Split $E_i(\Pi)$ according to the level of the vertex at the upper end of the edge: for $a_e = i-1$ use
 $t_i^{\ell_i} T_e^{(i)} = T_e$ and \ref{prop:levelresidueidentitylong} on each
 component $\Theta$ at level $-(i-1)$; for $a_e \le i-2$ use
 $T_e^{(i-1)} = t_i^{\ell_i}\cdot T_e^{(i)}$.  The long edges out of each $\Pi'_k$ appear on both sides of the formula and cancel. 
\end{proof}
\par
By inducting on the number of levels, from this we immediately deduce that GRC-sums vanish for smoothable families in $\PP \Rub_\calL$.
\par
The key lemma in this section is the following algebraic version of unplumbing (in the sense of \cite[Section~13]{LMS}) that allows over an Artinian base to take one or several components of the special fibre of a degenerating family and embed it into a smooth family. Sections and differential forms can likewise be extended.
\par
\begin{lemma} \label{le:unplumbing}
Let $S$ be the spectrum of an Artinian local ring with separably closed residue field $k$, and $\calX/S$ a family of prestable curves. Let $U \subset \calX$ be the complement of a union of irreducible components of the special fibre~$X_k$. Then there exists a prestable curve $\calY/S$ and a dense open immersion $U \hra \calY$, such that $\calY$ is smooth at every point not in $U$, and such that the complement $Z = \calY \setminus U$ is a union of $S$-sections.
\par
Moreover, if $\eta_U \in \omega_{\calX/S}(D)(U)$ is a family of differentials on~$U$ with poles along the (not necessarily reduced) divisor $D$ of marked sections, there is a family of meromorphic differentials $\eta \in \omega_{\calY/S}(nZ + D)$ for some~$n \in \NN$ with $\eta|_U = \eta_U$.
\end{lemma}
\par
Note that such $\calY$ is far from unique in general.
\par
\begin{proof}
We may assume without loss of generality that $\calX$ is connected and $U$ is a proper subset of~$\calX$.
\par
We first construct the special fibre of~$\calY$: let $Y_k \subseteq X_k$ be the union of the irreducible components of~$X_k$ meeting~$U_k$. Then $Y_k$ is a proper curve over~$k$ containing $U_k$ as a dense open subscheme, and every point of $Z_k\coloneqq Y_k \setminus U_k$ is a $k$-point. 
\par
Write $\TT_{Y_k} = RHom(\LL_{Y_k/k}, \ca O_{Y_k})$ for the tangent complex, where $\LL$ denotes the cotangent complex, and $H^i(Y_k, \TT_{Y_k})$ for its hypercohomology; similarly for~$U_k$. Since $Y_k$ is nodal it is l.c.i., so $\LL_{Y_k/k}$ is Zariski-locally represented by a two-term complex of finite locally free sheaves in degrees $-1$ and~$0$. Consequently $\TT_{Y_k}$ has coherent cohomology sheaves only in degrees $0$ and~$1$; the sheaf $\ca H^0(\TT_{Y_k})$ is the tangent sheaf, and $\ca H^1(\TT_{Y_k})$ is supported on the nodes of~$Y_k$, all of which lie in~$U_k$. The local-to-global spectral sequence, Grothendieck vanishing, and the vanishing of higher cohomology of coherent sheaves with zero-dimensional support together give $H^i(Y_k, \TT_{Y_k}) = 0$ for $i \geq 2$.
\par
We claim that the restriction map $H^1(Y_k, \TT_{Y_k}) \to H^1(U_k, \TT_{U_k})$ is surjective. Indeed, we have an exact sequence of hypercohomology with supports
\[
H^1(Y_k, \TT_{Y_k}) \to H^1(U_k, \TT_{U_k}) \to H^2_{Z_k}(Y_k, \TT_{Y_k}).
\]
Since $Z_k$ is a finite subset of the smooth locus, in a neighbourhood of~$Z_k$ the complex $\TT_{Y_k}$ is simply the tangent line bundle, and by excision $H^2_{Z_k}(Y_k, \TT_{Y_k})$ is the direct sum over $z \in Z_k$ of local cohomology groups $H^2_{\mathfrak{m}_z}$ over the one-dimensional local rings $\ca O_{Y_k,z}$; these vanish since $\ca O_{Y_k,z}$ is a discrete valuation ring, so its maximal ideal is principal and local cohomology with support in it can be computed by a \v{C}ech complex of length one. 
\par
Now write $\Lambda$ for the Artinian local ring with $S = \Spec  \Lambda$, choose a factorization $\Lambda = \Lambda_m \twoheadrightarrow \Lambda_{m-1} \twoheadrightarrow \cdots \twoheadrightarrow \Lambda_0 = k$ into small extensions, and set $S_j = \Spec \Lambda_j$ and $U_j = U \times_S S_j$. By induction on~$j$ we construct curves~$\calY_j$, flat over~$S_j$ and deforming~$Y_k$, together with isomorphisms $\calY_j|_{U_k} \isom U_j$ of deformations of~$U_k$, where $\calY_j|_{U_k}$ denotes the open subscheme of~$\calY_j$ supported on~$|U_k|$. Suppose $\calY_j$ has been constructed and let $I \coloneqq \ker(\Lambda_{j+1} \to \Lambda_j)$, a one-dimensional $k$-vector space. By \cite[\href{https://stacks.math.columbia.edu/tag/08UZ}{Tag 08UZ}]{stacks-project} the obstruction to the existence of a flat lift of~$\calY_j$ over~$S_{j+1}$ lies in $\Ext^2_{\ca O_{\calY_j}}(\LL_{\calY_j/S_j}, I\ca O_{\calY_j})$, which by flat base change for the cotangent complex is identified with $H^2(Y_k, \TT_{Y_k}) \otimes_k I = 0$; hence a lift~$\calY'$ exists. The restriction $\calY'|_{U_k}$ and the given $U_{j+1}$ are both lifts of $\calY_j|_{U_k} \isom U_j$, so by the second part of the same result they differ by a class in $\Ext^1_{\ca O_{U_k}}(\LL_{U_k/k}, \ca O_{U_k}) \otimes_k I = H^1(U_k, \TT_{U_k}) \otimes_k I$. Modifying~$\calY'$ by a preimage of this class under the surjection established above yields~$\calY_{j+1}$ with $\calY_{j+1}|_{U_k} \isom U_{j+1}$, completing the induction.
\par
Set $\calY \coloneqq \calY_m$. This is proper (since its closed fibre is) and is flat by construction. It is smooth at the markings on the special fibre, and hence the markings lift to $S$ by Hensel's lemma. 
\par
It remains to prove the `moreover'. Each section $s_z$ factors through the smooth locus of $\calY \to S$, hence $Z = \sum_{z \in Z_k} s_z(S)$ is an effective Cartier divisor. Since $\calY$ is Noetherian and $\omega_{\calY/S}$ is coherent this implies that 
\[
\omega_{\calY/S}(D)(U) \= \on{colim}_n \Gamma\big(\calY, \omega_{\calY/S}(nZ + D)\big). 
\]
Now $\eta_U$ is a section of the left-hand side, hence of the form $\eta|_U$ for some $\eta \in \omega_{\calY/S}(nZ+D)$ with $n$ sufficiently large.
\end{proof}
\par

%%%%%%%%%%%%%
\subsection{GRC-sums do not need completions}
%%%%%%%%%%%%%

Next we lift the GRC-sums, which we recall are linear combinations of residues given by \ref{df:correctedGRCsum}, from the completed ring to the ring itself. We continue to work with nuclear $(\calX/B, \beta, \calF, \phi)$ over an affine Noetherian base $B = \Spec  R$. Fix a level $i$ and a component~$\Pi$ of the graph above this level containing no marked pole. Recall that by definition the GRC-sum $\wh \Res_{i,\Pi}$ lies in $\wh R_i$.
\par
\begin{lemma} \label{le:inRlong}
Assume that for every $k<i$ and for every component~$\Pi'$ of the graph $\Pi$ above the $k$-th level passage, the GRC sum $\wh\Res_{k,\Pi'} = 0$ in $\wh R_k$. Then there exists a unique element $r \in R$ such that $r$ maps to $\wh\Res_{i,\Pi}\in \wh R_i$ and such that $t_i^N r = 0$ for some non-negative integer~$N$.
\end{lemma}
\par
From now on we will slightly abusively denote this element $r$ simply by $$\Res_{i,\Pi}\coloneqq r\,.$$
\par
\begin{proof}
We first show that $t_i^{\ell_i} \wh\Res_{i,\Pi} = 0 \in \wh R_i$. It is enough to show that this holds modulo $t_i^n$ for all $n$. Fix $n >0$ and observe that it suffices to check this in the completion at every maximal ideal. Let $\frak m$ be such a maximal ideal of $R/t_i^n$; it is enough to show that $t_i^{\ell_i} \wh\Res_{i,\Pi} = 0$ in the $\frak m$-adic completion $S$ of $R/t_i^n$. Now every edge not contracted by passing to $S$ has well-defined residue in $S$ since $S$ is complete local. We first suppose that $t_{i-1}$ does not map to a unit in $S$. Then we may apply \ref{cor:GRCinductivelong} to deduce that
\begin{equation}
   t_i^{\ell_i}\cdot \wh\Res_{i,\Pi} \= \sum_{k=1}^{p} \wh\Res_{i-1,\Pi'_k} \in S, 
\end{equation}
and the right hand side vanishes by our hypothesis, hence $t_i^{\ell_i} \wh\Res_{i,\Pi}= 0 \in S$ as desired. Suppose on the other hand that $t_{i-1}$ is a unit in $S$. Then $S$ is not complete with respect to $t_{i-1}$, and the right hand residues a priori have no meaning in $S$. In that case we let $j <i$ be the largest index such that $t_j$ is not a unit in $S$, in other words the edges crossing $t_j$ are not contracted by passing to $S$, and the level passages strictly between levels $i$ and $j$ are contracted. Then applying \ref{cor:GRCinductivelong} over $S$ (with the contracted graph) we find that 
\begin{equation}
  \Biggl( \prod_{l = j+1}^{i} t_l^{\ell_l}\Biggr)\cdot \wh\Res_{i,\Pi} \= \sum_{k=1}^{p} \wh\Res_{j,\Pi''_k} \in S\,,
\end{equation}
where the $\Pi''$ are the relevant components above the $j$-th level passage in the contracted graph. Then the $t_l$ for $j < l < i$ are units in $S$, hence we conclude as before. If no $j$ survives in the graph, the right-hand sum is empty and once again we have proven that $t_i^{\ell_i}\cdot \wh\Res_{i,\Pi} = 0 \in \wh R_i$ as desired. 

Now set $J_i \coloneqq \ker(\wh R_i \to \wh R_i[1/t_i])$; by the previous paragraph we know that $\wh\Res_{i,\Pi} \in J_i$. Set
\[
J := \ker(R \to R[1/t_i]) = \Ann_R(t_i^N)\qquad \text{for some~$N$}.
\]
Completion is an exact functor on finitely generated modules, and $R \to \wh R_i$ is flat, so $\Ann_{\wh R_i}(t_i^N) = J \wh R_i = J_i$. Since $t_i^N \cdot J = 0$, the $t_i$-adic topology on~$J$ is discrete, and thus $J \isom J_i$. The element 
$\wh\Res_{i,\Pi} \in J_i$ is thus the image of a unique $r \in J \subseteq R$ with $t_i^N r = 0$.
\par
To justify uniqueness we use that any such~$r$ lies in~$J$, and that $J \isom J_i \subseteq \wh R_i$ is injective.
\end{proof}
\par
\begin{remark} For the residues at an individual node, i.e., without taking the sums as for the GRC, it is in general not true that they lie in the image of $R \to \wh{R}$. Indeed, consider the universal family of elliptic curves degenerating to a nodal rational curve, that is the family $y^2=x(x-1)(x-t)$ with parameter $t$, so that the space of holomorphic differentials on each such curve is the line spanned by $dx/y$. As $t\to 0$, the family degenerates to a nodal rational curve, and the vanishing cycle maps 2-to-1 to the segment from $0$ to $t$. Thus the period over the vanishing cycle is $2 \int_0^t dx/\sqrt{x(x-1)(x-t)}$, which is a hypergeometric function of $t$, which is a power series, and not algebraic in $t$, so that it only lies in $\wh{R}$.
\end{remark}
\begin{remark}
If $R$ is integral then $R \to \wh R$ is injective, so we can simplify the lemma to simply state that $\Res_{i,\Pi} \in R \subseteq \wh R$. However, in general this lemma is the best we can do; consider the example $R = k \times k$, $f = (0,1)$ and $\Res_{i,\Pi} = (1,0)$. Then $R \to \wh R$ is the quotient by $f$, and $r$ is not unique without the condition that $f^Nr = 0$.  
\end{remark}
\par
We can now set up the defining condition of the substack of multi-scale differentials within the stack of generalized multi-scale differentials. As before, let $(\calX/B,\beta,\calF,\varphi)$ be nuclear with $B = \Spec R$ affine Noetherian.  We define, by induction on the level passage~$i$, closed subschemes
\[
B \= Z_0 \supseteq Z_1 \supseteq \cdots \supseteq Z_L
\]
as follows.  Suppose $Z_{i-1}$ has been defined and that the GRC-sums $\Res_{k,\Pi'} \in R$ vanish on~$Z_{i-1}$ for all $k<i$ (keep in mind that crucially by \ref{le:inRlong} there is no completion of $R$ here!).  Then for every component~$\Pi$ above the $i$-th level passage containing no marked pole, \ref{le:inRlong} applied to the base change of the family to~$Z_{i-1}$ produces a well-defined element $\Res_{i,\Pi} \in \Gamma(Z_{i-1},\ca O)$, and we let $Z_i \subseteq Z_{i-1}$ be the closed subscheme cut out by these finitely many elements.
\par
\begin{dfx} \label{df:GRCstaged}
We say that the \emph{GRC holds} for $(\calX/B,\beta,\calF,\varphi)$ (or simply that  $\calX/B$ \emph{satisfies the GRC}) if $Z_L = B$.
\end{dfx}

%%%%%%%%%%%%%
\subsection{The substack of multi-scale differentials and properness}
%%%%%%%%%%%%%

We now have established the desired properties of the residues that allow us to define the main player of this paper and prove that it is a proper algebraic stack.
\par
\begin{dfx} \label{def:MSDstack}
  The stack of \emph{(projectivized) multi-scale differentials} $\cat{MSD}(\mu)$ is the full substack of~$\PP \Rub_\calL$ consisting of those objects such that for any \'etale $B'\to B$ over which the pullback log curve $\calX'/B'$ is strongly nuclear, the object $(\calX'/B', \beta', \calF', \phi')$ satisfies the GRC.
\end{dfx}
\par
\begin{proposition} \label{prop:MSDstack}
The fibred category $\cat{MSD}(\mu)$ is a closed algebraic substack of $\PP \Rub_\calL$.
\end{proposition}
\begin{proof}
This can be checked locally in the \'etale topology, and there it is defined by the vanishing of finitely many functions, namely the elements $\Res_{\Pi,i} \in R$ provided by \ref{le:inRlong}.
\end{proof}
\par
\begin{proposition} \label{prop:RubLproper}
The stack $\PP \Rub_\calL$ of projectivized generalized  multi-scale differentials is proper over~$\Spec \ZZ$.
\end{proposition}
\par
\begin{proof}
The Abel-Jacobi map on the projectivized rubber space $\aj\colon \PP\Rub \to \Picabs$ is proper by combining Theorem~4.3.2 and Corollary~5.3.5 in \cite{MarcusWiseLog}.\footnote{Note that their paper is written over $\ZZ$, i.e.\ the proof does requires neither working over a field nor any hypothesis on the characteristic. Observe moreover that Marcus and Wise work throughout with the projectivized spaces, see \cite[Definition 4.2.1]{MarcusWiseLog} where $\cat{Div}$ is defined as maps to a $\GG^\trop$-torsor. Note that Marcus and Wise work with a rubber space without the subdivision condition~(2). However, our space is a root stack of theirs, and thus in particular proper over the one defined in \cite{MarcusWiseLog}, see \cite[Section~4.3]{plog}.} Consequently, the restriction of the map~$\aj$ to the closed subspace~$\PP\Rub_\mu$ is proper, too. The map $\PP\Rub_\calL \to \Mbar_{g,n}$ is obtained from this map by base change via $\phi_{\calL}$ as in \ref{def:rub_L}, and is thus proper. Since $\Mbar_{g,n}$ is proper over~$\Spec \ZZ$, the claim follows.
\end{proof}
We are now ready to prove one of our main results.
\par
\begin{thm} \label{thm:MSDproper}
The stack $\cat{MSD}(\mu)$ of multi-scale differentials is proper over~$\Spec \ZZ$. The fibre over~$\Spec \CC$ of the algebraic stack underlying $\cat{MSD}(\mu)$ agrees with the multi-scale compactification of $\PP \omoduli(\mu)$ as defined in \cite{LMS}.
\end{thm}
\par
\begin{proof}
By \ref{prop:MSDstack} the stack $\cat{MSD}(\mu)$ is a closed substack of $\PP \Rub_\calL$, which is proper over $\Spec \ZZ$ by \ref{prop:RubLproper}. A closed substack of a proper stack is proper, so the first statement follows.
\par
For the second statement, where we are now working over $\Spec\CC$ and can thus use complex geometric language, we use the main result of \cite{plog} to identify the algebraic stack underlying $\cat{Rub}_\calL$ with the space of generalized multi-scale differentials as in \cite[Definition~3.8]{plog}, which is \cite[Definition~11.2]{LMS} without the GRC. It remains to show that the GRC in \cite[Definition~11.2.(4)]{LMS} agrees with~\ref{eq:GRC}.
\par
The former is for any fixed~$i$ a condition on the periods of the differentials at levels below~$-i$, for each integral relation $\sum \alpha_e\gamma_e = 0$ in homology of a Riemann surface~$\Sigma$. Here~$\gamma_e$ is the vanishing cycle corresponding to the edge~$e$, and the coefficient tuple $\alpha = (\alpha_e)_{e \in E^v(\Gamma)}$ is supported on vertical edges~$e$ with $\ell(e^-) \leq -i$.  The latter is the same condition for $\alpha_e = 1$ precisely on the boundary curves of the subsurface $\Sigma_\Pi$ corresponding to a component~$\Pi$ above the $i$-th level passage.
\par
We first claim that any relation $\sum \alpha_e\gamma_e = 0$ stems from a function $c\colon V(\Gamma)\to\QQ$ vanishing at every vertex carrying a marked pole, where the~$\alpha_e$ are obtained from $c$ by setting $\alpha_e = c_{v^-(e)} - c_{v^+(e)}$. To see this, decompose $\Sigma$ into the subsurfaces $\Sigma_v$ for each vertex $v \in V(\Gamma)$, glued along annuli~$A_e$ with core curves~$\gamma_e$. In $H_1(\Sigma_v\setminus P_s,\QQ)$ the classes of the boundary circles and of the loops around the punctures satisfy exactly one relation, namely that their sum vanishes. Consider the Mayer--Vietoris sequence for
\bes
\Sigma\setminus P_s = \Bigl(\bigsqcup_v \Sigma_v \setminus P_s\Bigr)\,\cup\,
\Bigl(\bigsqcup_e A_e\Bigr)\,.
\ees
A class $\sum_e\alpha_e\gamma_e$ vanishes if and only if it is the image of a tuple of boundary circles whose coefficients are constant on the boundary circles of each~$\Sigma_v$, say equal to~$c_v$. Moreover, $c_v = 0$ whenever $\Sigma_v$ contains a puncture, since then the boundary classes of $\Sigma_v$ are linearly independent. The coefficient of $\gamma_e$ in such a relation is then equal to $c_{v^-(e)} - c_{v^+(e)}$.
\par
Second, we observe that any such relation with $\alpha$ supported on vertical edges~$e$ with $\ell(e^-) \leq -i$ stems from a function~$c$ that is constant on each connected component~$\Pi$ above the $i$-th level passage and otherwise supported on vertices~$v$ at levels~$\leq -i$ carrying no marked pole. The claimed residue condition now is the sum of the expression in~\ref{eq:GRC} for each~$\Pi$ together with~\ref{prop:levelresidueidentitylong} (or just Stokes' theorem) for each such~$v$.
\end{proof}

%%%%%%%%%%%%%
\subsection{Proofs of the technical lemmas}\label{sec:tech_proofs}
%%%%%%%%%%%%%

\begin{proof}[Proof of \ref{le:normalformnode}]
By strong nuclearity, $\delta_e$ has a lift $D_e\in\M_B(B)$, and we let $f\coloneqq\alpha(D_e)\in R$ be the corresponding smoothing parameter for the edge~$e$.
\par
We consider first the case where $f=0$. Let $\calX' \to \calX$ be the blowup (equivalently, partial normalisation) at the section~$j$ of $\calX/B$ corresponding to $e$. Since $e$ is vertical, the two branches of~$\calX$ at~$e$ are separated on a Zariski neighbourhood of~$e$. Indeed, let $a$, $b$ be the generators of $\ghost_{\calX}$ at~$e$ corresponding to the two branches, with $a+b=\delta_e$ and $a$ vanishing on the upper branch; a priori they are defined on an \'etale neighbourhood $W\to\calX$ of~$e$. After shrinking~$W$ we have $\kappa_e\,a=\beta(v^+)-\beta$ on~$W$, where $v^+$ is the upper vertex, and the right-hand side is pulled back from~$\calX$. Hence the two pullbacks of~$a$ to $W\times_\calX W$ agree after multiplication by $\kappa_e\neq0$, so agree as $\ghost^{\gp}_{\calX}$ is torsion-free, and $a$ and $b$ descend to a Zariski neighbourhood of~$e$. 
(For a horizontal edge this fails, e.g.\ for $y^2=x^2(1+tx)$ over $\CC[[t]]$.) Let $\calX_1 \neq \calX_2$ be the two branches of $\calX$ meeting at $e$, i.e.\ the closed subschemes of this neighbourhood where the image under~$\alpha$ of a lift of~$b$, resp.~$a$, vanishes, with inverse images $\calX_i'$ in $\calX'$. Let~$U_i$ be a smooth open neighbourhood of the inverse image $e_i$ of $e$ in $\calX_i'$ on which $e_i$ is a principal divisor, say $e_i = \on{div} h_i$; this exists because of our `strongly nuclear' assumption. We take $U \coloneqq U_1 \cup U_2$ and we define~$x$ to be the function which is~$h_1$ on~$U_1$ and~$0$ on~$U_2$ and we let~$y$ to be the function which is~$0$ on~$U_1$ and~$h_2$ on~$U_2$.
\par
We now treat the case where $f \neq 0$. Let $Z$ be the closed subscheme of~$B$ where $f=0$. The considerations above for the case $f=0$ give us an open neighbourhood~$U_Z$ of~$e$ in~$\calX_Z = \calX \times_B Z$ and functions $x_Z$, $y_Z$ on $U_Z$ with the desired behaviour.
\par
We let $U$ be an open neighbourhood of $e$ in $\calX$ such that $U\times_\calX \calX_Z \subseteq U_Z$, and such that there exist functions $x$, $y$ on $U$ restricting to $x_Z$ and $y_Z$ on $U_Z$. Properties (2) and (3) only see what happens over $Z$, and so hold automatically for $x$ and $y$, but property (1) may fail.
\par
It remains to show that $xy$ differs from $f$ by multiplication by a unit in~$\calO_{\calX,e}$. Since $\calX/R$ is of finite type, it is enough to treat the case where $R$ is local. We know that $xy \in \langle f\rangle$, say $xy = fs$. Here $s$ is not unique, but it does have a unique image $\bar s \in \ca O_{\calX,e}/\Ann_{\ca O_{\calX,e}}(f)$. Suppose we can show $\bar s$ is a unit. Then since $f \neq 0$ we know that $\Ann_{\ca O_{\calX,e}}(f) \sub \frak m_{\ca O_{\calX,e}}$, so $\bar s$ maps to a unit modulo $\frak m_{\ca O_{\calX,e}}$, hence~$s$ was itself a unit.
\par
To show that $\bar s$ is a unit, it is enough to show that this is true after passing to the completion~$\wh R$ of~$R$ at its maximal ideal. After also completing~$\calX$ at~$e$ we obtain $\wh {\ca O}_{\calX, e} = \wh R[[u,v]]/(uv - f)$ with images $x$, $y \in \wh O_{\calX, e}$. Up to multiplying by units in~$\wh{\ca O}_{\calX,e}$ we know that~$x$ and~$y$ are equal to~$u$ and~$v$ modulo $f$; say $x-u = fh$ and $y-v = fh'$. Then
$$xy \= (u + fh)(v + fh') \= uv + fuh' + fvh + f^2hh' \= f(1 + uh' + vh + fhh')$$
where $uh' + vh + fhh'$ lies in the maximal ideal of $\wh \calO_{\calX, e}$. Consequently, $1 + uh' + vh + fhh'$ is a unit in $\wh \calO_{\calX, e}$. Now $1 + uh' + vh + fhh'$ necessarily has image in $\ca O_{\calX,e}/\Ann_{\ca O_{\calX,e}}(f)$ equal to~$\bar s$, hence~$\bar s$ is a unit as required.
\end{proof}
\par
The lifting argument in the following proof is analogous to that in \cite[Proposition~3.2]{NeffWise}.
\par
\begin{proof}[Proof of \ref{le:powerseries}]
  We first establish the isomorphism modulo $I = \langle f\rangle$. In fact we construct an isomorphism between $(\wh R/I)[[v]]$ and the completion of the blowup~$\calX'_e$ along the section~$j$: the point is that $\calX'_e$ (after throwing out the other component which never matters) is a smooth curve over $\Spec(\wh R/I)$ with a section~$j$. Then given this isomorphism, after inverting $y$ and $v$ we get the desired isomorphism between $\wh R/I((v))$ and $\wh A/I[1/y]$. 
\par
We now need to lift from an isomorphism modulo $I$ to an isomorphism modulo $I^n$ for all $n$, and hence (by compatibility of the lifts) to an isomorphism over $\wh R$. In the commutative diagram
\[
\begin{tikzcd}
  \wh A/I[1/y] = \wh R/I((v))  & \wh R((v)) \ar[l] \\
\wh A[1/y] \ar[u] & \wh R \ar[l] \ar[u]\,, 
\end{tikzcd}
\]
we build a commuting diagonal map $\wh R((v)) \to \wh A[1/y]$ by sending~$v$ to~$y$. To check this is well-defined, given a Laurent series $g \in \wh R((v))$, we multiply by a suitable power of~$v$ to obtain a power series, then send this to the corresponding power series in~$y$. This series converges since~$y$ lies in the ideal of definition of~$\wh A$. 
  \par
  Now we show that this map induces an isomorphism between the corresponding $I$-adic completions, by checking this modulo $I^n$ for all~$n$, via induction on~$n$. For every~$n$ the flatness of $\wh A[1/y]$ and of~$\wh R((v))$ over~$\wh R$ yields commuting diagrams
\begin{equation}
  \begin{tikzcd}
0 \ar[r] & I^{n-1}/I^n \otimes_{\wh R/I} \wh A/I[1/y] \ar[r] &  \wh A/I^n[1/y] \ar[r] & \wh A/I^{n-1}[1/y] \ar[r] & 0\\
0 \ar[r]& I^{n-1}/I^n \otimes_{\wh R/I} \wh R/I((v)) \ar[r]\ar[u] &  \wh R/I^n((v)) \ar[r] \ar[u]& \wh R/I^{n-1}((v)) \ar[r] \ar[u] & 0
\end{tikzcd}
\end{equation}
with exact rows, and the left and right vertical arrows being isomorphisms. Hence the middle arrow is also an isomorphism. 
\end{proof}
\par

%%%%%%%%%%%%%%%%%%%%%%

%%%%%%%%%%%%%%%%%%%%%%
%\input{sec_MSD}
%%%%%%%%%%%%%%%%%%%%%%

%%%%%%%%%%%%%%%%%%%%%%%%%%%%%%%%
% !TEX root = multi_pos_char.tex
%%%%%%%%%%%%%%%%%%%%%%%%%%%%%%%%%%%%%%%%%%%%%%%%%%%%%%
\section{Smoothness of the space of multi-scale differentials} \label{sec:smoothness}
%%%%%%%%%%%%%%%%%%%%%%%%%%%%%%%%%%%%%%%%%%%%%%%%%%%%%%

The goal of this section is to prove \ref{intro:smooth}.
\par
In \ref{sec:interior} we work with the unprojectivized strata. At the boundary we work with the projectivized space $\PP\Rub_\calL$, which contains $\cat{MSD}(\mu)$, and deduce the smoothness of the multi-scale space from that of the ambient space of rubber differentials. Since in characteristic~$p$ these stacks may have infinitesimal automorphisms (when $p$ divides some $\ell_i/\kappa_e$), we compute tangent spaces on smooth atlases, where they have their usual meaning.

%%%%%%%%%%%%%%%%%%%%%%%%%%%%%%%%%%%%%%%%%%%%%%%%%%%%%%
\subsection{In the interior of the moduli space} \label{sec:interior}
%%%%%%%%%%%%%%%%%%%%%%%%%%%%%%%%%%%%%%%%%%%%%%%%%%%%%%

The smoothness of strata of differentials is a classical fact in the complex-geometric context, usually tied to the existence of period coordinates. We revisit this, with an eye on a fixed algebraically closed field~$k$ of arbitrary characteristic. Let in this section
\be
N \coloneqq N(\mu) \coloneqq \begin{cases} 2g-1 + n \quad &\text{if $\mu$ is of holomorphic
type, i.e.\ all $m_i \geq 0$} \\
2g-2+n \quad &\text{if $\mu$ is of meromorphic type, i.e.\ if some $m_i < 0$.} \\
\end{cases}
\end{equation}
\par
\begin{proposition} \label{prop:tangentdim}
If $\Char(k)=0$, the tangent space to the (unprojectivized) stratum~$\omoduli(\mu)_k$  at any $(X,\eta)\in \omoduli(\mu)_k$ has dimension~$N(\mu)$.
\par
If $\Char(k) = p$, then the tangent space to $\omoduli(\mu)_k$  at $(X,\eta)$ has dimension~$N(\mu)$ if and only if
\begin{equation}\label{eq:Kmup}
K_{\mu,p}(X) \coloneqq H^0(X,\calO_X(\mu\bfz) \cap k(X)^p)
\ee
is zero for meromorphic types~$\mu$, resp.\ consists only of the constant functions for holomorphic types~$\mu$. 
\end{proposition}
\par
Recall the definition of $M^+$ and $M^-$ from~\ref{eq:Mpm}.
\par
\begin{corollary} \label{cor:smoothCharLarge}
The unprojectivized stratum $\omoduli(\mu)_k$ is smooth of dimension $N(\mu)$ if $\Char(k)=0$. 
\par
In characteristic $p=\Char(k)>0$, the stratum is smooth of dimension $N(\mu)$ unless there exists some $d\in \ZZ_{\ge 2}$ such that $M^+\ge d\cdot p\ge M^-$. If there is no such~$d$, then moreover $\omoduli(\mu)$ is smooth over $\Spec\ZZ_{(p)}$ at every point of characteristic~$p$.
\end{corollary}
\par
Note that if $g=0$, then $M^+=M^--2<M^-$, and thus the condition in the second sentence of the corollary is never satisfied. Hence, as expected, all genus zero strata, which are isomorphic to total spaces of line bundles over the moduli spaces of rational curves $\calM_{0,n}$, are smooth.
\par
The condition in the corollary is far from being if and only if. With some work, the argument in the proof below can be sharpened to slightly better numerical conditions. However, even with the best possible numerics there is still no guarantee that this is an only if condition, and we discuss various specific examples in \ref{sec:examples}. 
\par
\smallskip
The details of the start of the following argument are in \cite{kdiff}. The argument of Polishchuk (and Schmitt for higher order differentials) arrives at the same conclusion about the Lie derivative in \cite[Lemma~2.6]{schmittDimTh}.
\par
\begin{proof}[Proof of \ref{prop:tangentdim}] The dimension of the tangent space at $(X,\eta)$ is
\begin{equation}
\dim T_{(X,\eta)} \omoduli(\mu) = 2g -2 + n + \dim \coker(L)\,,
\end{equation}
where
\begin{equation}
L: H^1(X, T_X(-\bfz)) \to H^1(X,K_X(-\mu\bfz)), \qquad
s \mapsto \calL_\eta(s)\,,
\end{equation}
and where $\calL_\eta$ is the Lie derivative, which in general for
$\xi=a(z)dz$ is given by
\begin{equation}\label{eq:Liederi}
 \calL_\xi\Bigl(b(z)\tfrac{\partial}{\partial z}\Bigr) \= (a'b+ ab')dz\,.
\end{equation}
This follows from first showing that the tangent space is given by the hypercohomology group
\be
T_{(X,\eta)} \omoduli(\mu) \cong \HH^1\Bigl(T_X(-\bfz) \to
K_X(-\mu\bfz)\Bigr)\,,
\end{equation}
where the map in the complex is the Lie derivative, and then applying the long exact sequence for hypercohomology. By Serre duality the dimension of the cokernel of~$L$ is equal to the dimension of the kernel of the map $H^0(L^\vee)$, where
\be
L^\vee: \calO_X(\mu\bfz) \to K_X^2(\bfz), \qquad c \mapsto -dc\cdot \eta\,.
\end{equation}
\par
The kernel of the map~$L^\vee$ consists of those functions whose derivative vanishes. In characteristic zero this is exactly the locally constant functions. In characteristic $p>0$ this is exactly the functions which are $p$-th powers, using that $X$ is smooth and applying \cite[Cor 2.1.18]{Illusie_de_rham_witt}.
\end{proof}
\par
\begin{proof}[Proof of \ref{cor:smoothCharLarge}] 
  We first show that $\PP \omoduli(\mu)$ is locally cut out of $\moduli[g,n]$ by $g$ equations if $\mu$ is of meromorphic type, resp.\ by $g-1$ equations if $\mu$ is of holomorphic type. In the meromorphic case $\PP\omoduli(\mu)$ is the locus where the line bundle~$\calL_\mu$ is trivial, i.e.\ the preimage of the zero section of the relative Picard space, which is smooth of relative dimension~$g$. In the holomorphic case with $g\geq 2$, let $D=\mu\bfz$ and consider the evaluation map
\begin{equation}
\mathrm{ev}\colon \pi_*\omega \to \pi_*\bigl(\omega/\omega(-D)\bigr)
\end{equation}
of vector bundles of ranks $g$ and $2g-2$ (compare \cite[Lemma~2.1]{PolishchukEffective}). Then $\PP \omoduli(\mu)$ is the locus where $\mathrm{ev}$ has rank at most~$g-1$: a non-zero element of the kernel is a section of the degree-zero bundle $\omega_X(-D)$, hence trivializes it, so the kernel has dimension exactly one. Consequently $\mathrm{ev}$ has an invertible $(g-1)$-minor near every point of this locus, and after row and column operations the locus is cut out by the $g-1$ remaining entries of a single column. For $g=1$ we simply have $\PP\omoduli(\mu)=\moduli[1,n]$.
\par
By Krull's principal ideal theorem, every local ring of $\omoduli(\mu)_k$ thus has dimension at least~$N$, and every local ring of $\omoduli(\mu)_{W(k)}$ at a point of characteristic~$p$ has dimension at least~$N+1$ (the extra~$1$ accounting for the scaling of the differential). Hence $\omoduli(\mu)_k$ is smooth at every point where its tangent space has dimension~$N$. If $\Char(k)=p$ with Witt vectors $W(k)$, then at such a point~$x$ the completed local ring of $\omoduli(\mu)_{W(k)}$ is a quotient of $W(k)[[z_1,\dots,z_N]]$, a regular local domain of dimension $N+1$ (lift a basis of the cotangent space of the special fibre, and apply Nakayama's lemma), and has dimension at least $N+1$; so the quotient map is an isomorphism and $\omoduli(\mu)$ is smooth over $\ZZ_{(p)}$ at~$x$.
\par
\ref{prop:tangentdim} implies that the tangent space has dimension strictly greater than~$N$ only if there exists a non-constant function~$h$ with $h^p \in H^0(X,\calO_X(\mu\bfz))$.
\par
In words, this means that $h^p$ must have a zero of order at least $-m_j$ at each marked pole~$z_j$, can have a pole of order at most~$m_j$ at each marked zero, and must be holomorphic elsewhere. In particular, for the holomorphic strata, when all~$m_j\ge 0$, there are no required zeroes of~$h$. Since the function~$h^p$ vanishes at each pole to order at least~$-m_i$, it follows that $\deg (h^p)\ge M^-$. Similarly, as $h^p$ has a pole of order at most $m_i$ at each zero, and no other poles, it follows that $\deg (h^p)\le M^+$. Since $d\coloneqq\deg h\ge 2$ for any curve of genus $g>0$, it follows in particular that such an~$h$ can exist only if there exists $d\in\ZZ_{\ge 2}$ such that $M^+\ge d\cdot p\ge M^-$.
\end{proof}
\par
The proof actually shows that the stratum is smooth in $\Char(k) = p$ unless there exists some $d \in \ZZ_{\geq 2}$ such that

\begin{equation}\label{eq:refinedMpm}
\sum_{j: m_j > 0} \Bigl\lfloor \frac{m_j}p \Bigr\rfloor \geq d \geq  \sum_{j: m_j < 0} \Bigl\lceil \frac{-m_j}p \Bigr\rceil\,,
\end{equation}
which is a slightly stronger numerical statement than that given in the corollary, due to rounding.

%%%%%%%%%%%%%%%%%%%%%%%%%%%%%%%%%%%%%%%%%%%%%%%%%%%%%%
\subsection{Deforming residues} \label{sec:defores}
%%%%%%%%%%%%%%%%%%%%%%%%%%%%%%%%%%%%%%%%%%%%%%%%%%%%%%

The proposition in this section will be used at the end of the proof of \ref{intro:smooth} to show that the tangent space to the space of multi-scale differentials is sometimes smaller than the tangent space to $\PP \Rub_\calL$, by exhibiting deformations that make residues become non-zero.
\par
Recall that $k$ is an algebraically closed field of char $p \ge 0$, and let $(X_0,\bfz_0)$ be a smooth proper connected curve over~$k$. Let~$\eta_0$ be a rational differential on~$X_0$ of type~$\mu$. Denote by $r_0 \in k^P$ the vector of residues of~$\eta_0$. Let $R \coloneq k[t]/t^2$, and set $S \coloneqq \Spec R$. 
\par
\begin{proposition} \label{prop:defores}
Suppose $p=0$ or $p > \max_i (m_i)$. Let $r \in R^P$ summing to~$0$ be a deformation of $r_0$. Then there exists a deformation $(\calX/S, \bfz)$ of the marked curve $(X_0, \bfz_0)$, and a rational differential $\eta$ on $\calX/S$ of type~$\mu$, deforming $\eta_0$, such that the residues of~$\eta$ are given by~$r$. 
\end{proposition}
\par
\begin{proof}[Proof of \ref{prop:defores}]
Define $r'\in k^P$ by $r = r_0 + tr'$. Let $\eta'$ be a differential on $X_0$ with a simple pole of residue $r'$ at each $z_i$ with $i \in P$, with no other poles, and with arbitrary zeros (this exists by Riemann-Roch). Then the perturbed differential $\tilde \eta \coloneqq \eta_0 + t \eta'$ on the trivial deformation $X_0\times_{\Spec k} S$ has the required poles and residues, but the divisor of its zeros need not be of type~$\mu$: the zero of~$\eta_0$ at~$z_j$ of multiplicity~$m_j>1$ may break into several nearby zeros of~$\tilde\eta$ of lower multiplicities. Our goal is to modify this trivial deformation so that these lower multiplicity zeros are merged back together.
\par
To this end, we let~$Z_j \subset X_0 \times_{\Spec k} S$ be the image of the section~$z_j$, we write $Z = \sqcup_{j \in P^c} Z_j$ and we let~$U$ be the complement of $Z$ in $X_0 \times_{\Spec k} S$. For each zero $z_j$ let $U_j$ be the spectrum of the completion of the local ring of $X_0 \times_{\Spec k} S$ at~$Z_j$ with respect to the closed subscheme~$Z_j$. We choose an isomorphism $\psi_j\colon \Spec R[[x]]\isom U_j$, yielding an isomorphism $\psi_j'\colon \Spec R[[x]][x^{-1}]\isom V_j \coloneqq U_j \times_{X_0\times S} U$. We abbreviate
by $\psi_{j,0}  = \psi_{j}|_{\Spec k[[x]]}$ the restriction to the special fibre.
\par
\smallskip
Next we modify the trivial deformation $X_0\times_{\Spec k} S$ appropriately in an infinitesimal neighbourhood of the zero sections $Z_j$. Observe that given $v \in k((x))$, we can define an $R$-algebra automorphism
\bes
\phi_v\colon R((x)) \isom R((x));  \quad f \mapsto f + t \frac{\partial f}{\partial x} v. 
\ees
We can pull back differentials along such a map, and the pullback is given simply by
\begin{equation}\label{eq:diffpull}
    \phi_v^*(f dx) \= f dx + t\frac{\partial (fv)}{\partial x}dx. 
\end{equation}
Since $\eta_0$ vanishes at~$z_j$ to order exactly $m_j$, we see that $\psi_{j,0}^*\eta_0 = f_jdx$ for some $f_j \in x^{m_j} k[[x]]^\times$. On $U_j \cap X_0$ we write the pullback as $\psi_{j,0}^*\eta' = a_j dx$ with $a_j \in k[[x]]$. 
\par
\textbf{Claim:} There exists $v_j\in k[x^{-1}]$, a polynomial in $x^{-1}$, such that
\begin{equation}\label{eq:order_m_i}
\frac{\partial (f_jv_j)}{\partial x}  + a_j \in x^{m_j} k[[x]]\,. 
\end{equation}
From the claim and formula \cref{eq:diffpull} it follows that if we restrict $\tilde \eta$ to $U_j$ and then pull back along $\phi_j \coloneqq \phi_{v_j}$, we obtain a differential form $\phi_j^* \tilde \eta|_{U_j}$ vanishing to order~$m_j$. 
\par
To prove the claim we make essential use of the inequality $p > m_j$. Write $a_j'$ for $a_j\!\! \mod x^{m_j}$, i.e.~for the truncation of~$a_j$ where we remove all terms of degree $\ge m_j$ in~$x$. Since $p > m_j$, we can formally integrate this polynomial with respect to~$x$, obtaining a new polynomial $\tilde a_j$ of degree up to $m_j<p$ in $x$, and we set $v'_j \coloneqq - f_j^{-1} \tilde a_j \in k((x))$, observing that this $v'_j$ satisfies \ref{eq:order_m_i}. Letting~$v_j$ be the part of~$v_j'$ with non-positive exponents, we see that~$v_j$ still satisfies \ref{eq:order_m_i}, proving the claim.
\par
\smallskip
The second step is to define the deformation $\calX$ by glueing in the $U_j$ to $U$, for all indices $j \in P^c$ corresponding to zeros, via the automorphism $\phi_j$ on the overlap $V_j$. To ease notation we pretend that there is just one such index~$j$ rather than writing the disjoint union over $j$ everywhere. We define a diagram with objects $U$, $U_j$ and $V_j$, and with morphisms the inclusion of~$V_j$ into $U_j$ and the composite of $\phi_j$ with the natural map from $V_j$ to $U$:
\begin{equation}\label{eq:colim_diagram}
U \longleftarrow V_j \xleftarrow{\phi_j} V_j \hookrightarrow U_j.
\end{equation}
We define $\calX$ to be the colimit of this diagram in the category of schemes. We will verify below in \ref{le:colimit} that this colimit exists, and that $\calX$ is a deformation of $X_0$. With this in hand, $U$ is a dense open of~$\calX$ and we can view $\tilde \eta$ as a differential on $U$ (hence a rational differential on $\calX$). It has zeros, poles, and residues of precisely the required forms: for the poles this is immediate for $\tilde \eta$ and we have not perturbed $\tilde \eta$ near poles, so that the residues are also given by $r$; for the zeros this is \ref{eq:order_m_i}, where the marked section is given in these coordinates by $x=0$.
\end{proof}
\par
We now isolate the patching lemma in a slightly more general setup than needed above. Let $(X_0,\bfz_0)$ be a smooth proper connected curve over $k$, and let $R = k[t]/t^2$ and $S = \Spec R$ as before.
\par
We aim to modify the trivial family~$X_{0,S} =  X_0 \times_{\Spec k} S$ by changing an infinitesimal neighbourhood of the images $Z_j \subset X_{0,S}$ of the sections~$z_j$ for $j \in J \subset \{1,\ldots,n\}$.
\par
More precisely, write $Z = \sqcup_{j \in J} Z_j$ and we let~$U$ be the complement of $Z$ in the trivial family $X_{0,S}$. For each zero $z_j$, we choose a uniformiser $x_j$ and let $U_j = \Spec R[[x_j]]$, a formal neighbourhood of the section~$z_j$ in the trivial family. Finally, let $V_j = \Spec R((x_j))$ be the punctured formal neighbourhood of $Z_j$. By definition $V_j$ is an open subscheme of $U_j$, and it maps to $U$ via the natural (flat) map.
\par
\begin{lemma} \label{le:colimit}
Given a collection $\phi_j \in \Aut(V_j/S)$, for $j \in J$, of automorphisms of the punctured infinitesimal neighbourhoods  of the form
\bes
\varphi_j(x_j) = x_j + t v_j, \qquad v_j \in k[x_j^{-1}]
\ees
there is a unique family of smooth proper pointed curves $(X/S,\bfz)$ with special fibre~$(X_0,\bfz_0)$, which is a pushout of
\begin{equation}\label{eq:colim_diagramlemma}
  U \longleftarrow \bigsqcup_{j \in J} V_j \xleftarrow{\phi_j} \bigsqcup_{j \in J} V_j \hookrightarrow \bigsqcup_{j \in J} U_j
\end{equation}
in the category of schemes.  Moreover $U_j \setminus V_j$ defines a collection of sections~$z_j$ of~$X/S$, which agree in the special fibre with $(\bfz_0)_j$ for all $j \in J$.
\end{lemma}
\par
\begin{remark}\label{rem:colim_aff_vs_not}
In the proof below we will construct our deformation by gluing local deformations. Formally, this gluing will be constructed as a colimit of schemes. We will end up computing a colimit of affine schemes, but we warn the reader that the colimit computed in the category of affine schemes is \emph{not} automatically the same as the colimit computed in schemes. For example, the diagram of rings 
\begin{equation}
    k[x] \xrightarrow{x \mapsto x} k[x, x^{-1}] \xleftarrow{x \mapsto x^{-1}} k[x]
\end{equation}
has limit $k$, and thus the colimit in the category of affine schemes of the corresponding diagram of affine schemes is a point (since anti-equivalences take limits to colimits). However, the colimit in the category of schemes of this diagram of affine schemes is $\PP^1_k$. 
\end{remark}
\par
\begin{proof} We will work locally, shrinking $U$ to a punctured affine neighbourhood of a single marked zero. Every scheme in \ref{eq:colim_diagramlemma} is then affine, and we start by computing the colimit in the category of affine schemes. 
\par
For this local calculation we reduce to the case where $X_0 = \Spec k[x]$, $U = \Spec R[x, x^{-1}]$, and $U_j = \Spec R[[x]]$. The automorphism $\phi_j$ sends $x \mapsto x + tv_j$. The colimit in affine schemes is the spectrum of the limit of the opposite diagram of rings: 
\begin{equation}
R[x, x^{-1}] \xrightarrow{x \mapsto x + tv} R((x)) \xleftarrow{x \mapsto x} R[[x]]
\end{equation}
(this is a fibre product of rings). We claim that this limit is the sub-$R$-algebra of $R[x, x^{-1}]$ generated by $x - t v$. Indeed, both maps are injective, and thus the limit is simply the intersection of these two subrings. The left-hand map can be rewritten as $f \mapsto f + \frac{df}{dx} tv$, and writing $f = f_0 + f_1t$ with $f_i \in k[x, x^{-1}]$, the condition to lie in the limit is that $f_0 \in k[x]$ and $f_1 + \frac{df_0}{dx}v \in k[x]$. Certainly the fibre product contains $x - tv \in R[x, x^{-1}]$, so by subtracting the polynomial $f_0(x - tv)$ in $x - tv$ we can assume $f_0 = 0$. The second condition then just says that $f_1 \in k[x]$, and so $f = tf_1(x) = tf_1(x - tv)$ (as $t^2 = 0$) is a polynomial in $x - tv$. This proves the claim.  
\par
In particular, the fibre product of rings is a polynomial ring in one variable over $R$. The corresponding coproduct in affine schemes is the spectrum of this polynomial ring, and so is a smooth curve $X^{\mathrm{aff}}$, which is a deformation of $X_0$. Thus for the fibre coproduct in the category of affine schemes:
\begin{equation}
\begin{tikzcd}
X^{\mathrm{aff}} & U \ar[l]\\
U_j \ar[u] & V_j\ar[l] \ar[u]
\end{tikzcd}
\end{equation}
the horizontal arrows are open immersions, and the vertical ones are flat. It remains to check that this is also the fibre coproduct in the category of schemes (see the warning in \ref{rem:colim_aff_vs_not}). Given a solid diagram of schemes 
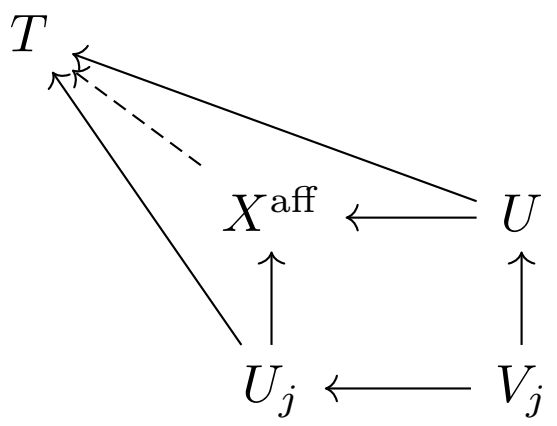
\begin{equation}
\begin{tikzcd}
T &&\\
& X^{\mathrm{aff}} \ar[ul, dashed]& U \ar[l]\ar[llu]\\
& U_j \ar[u]\ar[uul] & V_j\ar[l] \ar[u]
\end{tikzcd}
\end{equation}
we need to show there is a unique dashed arrow (uniqueness is clear). Let $t \in T$ be the image of the closed point of $U_j$, and let $W$ be an affine neighbourhood of $t$ in $T$, so that the image of $U_j$ is contained in $W$. Then the pullback  $W'$ of $W$ to $U$ is affine open. Writing $W''$ for the open subset of $X^{\mathrm{aff}}$ consisting of $0$ and $W'$, we have an induced map $W'' \to W\subseteq T$ by the pushout property for affine schemes (which still holds after restricting to some affine opens) applied to the diagram 
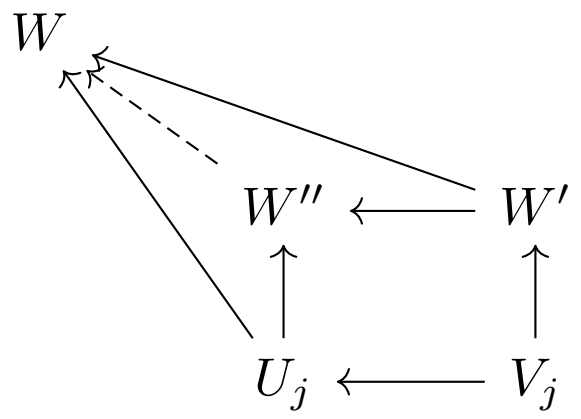
\begin{equation}
\begin{tikzcd}
W &&\\
& W'' \ar[ul, dashed]& W' \ar[l]\ar[llu]\\
& U_j \ar[u]\ar[uul] & V_j\ar[l] \ar[u]
\end{tikzcd}
\end{equation}
On the other hand, on the complement of $0$, the map $V_j \to U_j$ is an isomorphism, and thus on that open we also have a map $X^{\mathrm{aff}} \to T$, and moreover these maps agree on the overlap of their domains. 
\end{proof}

%%%%%%%%%%%%%%%%%%%%%%%%%%%%%%%%%%%%%%%%%%%%%%%%%%%%%%
\subsection{At the boundary} \label{sec:boundary}
%%%%%%%%%%%%%%%%%%%%%%%%%%%%%%%%%%%%%%%%%%%%%%%%%%%%%%

To prove smoothness of $\cat{MSD}(\mu)$ at the boundary points, we consider the tangent map to the Abel-Jacobi map and aim to show that it is surjective. For this purpose we will describe two kinds of deformations: deformations of the underlying pointed curve without touching vertical nodes, and deformations of the log structure, which together will provide enough deformations to cut out $\Rub_\calL$ inside $\Rub_\mu$. The residue deformations built in the previous section will then suffice to decrease the dimension of the tangent space to $\cat{MSD}(\mu)$ even further and conclude smoothness.
\par
Our starting point is:
\par
\begin{proposition} \label{prop:ambient}
The ambient space $\Rub_\mu$ is smooth of dimension $3g-3+n$.
\end{proposition}
\par
More generally, for any level graph~$\Gamma$ let $\Rub(\Gamma) \subset \Rub_\mu$ be the closed substack  of rubber differentials where the underlying level graph is a degeneration of~$\Gamma$ and where the nodes corresponding to edges crossing a level passage of~$\Gamma$ are persistent, i.e.,~cut out by the equation $t_i = 0$. We also require the nodes corresponding to horizontal edges of~$\Gamma$ to be persistent, i.e.\ their smoothing parameters vanish, so that near a point whose level graph is~$\Gamma$ the substack $\Rub(\Gamma)$ is cut out by the $L(\Gamma)+H(\Gamma)$ level rescaling parameters and horizontal smoothing parameters.
\par
\begin{proposition} \label{prop:ambientGamma}
The stack $\Rub_\mu(\Gamma)$ is \'etale locally a union of smooth branches of dimension $3g-3+n-L-H$, one for each contraction of the local level graph to~$\Gamma$, where $L=L(\Gamma)$ is the number of level passages of~$\Gamma$ and $H=H(\Gamma)$ is the number of horizontal nodes. In particular it is smooth near points whose level graph is exactly~$\Gamma$.
\end{proposition}
\par
\begin{proof}[Proof of \ref{prop:ambient} and \ref{prop:ambientGamma}]
The first statement is \cite[Theorem~2.4]{plog}, so we omit the details. Note that the proof there is written to be valid in arbitrary characteristic, even though the remainder of the article restricts to characteristic zero. The key computation is that the minimal monoids of $\Rub_\mu$ are free. Indeed, they are freely generated by the levels and the lengths of the horizontal edges. From there we conclude using the fact that the space of rubber maps of Marcus and Wise \cite{MarcusWiseLog} is log smooth, and the fact that our space is obtained from theirs by formally extracting roots of some parameters. 
\par
The statement about $\Rub(\Gamma)$ is then immediate from the fact (noted above) that the log structure is locally free with generators being the levels and horizontal edge-lengths, equivalently the boundary has normal crossings and these parameters cut out strata: each contraction of the local level graph to~$\Gamma$ selects $L+H$ of these parameters, and the corresponding branch is their common vanishing locus. (Distinct contractions can give distinct branches, so $\Rub(\Gamma)$ need not be smooth.) 
\end{proof}
\par
We exhibit some natural subspaces of the tangent space to the rubber space at a $k$-rational point $x = (X,\beta)$ for an algebraically closed field~$k$ (we use all the data associated with nuclear families in \ref{sec:nuclear}). 
\par
Since we only need tangent spaces, we consider deformations of~$x$ over an Artinian local base $B = \Spec \Lambda$ with residue field~$k$. Then $B$ has a single point, the characteristic monoid $\ghost_B = \ghost_k$ is unchanged, and since $\ghost_k$ is free (see the proof of \ref{prop:ambient}) we may fix a splitting $\M_B \cong \ghost_k \oplus \Lambda^\times$. We recall (e.g.\ \cite[Section~1.8]{Kato2000Log-smooth-defo}) which data a log curve $\calX/B$ with given underlying prestable curve carries at its nodes.
\par
Let $e$ be an edge, with length $\delta_e \in \ghost_B$ and slope~$\kappa_e$, and let $q$ be the corresponding node. \'Etale locally near~$q$ we give a presentation of the log structure of~$\calX$, taking as input an element $D_e \in \M_B$ lifting~$\delta_e$, the \emph{log smoothing parameter}, together with elements $\alpha_e, \beta_e \in \M_{\calX,q}$ with $\alpha_e\beta_e = D_e$, whose images $x \coloneqq \alpha(\alpha_e)$ and $y \coloneqq \alpha(\beta_e)$ are local equations of the two branches. Thus $xy = f_e \coloneqq \alpha(D_e)$ is a smoothing parameter of the node, and the log structure at~$q$ is the pushout
\be\label{eq:defMnew}
\M_{\calX,q} \= \M_B \oplus_{\NN} \NN^2\,, \qquad \text{where $1 \in \NN$ maps to $D_e \in \M_B$ and to $(1,1) \in \NN^2$,}
\ee
with the generators $(1,0)$ and $(0,1)$ of~$\NN^2$ mapping to~$\alpha_e$ and~$\beta_e$. As a monoid this is $\{(u,v) \in \M_B^2 : u/v = D_e^n \text{ for some } n \in \ZZ\}$, which lifts the description~\ref{eq:smoothing_param_1} of~$\ghost_{\calX,q}$.
\par
This presentation is not unique: replacing $D_e$ by $wD_e$ and $\alpha_e$ by $w\alpha_e$, for any $w \in \calO_B^\times$, gives another presentation of the same log structure. Hence the log curve alone determines only~$\delta_e$. Together with~$f_e$ it determines~$D_e$ up to units congruent to~$1$ modulo $\Ann(f_e)$. Since $\Lambda$ is Artinian, $f_e$ is nilpotent, so $\Ann(f_e) \neq 0$ (by contrast, over a reduced base on which the node is generically smoothed, $f_e$ is a non-zero-divisor and determines~$D_e$). On the other hand, $D_e$ is uniquely determined by the log curve together with the branch coordinates~$x$ and~$y$. Intrinsically, the log curve identifies $\calO_{Z_e}(\delta_e)$ with $T^*_{q^+} \otimes T^*_{q^-}$ over~$Z_e$, via $D_e \mapsto dx \otimes dy$ (cf.\ \cite{Kato2000Log-smooth-defo}). These cotangent lines are trivial over our Artinian base, and more generally for strongly nuclear families (see \ref{sec:nuclear}). We fix trivializations of them at every node once and for all, which finally determines the~$D_e$ uniquely.
\par
To summarize the notation: $\delta_e \in \ghost_B$ is combinatorial, $f_e \in \calO_B$ is a function on the base, $D_e \in \M_B$ maps to both (and depends on the chosen fixed trivialization of the cotangent lines at the node), and $\kappa_e \in \NN$ is the slope.
\par
For a horizontal edge, $\delta_e$ is one of the free generators of~$\ghost_k$. For a vertical edge~$e$ with endpoints at levels $-a_e > -b_e$ we have $\delta_e = \sum_{i=a_e+1}^{b_e} (\ell_i/\kappa_e)\tau_i$, since by \ref{rem:comb_PL} we have \bes
\kappa_e\delta_e = \sum_{i=a_e+1}^{b_e}\sigma_i = \sum_{i=a_e+1}^{b_e}\ell_i\tau_i\,.
\ees
In terms of a log splitting~$\tilde\psi$ as in \ref{sec:nuclear}, this relation lifts to
\be\label{eq:Deue}
D_e \= u_e \cdot \prod_{i=a_e+1}^{b_e} \tilde\psi(p_{-i})^{\ell_i/\kappa_e}\,, \qquad u_e \in \Lambda^\times\,, \qquad \text{hence} \qquad f_e \= u_e \prod_{i=a_e+1}^{b_e} t_i^{\ell_i/\kappa_e}\,.
\ee
As explained above, $u_e$ is in general \emph{not} determined by the underlying curve and~$f_e$, but only by the log curve together with the trivializations fixed above. For instance, over $B = \Spec k$ all~$f_e$ and all~$t_i$ vanish. Having fixed the trivializations and the log splitting, the only data of the log curve beyond the combinatorial data is then the tuple $(u_e)_{e \in E^v(\Gamma)} \in (k^\times)^{E^v(\Gamma)}$. Intrinsically, this is a point
\bes
(u_e)_{e \in E^v(\Gamma)} \in \prod_{e \in E^v(\Gamma)} \bigl(T^*_{q_e^+} \otimes T^*_{q_e^-} \setminus 0\bigr)\,,
\ees
a torsor under $(k^\times)^{E^v(\Gamma)}$. Changing the log splitting by $\lambda \in (k^\times)^{L}$, i.e.\ replacing $\tilde\psi(p_{-i})$ by $\lambda_{-i}\tilde\psi(p_{-i})$, multiplies each~$u_e$ by $\rho_\Gamma(\lambda)_e^{-1}$, with $\rho_\Gamma$ as in \ref{eq:rhoGamma} below.
\par
Conversely, not every deformation of the underlying curve admits such data, since the smoothing parameters must satisfy the relations among the edge lengths in~$\ghost_k$, in the form~\ref{eq:Deue}. Given a deformation of the log curve, the PL function~$\beta$ lifts uniquely, since the characteristic monoids are unchanged.
\par
We will use two kinds of deformations. First, deformations of the underlying pointed curve in which all level passages persist ($t_i = 0$), so that the vertical nodes persist and \ref{eq:Deue} holds trivially with the~$u_e$ unchanged; these give the map~$\iota_\Omega$ below. Second, deformations along~$\Rub(\Gamma)$ which keep the underlying curve and the trivializations at the nodes fixed and change the~$u_e$; modulo changes of the log splitting these give the map~$\iota_\Gamma$ below.
\par
The first type of deformations that we consider are deformations of the underlying pointed semistable curve in which all nodes persist. We denote by $\ul{v}\in\pi_0(\Gamma\setminus E^v)$ a connected component
of the level graph $\Gamma \setminus E^v$ where all the vertical edges have been removed. We let $X_{\ul v}$ be the corresponding connected component of the partial normalization
\begin{equation}\label{eq:widetildeX}
\nu:\ \widetilde{X}^v \coloneqq \bigsqcup_{\ul{v} \in \pi_0(\Gamma \setminus E^v)}  X_{\ul v}  \to X
\end{equation}
of~$X$ at all the vertical nodes, and let $\omega_{X_{\ul v}}$ be its canonical sheaf. Then
\begin{equation*}
\omega_{X,\mathrm{hor}} \,\coloneqq \, \nu_* \bigoplus_{\ul{v} \in \pi_0(\Gamma \setminus E^v)} \omega_{X_{\ul v}} \subset \omega_X 
\end{equation*}
is the subsheaf with (simple) poles along the horizontal nodes, and no poles at vertical nodes. Its dual $\omega_{X,\mathrm{hor}}^\vee$ agrees with the tangent sheaf~$T_X$ away from the horizontal nodes, and with the log tangent sheaf $\omega_X^\vee \subset T_X$ near them. Hence $H^1(X, \omega_{X,\mathrm{hor}}^\vee(-\bfz))$ parametrizes first-order deformations of the pointed curve in which all nodes persist, together with rescalings of the log smoothing parameters of the horizontal nodes. As explained above, such a deformation lifts to a deformation of~$x$ in which all level passages persist, keeping the~$u_e$ fixed; this gives a map
\begin{equation}
\iota_\Omega: H^1\Bigl(X, \omega_{X,\mathrm{hor}}^\vee(-\bfz)\Bigr) \longrightarrow T_x \Rub_\mu\,.
\end{equation}
This map is not injective in general: rescalings of the log smoothing parameters of horizontal nodes are absorbed by automorphisms of~$\M_B$ scaling the free horizontal generators of~$\ghost_k$. This does not matter below, where only $b_\Omega = b \circ \iota_\Omega$ enters.
\par
We turn to the second type of deformations. For any abelian group~$(G,\cdot)$ and any level graph~$\Gamma$ with level set $L(\Gamma)$ and edge set $E(\Gamma) = E^v(\Gamma) \sqcup E^h(\Gamma)$, split as usual into vertical and horizontal edges, there is a natural map defined on
level generators by
\begin{equation}\label{eq:rhoGamma}
\rho_\Gamma: G^{L(\Gamma)} \longrightarrow G^{E^v(\Gamma)},
\qquad
(\lambda_{-i})_{i=1}^{L}
\longmapsto
\left(
  \prod_{\substack{1\le i\le L\\
                  e\text{ crosses passage }i}}
  \lambda_{-i}^{\ell_i/\kappa_e}
\right)_{e\in E^v(\Gamma)}.
\end{equation}
where $L=|L(\Gamma)|$, $\kappa_e$ are the slopes, and $\ell_i$ is the least common multiple defined in \ref{eq:ailcm}; in particular, $\ell_i/\kappa_e$ is an integer whenever $e$ crosses passage~$i$. We define
\begin{equation}H^1_L(\Gamma, G) \coloneqq \coker(\rho_\Gamma)\,.
\end{equation}
The following diagram
\begin{equation}
 \begin{tikzcd}
   \ker(b) \ar[r, hook] &   T_x \Rub_\mu \arrow[r, "b"]
    & T\cat{Pic}  = H^1(X, \calO_X)  \\ %& (\Omega^{\max})^\perp\\
&   H_L^1(\Gamma,\GG_a) \ar[u, hook] \ar[ur, "b_\Gamma"]& & \\
&   H^1\Bigr(X, \omega_{X,\mathrm{hor}}^\vee(-\bfz)\Bigr) \ar[u, phantom, "\oplus"]\ar[uur, "b_\Omega"] & & \\
\end{tikzcd} %\ar[r, hook] \ar[rr, bend left, "b^{\max}"] 
\end{equation}
summarizes the maps we will need, which we now finish constructing.
\par
\begin{lemma} \label{le:H1Laction}
The torus $\GG_m^{E^v(\Gamma)}$ acts on the locus of~$\Rub(\Gamma)$ where the level graph is exactly~$\Gamma$ by fixing the underlying semistable curve~$\calX/B$ (and the trivializations at the nodes) and replacing each log smoothing parameter~$D_e$ by~$\lambda_e D_e$. The subgroup $\GG_m^{L(\Gamma)}$, acting through~$\rho_\Gamma$, acts by isomorphisms. Hence for every point $x \in \Rub(\Gamma)$, with underlying curve~$X$, we obtain an orbit map
\be \label{eq:orbitmap}
\bigl[\GG_m^{E^v(\Gamma)} / \GG_m^{L(\Gamma)}\bigr] \longrightarrow \Rub(\Gamma) \times_{\mathfrak M} \{X\}
\ee
from the quotient stack (with $\GG_m^{L(\Gamma)}$ acting via~$\rho_\Gamma$) to the fibre over~$X$ of the forgetful map to the stack~$\mathfrak M$ of prestable curves. This map is a monomorphism, and its image is the locus in the fibre where the level graph is exactly~$\Gamma$.
\par
In particular, if~$X$ is stable (for instance if $x$ lies in the image of~$\Rub_\calL$), the tangent map at the origin gives an injection
\begin{equation}
\iota_\Gamma: H^1_L(\Gamma, \GG_a) \hookrightarrow  T_x\Rub_\mu\,.
\end{equation}
\end{lemma}
\par
\begin{proof}
Given $\lambda \in \GG_m^{E^v(\Gamma)}(B)$, replacing each $D_e$ in the presentation~\ref{eq:defMnew} by $\lambda_e D_e$, while keeping the underlying pointed curve and the branch coordinates fixed, defines a new log structure on~$\calX$. This is well defined on~$\Rub(\Gamma)$, since there the nodes corresponding to vertical edges persist, so that $f_e = \alpha(D_e) = 0$ and the requirement that $\alpha(\lambda_e D_e) = xy$ is unaffected; away from~$\Rub(\Gamma)$ one would also have to change the curve. The characteristic monoids, and hence~$\beta$, are unchanged, so this defines an action on~$\Rub(\Gamma)$ preserving the fibres over~$\mathfrak M$. Two points in the same fibre with level graph exactly~$\Gamma$ differ, by~\ref{eq:Deue}, only in the~$u_e$ and in the log smoothing parameters of the horizontal edges. The latter are absorbed by automorphisms of~$\M_B$ scaling the free horizontal generators of~$\ghost$, so the two points lie in the same orbit.
\par
It remains to determine the isomorphisms in the fibre, i.e.\ the isomorphisms covering the identity of~$X$. These are the automorphisms of $\M_B = \ghost \oplus \calO_B^\times$ compatible with~$\alpha$. For each generator $e_i$ of~$\ghost$ there is a copy of~$\GG_m$ in $\Aut \M_B$ acting by $t \cdot (a\cdot e_i, u) \mapsto (a\cdot e_i, u t^a)$; it is compatible with~$\alpha$ since the corresponding smoothing parameters vanish in the fibre. Such an automorphism changes $D_e$ in~\ref{eq:defMnew} precisely if $\delta_e$ depends on the given generator of~$\ghost$. For an edge~$e$ with endpoints at levels $-a_e>-b_e$, we have
\begin{equation}
\delta_e \= \sum_{i=a_e+1}^{b_e} \frac{\ell_i}{\kappa_e}\tau_i
\= \sum_{i=a_e+1}^{b_e} \frac{\ell_i}{\kappa_e}\psi(p_{-i})
\end{equation}
as noted before \ref{eq:Deue}, and by \ref{eq:psimap}. Hence only the automorphisms of the vertical part~$\wt{P}$ of the minimal log structure affect the vertical~$D_e$, and they change them via~$\rho_\Gamma$, while the automorphisms of the horizontal generators only affect the horizontal log smoothing parameters. This shows that $\GG_m^{L(\Gamma)}$ acts by isomorphisms, and that the orbit map~\ref{eq:orbitmap} is fully faithful, i.e.\ a monomorphism.
\par
Finally, the tangent space at the origin of the quotient stack in~\ref{eq:orbitmap} is the cokernel of $d\rho_\Gamma \colon k^{L(\Gamma)} \to k^{E^v(\Gamma)}$, which is $H^1_L(\Gamma, \GG_a)$. Since~\ref{eq:orbitmap} is a monomorphism, it induces an injection of $H^1_L(\Gamma,\GG_a)$ into the tangent space of the fibre at~$x$. The kernel of the map from the latter to $T_x\Rub_\mu$ is the image of the infinitesimal automorphisms $H^0(X, T_X(-\bfz))$ of the pointed curve, which vanish if~$X$ is stable.
\end{proof}
\par
\medskip
Now suppose that the $k$-rational point $x = (X,\beta)\in \Rub_\mu$ is actually in the image of a point
in $\PP\Rub_\calL$. The line bundle $\calL_\mu\otimes\calO_X(-\beta)$, with~$\calL_\mu$ defined in \ref{eq:defL}, defines a map $\aj \colon\Rub_\mu \to \cat{Pic}$ to the relative Picard space, and $\PP\Rub_\calL$ is the preimage under~$\aj$ of the zero section. We denote by $b: T_x \Rub_\mu \to T_0\cat{Pic} = H^1(X,\calO_X)$ the differential of~$\aj$. Moreover we let $b_\Gamma \coloneqq b \circ \iota_\Gamma$ and $b_\Omega \coloneqq b \circ \iota_\Omega$.
\par
The tangent space $T_x\PP\Rub_\calL$  is then contained in  the kernel of~$b$. To compute its dimension we instead look at the dimension of $\coker(b)^\vee$ and observe as in \cite[Lemma~4.1]{HolmesSchmitt} that
\begin{equation}\label{eq:cokerb}
(\coker(b))^\vee \= \ker(b^\vee) \subseteq \ker(b_\Omega^\vee) \cap \ker(b_\Gamma^\vee) \= \ker(b_\Omega^\vee \oplus b_\Gamma^\vee)\,.
\end{equation}
We need some notation for the type of the tautological differential restricted to a component $X_{\ul v}$ defined in \ref{eq:widetildeX}. For this purpose we let $J_{\ul v}$ be an index set recording the set of marked points and the set of vertical edges adjacent to~$\ul v$. For $j \in J_{\ul v}$ we denote by $z_j$ the corresponding point (marked or nodal) in $X_{\ul v}$ and we let $m_j$ be the vanishing order of the tautological differential~$\eta$ at~$z_j$. If $j$ corresponds to a vertical edge~$e$, then $m_j=\kappa_e-1$ on the upper branch and $m_j=-\kappa_e-1$ on the lower branch. Generalizing the main player in \ref{prop:tangentdim}, we define
\begin{equation}\label{eq:Kvp}
K_{\ul v,p} \coloneqq H^0\Bigl(X_{\ul v},\calO_{X_{\ul v}}\bigl(\sum_{j \in J_{\ul v}} m_j z_j\bigr)\Bigr) \cap k(X_{\ul v})^p \,.
\end{equation}
\par
\begin{lemma} \label{le:bdualindentification}
Let $\ol\Gamma$ be the graph obtained by contracting all horizontal edges of~$\Gamma$. Suppose that $p=0$, or that $p>0$ and the subgraph of~$\ol\Gamma$ consisting of the edges with $p\mid\kappa_e$ is a forest. This hypothesis holds automatically at points of $\cat{MSD}(\mu)$ whenever $p>M^+(\mu)$.
\par
The kernel of $b_\Gamma^\vee$ is $H^0(X,\omega_{X,\mathrm{hor}})\subset H^0(X,\omega_X)$, which we recall is the space of sections of $\omega_X$ with vanishing residue at every vertical node.
\par
Moreover, the kernel of~$b_\Gamma^\vee \oplus b_\Omega^\vee$ is given by the image of
\begin{equation}
\Omega^{\max} \coloneqq \oplus_{\ul{v} \in  \pi_0(\Gamma\setminus E^v)} K_{\ul v,p} \cdot \eta|_{X_{\ul{v}}}\hookrightarrow H^0(X,\omega_X)\,.
\end{equation}
\end{lemma}
\par
The notation $\Omega^{\max}$ reflects the fact that this space has support on holomorphic local maxima, possibly with few exceptions in small characteristic.

For further use, we let $V(\Gamma)^{\mathrm{hor}}$ be the set of components of $\Gamma \setminus E^v$ that are local maxima, and denote by $V(\Gamma)_{\mathrm{hol}}^{\mathrm{hor}}  \subset V(\Gamma)^{\mathrm{hor}}$ the subset of \emph{`holomorphic' local maxima}, i.e.\ components of local maxima (not necessarily at the top level) such that no vertex in the component carries a marked pole. We abbreviate  $v_{\mathrm{hol}}\coloneqq |V(\Gamma)_{\mathrm{hol}}^{\mathrm{hor}}|$.
\par
\begin{proof}
The proof of the first claim is similar to \cite[Lemma~4.4]{HolmesSchmitt}.
Let $A$ denote the map $\rho_\Gamma$ of \ref{eq:rhoGamma} for the additive group of~$k$, so that $A(s)_e=\sum_{i=a_e+1}^{b_e}(\ell_i/\kappa_e)s_i$. One verifies using the definition of the Abel-Jacobi map and the description of line bundles on a nodal curve as line bundles on the normalization together with fibre identifications at the branches of the node that, with compatible choices of orientations,
\begin{equation*}
b_\Gamma \colon H^1_L(\Gamma,\GG_a(k)) = \frac{k^{E^v(\Gamma)}}{\operatorname{im} A}
\longrightarrow H^1(X,\calO_X), \qquad [c]\longmapsto \partial\bigl((\kappa_e c_e)_e\bigr),
\end{equation*}
where $\partial$ is the coboundary map associated with the exact sequence
\begin{equation*}
0 \to \calO_X \to \nu_* \calO_{\widetilde{X}^v} \to k^{E^v(\Gamma)} \to 0 
\end{equation*}
The map descends to the quotient since $\kappa_e A(s)_e=\sum_{i=a_e+1}^{b_e}\ell_i s_i$ is the difference of the vertex values $h(v)=\sum_{i=1}^{j}\ell_i s_i$ for $v$ at level~$-j$, and hence is killed by~$\partial$. This also applies to long edges.
We claim that $\operatorname{im}(b_\Gamma)=\operatorname{im}(\partial)$. This is immediate if $p=0$. If $p>0$, let $B\subseteq\ol\Gamma$ be the subgraph consisting of the edges with $p\mid\kappa_e$. Given $c\in k^{E^v(\Gamma)}$, the forest hypothesis allows us to choose vertex values $h$ whose differences along the edges of~$B$ agree with~$c$: choose a value at a root of each tree and extend along its edges. Subtracting this vertex coboundary from~$c$ does not change $\partial(c)$ and gives a vector supported on the edges outside~$B$. On those edges $\kappa_e$ is invertible, so the resulting vector has the form $(\kappa_e c'_e)_e$. Hence $\partial(c)=b_\Gamma([c'])$, proving the claim.
\par
To verify the forest hypothesis at a point coming from $\cat{MSD}(\mu)$ when $p>M^+(\mu)$, use the contraction argument in the proof of \ref{prop:plargesmooth}: after contracting horizontal edges, it gives $M^+(\ul v)\leq M^+(\mu)$ for every vertex~$\ul v$ of~$\ol\Gamma$. If~$B$ contained a cycle, choose a vertex~$\ul v$ of that cycle at the highest level. Both incident cycle edges point downwards and have enhancements divisible by~$p$. Each therefore contributes a zero of order $\kappa_e-1\geq p-1$ on~$X_{\ul v}$. Thus
\[
  2(p-1)\leq M^+(\ul v)\leq M^+(\mu)<p,
\]
contradicting $2(p-1)\geq p$ for every prime~$p$. Hence~$B$ is a forest, as required.
Consequently, the kernel of $b_\Gamma^\vee$ is equal to the left kernel (the subspace of $H^0(X,\omega_X)$ that pairs trivially with  everything) of the Serre duality pairing
\begin{equation}
H^0(X, \omega_X) \times b_\Gamma( H^1_L(\Gamma,\GG_a(k))) \to H^1(X, \omega_X)
\cong k.
\end{equation}
To see that $H^0(X,\omega_{X,\mathrm{hor}})$ is contained in the left kernel
note that the cocycles in the image of~$b_\Gamma$ are represented by constant functions on the overlaps of the Čech cover, so multiplying them with differentials from $\oplus_{\ul{v}\in\pi_0(\Gamma\setminus E^v)} H^0(X_{\ul v},\omega_{X_{\ul v}})$ (which have poles at most at the horizontal nodes)  does not produce additional poles. Using the equality $\operatorname{im}(b_\Gamma)=\operatorname{im}(\partial)$, the normalization exact sequence shows that
the dimension of the left kernel is equal to
\begin{equation}
\dim H^0(X, \omega_X) - b_1(\ol{\Gamma}) \= \sum_{\ul{v}\in\pi_0(\Gamma\setminus E^v)} h^0(X_{\ul v},\omega_{X_{\ul v}})
\end{equation}
which proves the other inclusion.
\par
For the second claim we proceed as in \cite[Lemma~4.10]{HolmesSchmitt}.
We define
\begin{equation}
\beta:
\begin{cases} \oplus_{\ul{v} \in\pi_0(\Gamma\setminus E^v)} H^0(X_{\ul v},\omega_{X_{\ul v}})
& \longrightarrow H^0(X,\calH\mathrm{om}(\omega^\vee_{X,\mathrm{hor}}(-\bfz),\omega_{X,\mathrm{hor}}))  \\
  \hskip2cm s & \longmapsto \hskip2cm [f \mapsto f( \eta\, d(s/\eta)) ]
\end{cases}
\end{equation}
This is obviously well-defined on the smooth locus of~$X$, including at the marked points, where a simple pole of $\eta\cdot d(s/\eta)$ is compensated by a simple zero of~$f$. We analyse the nodes: at a vertical node, on each branch $\eta\cdot d(s/\eta)$ has at worst a simple pole, since $\operatorname{ord}(\eta\cdot d(s/\eta)) \geq \operatorname{ord}(s) - 1 \geq -1$. Since $f$ vanishes on each branch (compare with \cite[Lemma~4.8]{HolmesSchmitt}), the resulting contraction is actually regular at the nodes, as claimed. At a horizontal node $s/\eta$ is holomorphic, so similarly $\eta\cdot d(s/\eta)$ has at worst a simple pole, and so the contraction against $f$ still belongs to $\omega_{X,\mathrm{hor}}$.
\par
Next we observe that the restriction of $b_\Omega^\vee$ to $H^0(X,\omega_{X,\mathrm{hor}})$ is~$\beta$, followed by Serre duality, by exactly the Serre duality computation of \cite[Lemma~4.9]{HolmesSchmitt}. Hence we need to show that $\Omega^{\max}$ is precisely the kernel of~$\beta$. It is obviously contained in the kernel. Conversely any element~$s$ in the kernel is of the form $h \cdot \eta$ for~$h$ a $p$-th power, by the same argument as at the end of the proof of \ref{prop:tangentdim}.  Since we need that $h \cdot \eta \in 
\oplus_{\ul{v} \in\pi_0(\Gamma\setminus E^v)} H^0(X_{\ul v},\omega_{X_{\ul v}})$ we deduce that $h \in
K_{\ul v,p}$.
\end{proof}
\par
\ref{le:bdualindentification} together with \ref{eq:cokerb} implies:
\par
\begin{corollary} \label{cor:codimupperbound}
Assume the hypotheses of \ref{le:bdualindentification}. Let $U \to \Rub_\mu$ be a smooth atlas of relative dimension~$r$, let $u \in U$ be a $k$-point over~$x$, and let $R_U \coloneqq \PP\Rub_\calL \times_{\Rub_\mu} U$. Then
\bas
\dim T_u (R_U)_k &\,\leq\, 3g-3+n+r-\operatorname{rk}(b)\,,\\%  \qquad
\operatorname{rk}(b) &\= g - \dim \coker(b) \geq g - \dim \Omega^{\max} \= g-v_{\mathrm {hol}},
\eas
if $p = \Char(k)$ is such that for all $v \in \Gamma$ the inequality $\dim K_{\ul v,p} \leq 1$ holds. Moreover, equality holds precisely for the holomorphic local maxima.
\end{corollary}
\par
\begin{proof}
By \ref{prop:ambient}, $U_k$ is smooth of dimension $3g-3+n+r$ at~$u$. The tangent space $T_u(R_U)_k$ is contained in the kernel of $b\circ du$, and $du\colon T_uU_k\to T_x\Rub_\mu$ is surjective since $U\to\Rub_\mu$ is smooth, so $b\circ du$ has rank $\operatorname{rk}(b)$. The bound on $\operatorname{rk}(b)$ follows from \ref{le:bdualindentification} and~\ref{eq:cokerb}.
\end{proof}
\par
\medskip
\paragraph{\textbf{A summary of the smoothness obstructions}} We say that the \emph{interior smoothness obstruction vanishes} for a type~$\mu$ and prime~$p=\Char(k)$ if the space $K_{\mu,p}$ from~\ref{eq:Kmup}
is zero-dimensional (resp.\ one-dimensional if~$\mu$ is a holomorphic type).
We use this notation also for a vertex in a level graph, defining the type by its adjacent zeros, poles and edges, see also~\ref{eq:Kvp}.
\par
We say that the \emph{enhancement smoothness obstruction vanishes} for a graph~$\Gamma$, if the subgraph in the graph~$\overline{\Gamma}$ obtained by contracting all horizontal edges with $\Char(k)=p | \kappa_e$ is a forest. 
\par
We say that the \emph{GRC smoothness obstruction vanishes} at a vertex~$v$ for a prime $p=\Char(k)$ if the condition from \ref{prop:defores} holds, i.e.\ $p = 0$ or $p > \max_i m_i$ for all zeros, including those at the edges. Inspection of the previous proof implies that we do not need this condition at every vertex of a level graph, but rather only where we need to alter a GRC. We formalize this as follows.
\par
Let $(X/\Spec k, \beta,\calF,\varphi)$ in $\PP \Rub_\calL$, fix a level passage~$i$ and let $\Pi$ be a connected component of the level graph above level~$i$. To such a component we associate the \emph{adjacent subcurve~$X_\Pi$}, that is the subcurve consisting of all irreducible components of~$X$ that are not contained in~$\Pi$ but intersect~$\Pi$ in a node.
\par
\begin{proposition} \label{prop:plargesmooth}
If $p=0$ or $p>M^+/2$, then for every vertex~$v$ in every level graph~$\Gamma$ for $\cat{MSD}(\mu)$ the interior smoothness obstruction vanishes.
\par
If $p=0$ or $p>M^+$, then for every level graph~$\Gamma$ for $\cat{MSD}(\mu)$, for every level passage~$i$ of~$\Gamma$ and every component $\Pi$ there is an irreducible component of~$X_\Pi$ for which the GRC smoothness obstruction vanishes.
\end{proposition}
\par
\begin{proof} 
For the first statement, we need to show that $M^+(v) \leq M^+(\mu)$ for every vertex~$v$ of every level graph~$\Gamma$ for $\cat{MSD}(\mu)$ --- this suffices by \Cref{cor:smoothCharLarge}. To this end, we can first contract horizontal edges. Contracting a horizontal edge either merges two vertices~$v_1$ and~$v_2$ to a new vertex~$v$, in which case $M^+(v)=M^+(v_1)+M^+(v_2)$, or, if the edge is a loop at a vertex~$v$, increases the genus of~$v$ without changing $M^+(v)$.
\par
Second, we argue by induction on the number of levels~$L$ of a graph~$\Gamma$ without horizontal edges. Let $\Gamma'$ be the graph obtained by contracting the lowest level passage: the two lowest levels are identified and the edges joining them are contracted, while long edges from higher levels to the bottom level survive with one fewer passage to cross. Suppose the vertex $v \in V(\Gamma)$ gets contracted to $v' \in V(\Gamma')$. If $v$ is not on the two lowest levels of~$\Gamma$, then $M^+(v) = M^+(v')$, and we conclude by induction hypothesis. If $v$ is on the lowest level of~$\Gamma$, then the contraction keeps all legs adjacent to~$v$, and potentially adds to~$v'$ some more legs from adjacent vertices. Since there are no outgoing edges to levels further down, obviously $M^+(v) \leq M^+(v') \leq M^+(\mu)$ by induction. Finally, if $v$ is on the next-to-bottom level of~$\Gamma$, we consider $M^-(v)$. The contraction does not change the polar contributions from edges to higher levels, keeps the legs attached to~$v$ and potentially adds more legs from other vertices of~$\Gamma$ that are also contracted to~$v'$. We conclude that $M^-(v) \leq M^-(v')$. Since the vertex~$v$ has been obtained by merging several vertices and edges, including~$v$, it follows that~$g(v) \leq g(v')$. We thus find
$$
 M^+(v)\= M^-(v) + (2g(v)-2) \leq  M^-(v')+ (2g(v')-2)=M^+(v')\,,
$$
and since $M^+(v') \leq M^+(\mu)$ we conclude by induction.
\par
The second statement now also follows, since the order of any zero (marked or at edges) is bounded by $M^+(v) \leq M^+(\mu)$.
\end{proof}
\par
\begin{lemma}[Lifting to characteristic zero] \label{le:liftchar0}
Let $k$ be an algebraically closed field of characteristic $p>M^+$, and let $x=(X/\Spec k,\beta,\calF,\varphi)$ be an object of $\cat{MSD}(\mu)$ over $\Spec k$ with its minimal log structure, with level graph~$\Gamma$. Then there exist a complete discrete valuation ring~$V$ of characteristic zero with residue field~$k$, finite over the Witt vectors~$W(k)$, a log structure on $\Spec V$ for which the inclusion of the closed point is strict, and an object $(\calX/\Spec V,\tilde\beta,\tilde\calF,\tilde\varphi)$ of $\cat{MSD}(\mu)$ over~$\Spec V$ restricting to~$x$ over the closed point, such that every level passage of~$\Gamma$ is persistent on~$\Spec V$ and the nodes corresponding to horizontal edges of~$\Gamma$ are persistent.
\par
In particular the generic fibre of this lift is a point of $\cat{MSD}(\mu)$ in characteristic zero with level graph~$\Gamma$, and $x$ lies in the closure of the characteristic-zero locus of $\cat{MSD}(\mu)$.
\end{lemma}
\par
\begin{proof}
First we normalize~$X$ at all nodes, marking the preimages of the nodes. By the contraction argument of \ref{prop:plargesmooth} each component $(X_v,\eta_v)$ has $M^+(v)\leq M^+(\mu)<p$, so the open stratum $\omoduli[g_v,n_v](\mu_v)$ containing it is smooth over $W(k)$, by \ref{cor:smoothCharLarge}. Moreover its residue map to the residue-theorem hyperplane is smooth there, by \ref{prop:defores}.

With all $t_i=0$, each residue unknown belongs to a single level, so the residue theorem and the GRC split by level. For the level~$-i$ let $G_i$ be the graph with vertices the vertices of~$\Gamma$ at level~$-i$, one vertex for each component~$\Pi$ above level~$-i$ without marked poles, and one further vertex~$*$; and with edges the vertical edges ending at level~$-i$ (joined to their upper component~$\Pi$, or to~$*$ if that contains a marked pole), the horizontal edges at level~$-i$, and an edge to~$*$ for each marked pole. The residue theorem and the GRC then say precisely that the residues form a flow on~$G_i$, so the space of solutions is $\bigoplus_i H_1(G_i;k) = \bigoplus_i H_1(G_i;\ZZ)\otimes k$. Hence the residues of~$x$ lift to residues over $W(k)$ satisfying the residue theorem and the GRC; we lift each $(X_v,\eta_v)$ with these residues and glue the nodes.

Lift the log gluing at vertical edges by solving $u_e^{\kappa_e}=-b_e/a_e$ for the leading coefficients $a_e,b_e$ of~$\eta$ on the two branches; this needs a finite, possibly ramified, extension $V\supseteq W(k)$ when $p\mid\kappa_e$. Finally, we equip $\Spec V$ with the minimal monoid of~$x$, all generators mapping to~$0$, and see easily that $\calO(\beta)\cong\calL_\mu$ descends and that the GRC holds over~$V$. 
\end{proof}
\par
\begin{proof}[Proof of \ref{intro:smooth}] The normal crossings statement is \ref{prop:NCboundary} below, so it remains to address smoothness. Suppose that the point~$x = (X/\Spec k, \beta, \calF, \varphi)$ belongs to $\cat{MSD}(\mu) \subseteq \PP\Rub_{\calL}$ and suppose that $p>M^+$. By definition of~$M^+$, \ref{le:bdualindentification}, and \ref{prop:plargesmooth} all three smoothness obstructions (interior, enhancement and GRC) vanish. So we can apply \ref{cor:codimupperbound} and \ref{prop:defores} at every vertex~$v$ of the level graph~$\Gamma$ given by $(X,\beta)$.
\par
Recall that $\PP\omoduli(\mu)$ has dimension $N-1$. Choose $U$, $u$ and~$R_U$ as in \ref{cor:codimupperbound}, and let $Y \coloneqq \cat{MSD}(\mu)\times_{\Rub_\mu} U$, a closed subscheme of~$R_U$ and a smooth atlas of $\cat{MSD}(\mu)$ of relative dimension~$r$. We first show that
\be \label{eq:Tupperbd}
\dim T_u Y_k \,\leq\, N-1+r\,.
\ee
By \ref{cor:codimupperbound} it suffices to exhibit a subspace of $T_u (R_U)_k$ of dimension $v_{\mathrm{hol}}$ (resp.\ $v_{\mathrm{hol}}-1$) with trivial intersection with $T_u Y_k$, since $3g-3+n-(g-v_{\mathrm{hol}})-v_{\mathrm{hol}} = N-1$ in the meromorphic case, resp.\ $3g-3+n-(g-v_{\mathrm{hol}})-(v_{\mathrm{hol}}-1) = N-1$ in the holomorphic case. As $Y$ is locally cut out of~$R_U$ by the pullbacks of the GRC-sums, and $T_u(R_U)_k \to T_x\PP\Rub_\calL$ is surjective, it suffices to exhibit a subspace of deformations (of dimension $v_{\mathrm{hol}}$ resp.\ $v_{\mathrm{hol}}-1$) in $T_x \PP\Rub_{\calL}$ where every level is persistent and where each non-zero element violates the global residue condition for some level passage. Let
\bes
R^{\mathrm{GRC}} \subseteq R^{\Res} \subseteq k^{E^v(\Gamma)}
\ees
be the subspaces of assignments of elements in~$k$ to the (nodes at the lower end of) vertical edges that satisfy the residue theorem resp.\ moreover the global residue conditions. Since every level passage is persistent, \ref{eq:GRC} takes the form
\[
  \sum_{\substack{e\in E_i(\Pi)\\ b_e=i}} r_e=0,
  \qquad r_e=\Res_{q_e^-}(\eta_{-b_e});
\]
edges ending below level~$-i$ have coefficient $T_e^{(i)}=0$. Thus only adjacent components at level~$-i$ contribute to this condition; if there are no such edges, the condition is vacuous. What we need is realizability of all deformations constrained only by $R^{\Res}$ given in~\ref{prop:defores} together with the dimension comparison
\begin{equation}\label{eq:ResversusGRC}
\dim R^{\Res} - \dim R^{\mathrm{GRC}} \= v_{\mathrm{hol}} \quad (\text{resp.} \quad  \dim R^{\Res} - \dim R^{\mathrm{GRC}} \= v_{\mathrm{hol}} - 1)
\end{equation}
in the meromorphic (resp.\ holomorphic) case. This is precisely the equation after the proof of \cite[Theorem~6.1]{kdiff}. (Note that this proof does carry over to arbitrary characteristic: It uses the integral cohomology of a topological reference surface to obtain Equation~(6.4). Moreover, Proposition~6.3 in loc.\ cit.\ works verbatim for residue assignments taking values in~$k$. Finally, the residue theorem is a non-trivial constraint on the residues for any curve and thus Equation~(6.1) holds. Combining this with Equation~(6.5) yields the claim.)
\par
It remains to deduce smoothness from~\ref{eq:Tupperbd}, as in the proof of \ref{cor:smoothCharLarge}. In characteristic zero, $\cat{MSD}(\mu)_\QQ$ is smooth of pure dimension~$N-1$ by \ref{thm:MSDproper} and \cite{LMS}. For $p>M^+$, \ref{le:liftchar0} (lifted to~$Y$, as $Y\to\cat{MSD}(\mu)$ is smooth and $V$ is Henselian) puts~$u$ on the closure of a component of $Y_{W(k)}[1/p]$ of dimension $N-1+r$, so $\dim\calO_{Y_{W(k)},u}\geq N+r$ by the dimension formula \cite[\href{https://stacks.math.columbia.edu/tag/02II}{Tag 02II}]{stacks-project}. Together with~\ref{eq:Tupperbd} this forces the completed local ring of $Y_{W(k)}$ at~$u$ to be $W(k)[[z_1,\dots,z_{N-1+r}]]$.
\end{proof}
\par

%%%%%%%%%%%%%%%%%%%%%%%%%%%%%%%%%%%%%%%%%%%%%%%%%%%%%%
\subsection{Dimension of boundary strata} \label{sec:dimboundary}
%%%%%%%%%%%%%%%%%%%%%%%%%%%%%%%%%%%%%%%%%%%%%%%%%%%%%%

Let $\pi\colon \cat{MSD}(\mu) \to \Rub_\mu$ be the forgetful map. For a level graph~$\Gamma$ we define the \emph{boundary stratum}
\be \label{eq:defDGamma}
D_\Gamma \coloneqq \cat{MSD}(\mu) \times_{\Rub_\mu} \Rub(\Gamma)\,,
\ee
a closed substack of $\cat{MSD}(\mu)$ whose points are the multi-scale differentials whose level graph is a degeneration of~$\Gamma$. For any algebraically closed field~$k$ we denote by $D_{\Gamma,k}$ the fibre of~$D_\Gamma$ over~$\Spec k$. The proof of \ref{intro:smooth} in fact controls the tangent spaces of all these strata, and shows that the boundary is a normal crossings divisor.
\par
\begin{proposition} \label{prop:NCboundary}
Let $k$ be an algebraically closed field with $\Char(k) = 0$ or $\Char(k) = p > M^+$, let $x \in \cat{MSD}(\mu)_k$, and let $\Gamma$ be its level graph, with $L$ level passages and $H$ horizontal edges. Then on an \'etale neighbourhood of~$x$ the level rescaling parameters $t_1,\dots,t_L$ and the smoothing parameters~$f_h$ of the horizontal nodes, $h \in E^h(\Gamma)$, pulled back along~$\pi$, have linearly independent differentials at~$x$. In particular, the boundary of $\cat{MSD}(\mu)_k$ is a normal crossings divisor, with local branches given by the level passages and the horizontal nodes.
\end{proposition}
\par
\begin{proof}
Take $U$, $u$ and~$Y$ as in the proof of \ref{intro:smooth}, and let $Y_\Gamma \coloneqq Y\times_{\Rub_\mu}\Rub(\Gamma)$. Near~$\pi(x)$, the substack $\Rub(\Gamma)$ is cut out by the $L+H$ functions $t_1,\dots,t_L$ and~$f_h$, so $T_u (Y_\Gamma)_k$ is the common kernel of their differentials on $T_u Y_k$. Since $Y_k$ is smooth of dimension $N-1+r$ at~$u$ by the proof of \ref{intro:smooth}, it suffices to show that $\dim T_u (Y_\Gamma)_k \leq N-1+r-L-H$.
\par
For this we run the proof of \ref{intro:smooth} with $\Rub_\mu$ replaced by~$\Rub(\Gamma)$ (and $\PP\Rub_\mu$ by~$\PP\Rub(\Gamma)$), which by \ref{prop:ambientGamma} is smooth of dimension $\dim\Rub_\mu - L - H$ near~$\pi(x)$, since $\Gamma$ is the level graph of~$x$. All the deformations used in that proof are tangent to~$\Rub(\Gamma)$. Indeed, the images of $\iota_\Omega$ and~$\iota_\Gamma$ consist of deformations in which all level passages and all nodes persist (by construction of~$\iota_\Omega$, and by \ref{le:H1Laction}). The residue deformations of \ref{prop:defores} used at the end of the proof keep every level persistent, and since they are constructed component by component, they also keep all nodes. Hence the image of $b$ restricted to $T_{\pi(x)}\Rub(\Gamma)$ still contains $\operatorname{im}(b_\Gamma) + \operatorname{im}(b_\Omega)$, which by \ref{le:bdualindentification} has dimension $g - v_{\mathrm{hol}}$. Moreover, the subspace of residue deformations from the end of that proof is tangent to $\Rub(\Gamma)$ and meets $T_x D_\Gamma$ trivially. The same count as for~\ref{eq:Tupperbd}, now on the atlas $U\times_{\Rub_\mu}\Rub(\Gamma)$ of dimension $3g-3+n+r-L-H$, then gives $\dim T_u (Y_\Gamma)_k \leq N-1+r-L-H$.
\par
Thus the $L+H$ differentials are linearly independent on $T_u Y_k$, so the functions $t_i$ and~$f_h$ form part of a regular system of parameters of the local ring of $Y_k$ at~$u$. Since near~$x$ the boundary is the locus where at least one of them vanishes, it is a normal crossings divisor.
\end{proof}
\par
\begin{proposition} \label{prop:dimDGamma}
If $\Char(k) = 0$ or $\Char(k)=p >M^+$, then $D_{\Gamma,k}$ is \'etale locally a union of smooth branches, one for each contraction of the local level graph to~$\Gamma$, and every irreducible component of $D_{\Gamma,k}$ has dimension $\dim \cat{MSD}(\mu)_k - H - L$, where~$H$ is the number of horizontal edges and~$L$ is the number of level passages of~$\Gamma$.
\end{proposition}
\par
\begin{proof}
Let $x \in D_{\Gamma,k}$. Its level graph~$\Gamma_x$ is a degeneration of~$\Gamma$, and each contraction $\Gamma_x\to\Gamma$ identifies the level passages and horizontal edges of~$\Gamma$ with some of those of~$\Gamma_x$. Near~$x$, the stratum $D_{\Gamma,k}$ is therefore the union over these contractions of the loci cut out by the corresponding $L+H$ of the functions in \ref{prop:NCboundary} (for the level graph~$\Gamma_x$), which have linearly independent differentials at~$x$.
\end{proof}
\par
\begin{proof}[Proof of \ref{intro:compcorollary}]
By \ref{intro:proper} and \ref{intro:smooth}, the map $f\colon \cat{MSD}(\mu) \to \Spec\ZZ[1/M]$ is proper and smooth. Hence all its geometric fibres have the same number of connected components: for a prime~$\ell$, proper and smooth base change for \'etale cohomology of algebraic stacks shows that $R^0 f_*\ZZ/\ell$ is locally constant on the connected scheme $\Spec\ZZ[1/M\ell]$, and its stalk at a geometric point~$\bar s$ is $H^0(\cat{MSD}(\mu)_{\bar s},\ZZ/\ell)$, a free $\ZZ/\ell$-module whose rank is the number of connected components of $\cat{MSD}(\mu)_{\bar s}$. Varying~$\ell$ covers all geometric points. Since the fibres are smooth, their connected components are their irreducible components.
\par
Now let $k$ be algebraically closed of characteristic~$0$ or $p > M^+$. By \ref{prop:dimDGamma}, the boundary of $\cat{MSD}(\mu)_k$, which is the union of the $D_{\Gamma,k}$ over the level graphs~$\Gamma$ with $L(\Gamma) + H(\Gamma) \geq 1$, has codimension at least one in every irreducible component of $\cat{MSD}(\mu)_k$. Hence the open substack $\PP\omoduli(\mu)_k$ is dense in $\cat{MSD}(\mu)_k$, and its irreducible components are the intersections with the irreducible components of $\cat{MSD}(\mu)_k$. Finally, $\omoduli(\mu)_k \to \PP\omoduli(\mu)_k$ is a $\GG_m$-torsor, so it has the same number of irreducible components. Comparing with characteristic~$0$ proves the claim.
\end{proof}

%%%%%%%%%%%%%%%%%%%%%%%%%%%%%%%%

%%%%%%%%%%%%%%%%%%%%%%%%%%%%%%%%
%\input{sec_rigid}
%%%%%%%%%%%%%%%%%%%%%%%%%%%%%%%%

%%%%%%%%%%%%%%%%%%%%%%%%%%%%%%%%
%%%%%%%%%%%%%%%%%%%%%%%%%%%%%%%%%%%%%%%%%%%%%%%%%%%%%%
\section{Examples in small characteristic} \label{sec:examples}
%%%%%%%%%%%%%%%%%%%%%%%%%%%%%%%%%%%%%%%%%%%%%%%%%%%%%%
In this section we discuss some examples of the strange behaviour that strata of differentials exhibit in small characteristics where our results do not apply. In particular, for the simplest genus one strata $\cat{MSD}(p,-p)_k$ the main component is the usual irreducible modular curve, but we show that there are additional, generically non-smoothable, irreducible components in equal characteristic $p= \Char(k)$. This functor turns out to be equal to the compactified modular curve over the integers constructed by Katz and Mazur \cite{kama} and Conrad \cite{conradellcurves}.
\par
Going beyond genus one, various interesting phenomena occur already for holomorphic strata in genus three. One fundamental observation is that there exist boundary strata in positive characteristic that do not lift to characteristic zero --- simply because a so-called inconvenient vertex of the enhanced level graph, where a residue condition cannot be satisfied in characteristic zero, may be realizable in characteristic $p$ if the residue turns out to vanish modulo $p$.

We show that the stratum $\omoduli[3,2](2,2)$ in characteristic $p=2$ still has two irreducible components but only one connected component, as in fact its hyperelliptic component is generically non-reduced, and intersects the other, nonhyperelliptic, irreducible component. We conclude with glimpses of the strange geometry of $\omoduli[5,2](4,4)$ in $p=2$.

%%%%%%%%%%%%%%%%%%%%%%
\subsection{Genus zero}
%%%%%%%%%%%%%%%%%%%%%%

In genus zero, the characteristic zero fibre of $\cat{MSD}(\mu)$ is a blowup of $\barmoduli[0,n]$, described in detail in \cite{devkotaWonderful}. In genus zero the interior smoothness obstruction vanishes, since $K_{\mu,p}(X) = 0$ in~\Cref{eq:Kmup} for $|\mu| < 0$. Moreover, the GRC smoothness obstruction vanishes, since in genus zero the $i$-th contracted subcurve (or equivalently: the GRC) is void for every level graph and every~$i$. In short, the fibre $\cat{MSD}(\mu)_k$ is smooth for $g=0$ for any $\Char(k)$, and no pathological phenomena happen.

%%%%%%%%%%%%%%%%%%%%%%%%%%%%%%%%%%%%%%%%%%%%%%%%%%%%%%
\subsection{Extra components in genus one} \label{sec:g1extra}
%%%%%%%%%%%%%%%%%%%%%%%%%%%%%%%%%%%%%%%%%%%%%%%%%%%%%%

Recall from \ref{sec:componentschar0} that in characteristic zero the components of genus one strata are classified by the divisors~$r$ of $\gamma \coloneqq \gcd(m_1,\ldots,m_n)$, where flat geometrically $r$ is the rotation number, and algebraically it is the exact torsion order of the divisor $\sum_j \tfrac{m_j}\gamma z_j$, excluding order one if $n=2$. This number~$r$ is an invariant of an irreducible component in any characteristic. We will analyse in more detail the case $\mu=(p,-p)$, for which the characteristic zero stratum is irreducible.
\par
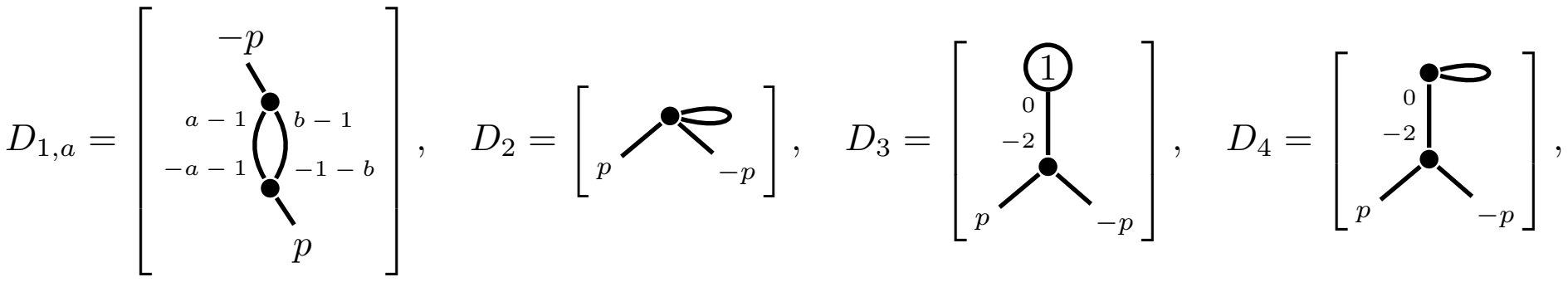
\begin{figure}
% Requires TikZ with positioning, and graphicx. Keep the manuscript's \bes, \ees.
% The three-graph display in Figure 1 spans 352 bp.
\begingroup
\def\BoundaryWidth{352bp}%
\ifdim\linewidth<352bp\relax\def\BoundaryWidth{\linewidth}\fi
\tikzset{
  boundary graph/.style={
    baseline={([yshift=-.5ex]current bounding box.center)},
    very thick,node distance=17pt,bend angle=30,
    every loop/.style={very thick,draw,-,min distance=18pt}},
  boundary dot/.style={circle,fill=black,inner sep=0pt,minimum size=5pt},
  boundary order/.style={font=\tiny,inner sep=2.8pt}}
% D_2 and D_4 have the same self-node on a genus-zero vertex.
\def\BoundaryLoop{%
  \node[boundary dot] (T) {} edge[loop right] (T);}
\def\BoundaryMarks#1{%
  \node[below left=10pt and 13pt,font=\scriptsize,inner sep=2pt]
    (plus) at (#1.center) {$p$};
  \node[below right=10pt and 10pt,font=\scriptsize,inner sep=2pt]
    (minus) at (#1.center) {$-p$};
  \draw (#1) -- (plus);
  \draw (#1) -- (minus);}
\def\BoundaryTail{%
  \node[boundary dot,below=of T] (B) {};
  \draw (T) -- node[boundary order,pos=.21,left] {$0$}
               node[boundary order,pos=.79,left] {$-2$} (B);
  \BoundaryMarks{B}}
\bes
\resizebox{\BoundaryWidth}{!}{$\displaystyle
D_{1,a}=\left[
\begin{tikzpicture}[boundary graph]
  \node[boundary dot] (T) {};
  \node[minimum height=22pt,text height=0pt,above left] (pole) at (T.north east) {$-p$};
  \path (T) edge[shorten >=4pt] (pole.center);
  \node[boundary dot,below=of T] (B) {}
    edge[bend left]
      node[boundary order,pos=.13,left] {$-a-1$}
      node[boundary order,pos=.87,left] {$a-1$} (T)
    edge[bend right]
      node[boundary order,pos=.13,right] {$-1-b$}
      node[boundary order,pos=.87,right] {$b-1$} (T);
  \node[text height=12pt,below right] (zero) at (B.south east) {$p$};
  \path (B) edge[shorten >=4pt] (zero.center);
\end{tikzpicture}\right],\quad
D_2=\left[
\begin{tikzpicture}[boundary graph]
  \BoundaryLoop
  \BoundaryMarks{T}
\end{tikzpicture}\right],\quad
D_3=\left[
\begin{tikzpicture}[boundary graph]
  \node[circle,draw,inner sep=0pt,minimum size=12pt] (T) {$1$};
  \BoundaryTail
\end{tikzpicture}\right],\quad
D_4=\left[
\begin{tikzpicture}[boundary graph]
  \BoundaryLoop
  \BoundaryTail
\end{tikzpicture}\right],
$}
\ees
\endgroup
\caption{The list of level graphs for the stratum $\mu=(p,-p)$.} \label{cap:LGmm}
\end{figure}

We start the discussion with the list of possible level graphs in \Cref{cap:LGmm}. 
While $D_1$ and $D_2$ (or at least its degeneration~$D_4$) occur in every characteristic, the GRC implies that $D_3$ does not occur $\ldots$ in characteristics different from~$p$! In characteristic~$p$, however, the residue of the lower level differential at the double pole is a multiple of~$p$, hence the GRC holds and $D_3$ does occur (see the remark after \ref{prop:inconvenient}), including its degeneration~$D_4$. We summarize the geometry:
\par
\begin{proposition}
The characteristic~$p$ fibre $\cat{MSD}(p,-p)_{\ol{\FF}_p}$ is the union of two geometrically irreducible closed substacks. The closure of the interior is smooth. The other component has smooth reduced structure isomorphic to $\cat{MSD}(0)_{\ol{\FF}_p}$, supported on $D_3$ and its degeneration $D_4$. It is locally defined by $t^{p-1}=0$ for a level parameter~$t$, hence non-reduced if $p>2$.
\par
The two components meet precisely at the points where the top level (elliptic) curve in $D_3$ is supersingular.
\end{proposition}
\par
\begin{proof}
Since the list of level graphs given in \Cref{cap:LGmm} is exhaustive, and only~$D_3$ has a non-trivial GRC (with $D_4$ being its further codimension one degeneration), we only have to study the component supported on~$D_3$ and the components meeting the smooth locus.
\par
Consider a neighbourhood of a point~$b$ in~$D_3$ (or in~$D_4$). The ambient rubber space is locally $\PP(\cat{Rub}_\mu)_b \cong (\barmoduli[1,2])_b \cong \Spec R$ for $R = {\ol{\FF}_p}[[s,t]]$, where $t$ is the level parameter and $s$ describes deformations of the top level curve. Inside there, $\cat{MSD}(p,-p)_{\ol{\FF}_p}$ is cut out by $I = J + (r)$ where $J$ cuts out $\PP\cat{Rub}_\calL$ and $r$ is the GRC when taken modulo~$J$.
\par
We examine whether the differential can be deformed over $R/t^p$. In the chart $xy = t$ of the node we may suppose that the top level differential is given by $\eta_0 = (1-y^p) A(x) dx$ for some power series~$A(x) = \sum_{i \geq 0}  a_i x^i$, since $(1-y^p)$ is a unit where~$x$ is invertible. The corresponding lower level differential with $\eta_0 = t \eta_{-1}$ is given in the coordinate $z = 1/y$ by 
\bes
\eta_{-1} \= -(1-y^p) A(t/y)y^{-2} dy \= \frac{z^p-1}{z^p} A(tz) dz
\ees 
where we use that $A(tz)$ is a unit, since $t^p=0$, to verify that this differential has indeed the required zeros and poles. This existence of differentials with the required pole and zero order shows that $J \subset (t^p)$. We also observe that $\Res_{z=\infty}(\eta_{-1}) = a_{p-1} t^{p-1}$. This violates the GRC for deformations to order $\geq p$ if $a_{p-1} \neq 0$. It implies the local equation $t^{p-1}=0$ at ordinary points of the $D_3$-component and that the smooth locus does not intersect $D_3$ at the points where the top level elliptic curve is ordinary. Choose a lift $r \in R$ so that $r = t^{p-1}r_0$ for some $r_0 \in R$ with $r_0(s,0) = a_{p-1}$.
\par
This computation also shows that if the top level curve in the $D_3$-graph is supersingular, then we can deform the corresponding stable curve in $\cat{MSD}(p,-p)_{\ol{\FF}_p}$ to a smooth curve. In fact, there we may assume that $\eta_0 = dx$ \'etale locally, which glues to $\eta_{-1} = y^{-2} dy$, and we can thus perform algebraically the plumbing as in \Cref{le:colimit}.
\par
In the interior, i.e., over the locus of smooth curves, $\cat{MSD}(p,-p)_{\ol{\FF}_p}$ is smooth by \ref{cor:smoothCharLarge}, since $M^+ = M^- = p$. We will show that $I=(r) = (t^{p-1}r_0)$. This shows both the smoothness of the closure of the component at the intersection points and the irreducibility of the intersection with the interior, since each irreducible component dominates $(\moduli[1,1])_{\ol{\FF}_p}$ and thus has to intersect every $D_3$-boundary point with supersingular top level curve.
\par
Towards the remaining claim about~$I$, we know already that $(t^{p-1}r_0) \subseteq I \subset (t^{p-1})$ at points of~$D_3$ with supersingular top level. We show that $a_{p-1}$ is in fact the Hasse invariant up to a unit, hence vanishes to order one along~$D_3$. This implies that $(t,r_0)$ is a regular system of parameters at the supersingular curve. Together with the existence of a smoothing, this allows us to conclude $I \subset (t^{p-1}) \cap (r_0) = (t^{p-1}r_0)$. For the claim about the Hasse invariant observe that $a_{p-1}$ is obtained by pairing the holomorphic differential $A(x)dx$ with the Frobenius image $[x^{-p}]$ of the representative $[x^{-1}]$ of a generator of $H^1(E,\calO_E)$. The claim about simple zeros of the Hasse invariant is Igusa's theorem.
\end{proof}

%%%%%%%%%%%%%%%%%%%%%%
\subsection{More level graphs that only exist in positive characteristic}
%%%%%%%%%%%%%%%%%%%%%%

We briefly record the observation that level graphs that exist only in positive characteristic, like~$D_3$ above, are quite common. For example:
\par
\begin{proposition}\label{prop:inconvenient}
A level graph~$\Gamma$ whose only residue condition is imposed at a genus zero vertex with three special points, a zero of order~$a$ and (residueless) poles of orders~$-b_1$ and $-b_2$, and whose other conditions are realizable, has non-empty $(D_\Gamma)_k$ if and only if
\bes
\Char(k) \mid {b_1+b_2-2\choose b_1-1}.
\ees
\end{proposition}
\par
In the special case  $b_2=2$ the condition is that $\Char(k) \mid b_1$, and an example is given by the graph~$D_3$ in \ref{cap:LGmm}. The proof below illustrates how the list of bad primes for a genus zero vertex can be determined explicitly.
\par
\begin{proof} 
Recall from \cite{GendronTaharAb} that in characteristic zero for a genus zero stratum without simple poles $\mu=(a_1,\dots,a_s,-b_1,\dots,-b_t)$, with orders listed in decreasing order, i.e.~$a_i>0,b_i>1$, the image of the residue map does not contain the origin in $\CC^t$ (i.e.~there are no residueless differentials in this stratum) if
$$
 a_1>\left(\sum_{j=1}^t b_j\right)-t-1
$$
(Such a type was nicknamed \emph{inconvenient} in \cite[Def.~6.2]{MUWrealize}).
In the special case $s=1$ and $t=2$ the differential is 
$$
 \omega \=\frac{(z-1)^a}{z^{b_1}}dz
$$
up to a non-zero constant factor. Consequently,
$$
 \Res_{z=0}\omega \=  (-1)^{a-b_1+1} \, {a\choose b_1-1}
$$
and since $a=b_1+b_2-2$ this yields the claim.
\end{proof}
\par 
We can use this argument to produce components of e.g.\ $\cat{MSD}(4,-2)$ in special characteristics that have dimension larger than the closure of the interior. In fact in this example the interior is $3$-dimensional. The $V$-shaped level graph with two holomorphic genus one top level vertices and all markings on the unique bottom level vertex with differential
\be
\eta_{-1} \= \frac{(z-\lambda)^4}{z^2(z-1)^2} dz
\ee
satisfies the GRC in characteristic two for any~$\lambda$, thus forming a $4$-dimensional component of $\cat{MSD}(4,-2)_{\ol{\FF}_2}$. In particular:
\par
\begin{corollary} The moduli space $\cat{MSD}(4,-2)$ is not flat over $\Spec \ZZ$.
  \end{corollary}

%%%%%%%%%%%%%%%%%%%%%%%%%%%%%%%%%%%%%%%%%%%%%%%%%%%%%%
\subsection{Comparison to the Katz-Mazur modular stack} \label{sec:katzmazur}
%%%%%%%%%%%%%%%%%%%%%%%%%%%%%%%%%%%%%%%%%%%%%%%%%%%%%%

Compactifying modular curves with level structure over the integers has a long history. Deligne and Rapoport \cite{DR} developed the theory of generalized elliptic curves with a torsion point, away from primes dividing the torsion order. Katz and Mazur \cite{kama} developed a theory of Drinfeld level structures, which allows one to add bad primes. Conrad \cite{conradellcurves} completed this by providing a modular interpretation even over the cusps at the bad primes.
\par
Our goal in this section is to show that our functor of multiscale differentials is the same as Conrad's for torsion order~$p$. We believe that this claim extends to any torsion order, but leave it to the reader to verify the details. See \cite{Niles} for yet another instance of the same functor, that one from the viewpoint of stable maps.
\par
Recall that a \emph{generalized elliptic curve over~$B$} is a semistable genus one curve $\calE/B$ with a zero section~$O$ and with a commutative group scheme structure on the smooth locus. Over an algebraically closed field, such a curve is either smooth or has a dual graph that is an $m$-gon.
\par
In Conrad's formulation \cite[Definition~2.4.1]{conradellcurves} an \emph{ample Drinfeld $\Gamma_1(p)$ structure} on~$\calE/B$ is a point~$P$ (i.e.~a section of the smooth locus) with $pP=0$, such that the Cartier divisor $D = \sum_{a=0}^{p-1}[aP]$ is a finite locally free subgroup scheme, and such that~$D$ meets all irreducible components of all geometric fibres of~$\calE/B$. Such a point is said to be \emph{of exact order~$p$}. We repeat the warning that in $\Char(k)=p$, even the origin can have Drinfeld exact order~$p$, the point being that~$D$ is still a subgroup scheme then. This definition forces the geometric fibres to be either irreducible or $p$-gons. We let $\calX_1(p)$ be the functor of generalized elliptic curves with an ample Drinfeld $\Gamma_1(p)$ structure.
\par
\begin{thm}\label{thm:KMcomp}
    For every prime $p$, our projectivized functor of multiscale differentials of genus one and type $(p,-p)$ is naturally equivalent to the Katz-Mazur functor. That is, there exists an isomorphism of algebraic stacks
    $$
      \cat{MSD}(p,-p) \, \simeq\, \calX_1(p).
    $$
\end{thm}
\par
Under this isomorphism the component supported on the $D_3$-level graph (and its degeneration~$D_4$) is the locus of points of Drinfeld exact order~$p$ supported at the origin.
\par
\begin{proof} 
We exhibit natural transformations in both directions. Let's start with a pair $(\pi: \calE \to B,P)$. If~$P$ is supported at the origin, blow up the origin to obtain the rational tail. Else, whenever the fibre is a~$p$-gon, contract the components that carry neither~$O$ nor~$P$ to obtain a family of two-pointed stable curves with obvious level graphs among the~$D_i$. Denote the resulting family of curves by $\calX/B$ with $z_1,z_2$ corresponding to $P,O$ respectively.
\par
To obtain the log structure and~$\beta$ we discuss the only interesting case, a neighbourhood~$U$ of the $p$-gon boundary divisor~$D$ on~$\calX_1(p)$. Already before contraction, the neighbourhood $U$ of the $p$-gonal boundary carries a natural divisorial log structure given by
$M_{U} \=\calO_U\cap j_*\calO_{U\setminus D}^{\times} \hookrightarrow\calO_U$ where $j\colon U\setminus D\hookrightarrow U$ is the inclusion. Choose a local equation~$t$ for~$D$ and~$T$ for the preimage in $\Gamma(U,M_{U})$. At the $\nu$-th node~$q_\nu$ of the $p$-gon, choose \'etale locally coordinates with equations $x_\nu y_\nu=w_{\nu}t$ for some units $w_\nu$ on~$U$. In the notation of~\ref{eq:defMnew} the log structure at~$q_\nu$ is
\bes
M_{U,b} \oplus_{\NN} \NN^2   \longrightarrow \calO_{E,q_\nu},
\qquad  [vT^k,r,s] \mapsto \pi^\#(vt^k)x_\nu^r y_\nu^s.
\ees
The point is that in this log structure every edge has length one (times $\tau \coloneqq \ol{T}$).
\par
Suppose that~$P$ lies on the $i$-th component counting from~$O$ (or on the $(p-i)$-th counting the other way round). After contraction, we thus obtain a natural log structure where the edges have lengths~$i$ and $p-i$, respectively. We thus obtain the banana divisor $D_1$ with enhancements $p-i,i$ and put $\beta(v_O) = 0$ and $\beta(v_P) = -\lcm(i,p-i)= -i(p-i)$.
\par
To construct the map~$\varphi$, observe that  $\calL \otimes \calO_{\calX} (-\beta) = \omega_{\calX/B}(pz_2 - pz_1) \otimes \calO_{\calX}(-\beta)$ has multidegree zero on every fibre by construction of~$\beta$, and it is trivial in the relative Picard scheme over the dense locus of the universal base where $\calE/B$ is smooth --- hence it is a pullback from the base.
\par
For the converse direction, start with $(\calX/B, \beta,F, \varphi) \in \cat{MSD}(p,-p)(B)$. To construct the generalized elliptic curve, away from the banana graph, we contract the rational tail (by forgetting $z_1$, stabilizing and then taking~$O$ to be the image of~$z_2$ and $P$ to be the image of ~$z_1$). Near the banana curve we have to inflate the $2$-gon to a $p$-gon. This can be done using the logarithmic modification as in \cite[Section~2.4.3]{Molcho2018The-logarithmic}, after subdividing so that each edge has length one.
\par
We leave it to the reader to construct the group law on the smooth locus of the resulting $p$-gon, to extend its action to the curve, to verify the ample Drinfeld condition, and to check that the two maps are inverse to each other.
\end{proof}
\par

%%%%%%%%%%%%%%
\subsection{The multi-component genus 3 holomorphic stratum $\omoduli[3,2](2,2)$}\label{sec:H22}
%%%%%%%%%%%%%%
For the holomorphic genus two strata, nothing particularly pathological happens. Indeed, the open stratum $\omoduli[2,1](2)_k$ is smooth in any characteristic, including characteristic $p=2$, since any non-constant function whose square belongs to $H^0(X,\calO_X(2z))$ must be of degree one, which is impossible. 
\par
However, for the open stratum $\omoduli[3,2](2,2)$ the interior smoothness obstruction may be non-trivial. More precisely, in characteristic $p=\Char(k)=2$, this open stratum has points where the tangent space has dimension larger than~$N(\mu)=7$ by \Cref{prop:tangentdim}. Namely, this happens at hyperelliptic curves where the two points are exchanged by the hyperelliptic involution, whence the hyperelliptic covering is the non-constant function exhibiting the one excess dimension of the tangent space.
\par

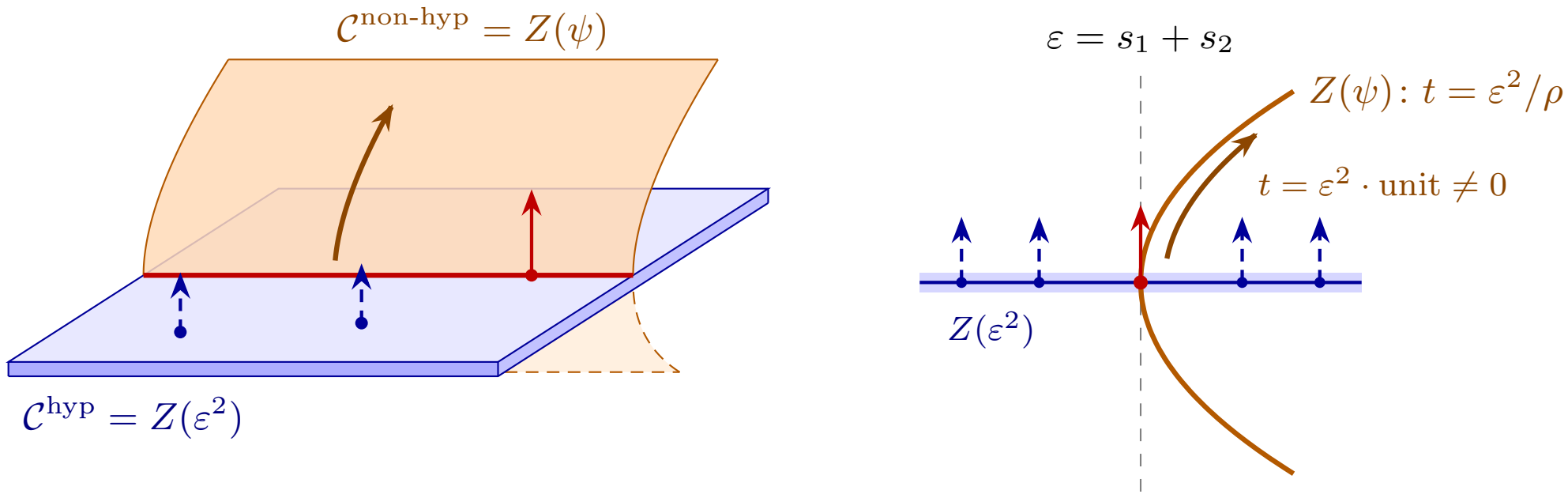
\begin{figure}[ht]
\centering
\begin{tikzpicture}[
  x={(1cm,0cm)}, y={(0.78cm,0.5cm)}, z={(0cm,1cm)},
  >={Stealth[length=2.2mm]}, font=\small]
% ---------------- panel (a): schematic of the germ Y ----------------
\def\A{4.1}   % length along M
\def\B{1.45}  % half-depth of D^hyp in the w-direction
\def\H{0.5}   % shape constant h in w = h eps^2
\def\Eu{1.35} % eps-range of the upper half of D^nh
\def\Ed{1.0}  % eps-range of the lower half of D^nh
\def\T{0.06}  % half-thickness of the slab representing Z(eps^2)
% lower half of D^nh, below D^hyp (mostly hidden)
\fill[orange!12] plot[domain=-\Ed:0,smooth,variable=\e] (0,{\H*\e*\e},\e)
   -- plot[domain=0:-\Ed,smooth,variable=\e] (\A,{\H*\e*\e},\e) -- cycle;
\draw[orange!70!black,densely dashed] plot[domain=-\Ed:0,smooth,variable=\e] (0,{\H*\e*\e},\e);
\draw[orange!70!black,densely dashed] plot[domain=-\Ed:0,smooth,variable=\e] (\A,{\H*\e*\e},\e);
\draw[orange!70!black,densely dashed] (0,{\H*\Ed*\Ed},-\Ed) -- (\A,{\H*\Ed*\Ed},-\Ed);
% D^hyp with its infinitesimal thickening: a thin slab
\fill[blue!32] (0,-\B,-\T) -- (\A,-\B,-\T) -- (\A,-\B,\T) -- (0,-\B,\T) -- cycle;
\fill[blue!24] (\A,-\B,-\T) -- (\A,\B,-\T) -- (\A,\B,\T) -- (\A,-\B,\T) -- cycle;
\fill[blue!9] (0,-\B,\T) -- (\A,-\B,\T) -- (\A,\B,\T) -- (0,\B,\T) -- cycle;
\draw[blue!60!black] (0,-\B,\T) -- (\A,-\B,\T) -- (\A,\B,\T) -- (0,\B,\T) -- cycle;
\draw[blue!60!black] (0,-\B,-\T) -- (\A,-\B,-\T) -- (\A,\B,-\T);
\draw[blue!60!black] (0,-\B,-\T) -- (0,-\B,\T);
\draw[blue!60!black] (\A,-\B,-\T) -- (\A,-\B,\T);
\draw[blue!60!black] (\A,\B,-\T) -- (\A,\B,\T);
% upper half of D^nh
\fill[orange!28,opacity=0.85] plot[domain=0:\Eu,smooth,variable=\e] (0,{\H*\e*\e},{\e+\T})
   -- plot[domain=\Eu:0,smooth,variable=\e] (\A,{\H*\e*\e},{\e+\T}) -- cycle;
\draw[orange!70!black] plot[domain=0:\Eu,smooth,variable=\e] (0,{\H*\e*\e},{\e+\T});
\draw[orange!70!black] plot[domain=0:\Eu,smooth,variable=\e] (\A,{\H*\e*\e},{\e+\T});
\draw[orange!70!black] (0,{\H*\Eu*\Eu},{\Eu+\T}) -- (\A,{\H*\Eu*\Eu},{\Eu+\T});
% meeting locus M
\draw[red!75!black,very thick] (0,0,\T) -- (\A,0,\T);
\node[red!70!black,anchor=east,inner sep=2pt] at (0,0,\T) {$$};
% the direction out of the hyperelliptic locus, along D^nh
\draw[->,orange!55!black,very thick] plot[domain=0.12:1.12,smooth,variable=\e] (1.6,{\H*\e*\e},{\e+\T});
% d/d eps at a point of M: tangent to D^nh
\fill[red!75!black] (3.25,0,\T) circle (1.5pt);
\draw[->,red!75!black,thick] (3.25,0,\T) -- (3.25,0,0.78);
% d/d eps at general points of D^hyp: first-order directions only
\foreach \p in {(1.05,-0.95,\T),(2.45,-0.8,\T)} {
  \fill[blue!60!black] \p circle (1.5pt);
  \draw[->,blue!60!black,thick,densely dashed] \p -- ++(0,0,0.5); }
% labels
\node[blue!50!black,anchor=north west] at (0,-\B,-0.1)
   {$\calC^{\mathrm{hyp}}=Z(\varepsilon^2)$};
\node[orange!55!black,anchor=south,inner sep=2pt] at ({\A/2},{\H*\Eu*\Eu},{\Eu+\T}) {$\calC^{\nh} =Z(\psi)$};
% coordinate triad
%\begin{scope}[shift={(-0.3,-1.45,-1.85)}]
%\draw[->,gray] (0,0,0) -- (0.65,0,0) node[right,black,inner sep=1pt] {$m$};
%\draw[->,gray] (0,0,0) -- (0,0.65,0) node[above right,black,inner sep=0pt] {$w$};
%\draw[->,gray] (0,0,0) -- (0,0,0.65) node[above,black,inner sep=1pt] {$\varepsilon$};
%\end{scope}
%\node at (2.3,0,-2.25) {(a)};
% ---------------- panel (b): slice transverse to M ----------------
\begin{scope}[shift={(8.35,0,0)},x={(1cm,0cm)},y={(0cm,1cm)}]
\def\W{1.85}
\fill[blue!16] (-\W,-0.08) rectangle (\W,0.08);
\draw[blue!60!black,thick] (-\W,0) -- (\W,0) node[right,black] {$$};
\draw[gray,dashed] (0,-1.75) -- (0,1.8) node[above,black] {$\varepsilon=s_1+s_2$};
\draw[orange!70!black,very thick,domain=-1.6:1.6,smooth,variable=\e] plot ({\H*\e*\e},{\e});
\draw[->,orange!55!black,very thick,domain=0.2:1.25,smooth,variable=\e] plot ({\H*\e*\e+0.2},{\e});
\foreach \x in {-1.5,-0.85,0.85,1.5} {
  \fill[blue!60!black] (\x,0) circle (1.3pt);
  \draw[->,blue!60!black,thick,densely dashed] (\x,0) -- (\x,0.55); }
\fill[red!75!black] (0,0) circle (1.7pt);
\draw[->,red!75!black,thick] (0,0) -- (0,0.65);
\node[orange!55!black,anchor=west] at ({\H*1.6*1.6},1.6) {$Z(\psi)\colon t = \varepsilon^2/\rho$};
\node[orange!55!black,anchor=west,font=\footnotesize] at (0.86,0.82) {$t=\varepsilon^2\cdot\text{unit}\neq0$};
\node[blue!50!black,anchor=north,font=\footnotesize] at (-1.25,-0.12) {$Z(\varepsilon^2)$};
\node[red!70!black,anchor=north east,font=\footnotesize,inner sep=1pt] at (-0.06,-0.1) {$$};
%\node at (0,-2.25) {(b)};
\end{scope}
\end{tikzpicture}
\caption{Schematic picture of $\PP\omoduli[3,2](2,2) = Z(\varepsilon^2\psi)$ near the hyperelliptic component in characteristic $2$.}
\label{fig:stratum22}
\end{figure}

\par
Recall moreover, that in characteristic zero the two components of  $\omoduli[3,2](2,2)$ can be distinguished either by considering the parity of the spin structure, or by checking which has a hyperelliptic generic member. Only one of these methods works in characteristic two, though there are still two irreducible components. We explain this, along with some geometry of the non-smooth locus, as depicted in \Cref{fig:stratum22}.
\par
Recall that there is the stack of theta characteristics~$\pi: \calS_g \to \moduli[g]$. Outside of characteristic two, this space has two connected components, given by the odd and even parity of the characteristic, and we let $\calS_g^-$ and $\calS_g^+$ be the schematic closures of these two components. We summarize results of Stöhr-Voloch \cite{SV} and Ekedahl \cite{eke}, as completed in Pacini-Testa \cite{pate}. Namely, in characteristic two one needs a different invariant to distinguish components. If $X/\ol{\FF}_2$ is a genus three curve and $F$ denotes the relative Frobenius, then $F_* \calO_X/\calO_{X^{(2)}}$ is a theta characteristic on~$X^{(2)}$, the \emph{canonical} one, while all other theta characteristics are called \emph{non-canonical}.
\par
\begin{proposition} The characteristic two fibre of~$\calS_g$ has two irreducible components, the component of canonical theta characteristics $\calS_g^c$ and the component of non-canonical theta characteristics $\calS_g^{nc}$.
\par
The even spin fibre $(\calS_g^+)_{\ol{\FF}_2}$ is set-theoretically the full fibre $(\calS_g)_{\ol{\FF}_2}$, while the odd spin fibre $(\calS_g^-)_{\ol{\FF}_2}$ agrees set-theoretically with the non-canonical component $\calS_g^{nc}$.
\end{proposition}
\par
An element $(X,\bfz,\eta)$ of $\omoduli[3,2](2,2)$ naturally determines an \emph{effective} theta characteristic $L\coloneqq \calO_X(z_1+z_2)$. \cite{SV} and \cite{pate} also show:
\par
\begin{proposition} In characteristic two a theta characteristic on an ordinary curve is effective if and only if it is non-canonical. (On a non-ordinary curve the canonical theta characteristic is effective as well.)
\par
In particular the effective theta characteristics over $\bar{\FF}_2$ form just one irreducible component, set-theoretically equal to $(\calS_g^-)_{\ol{\FF}_2}$.
\end{proposition}
\par
The invariant that distinguishes components is thus hyperellipticity. If $X$ is non-hyperelliptic, then it has only finitely many theta characteristics $L$, and each effective one has a unique section up to scale by Clifford's theorem. If $X$ is hyperelliptic (and the locus of hyperelliptic genus three curves has dimension~$5$), then the only degree~$2$ line bundle~$L$ with a positive-dimensional space of sections is the hyperelliptic pencil.
\par
\begin{proposition}
The stratum $\omoduli[3,2](2,2)_{\ol{\FF}_2}$ has two irreducible components and is {\em connected}. One of the irreducible components dominates $(\moduli[3])_{\ol{\FF}_2}$, and is called the (generically) nonhyperelliptic component $\calC^{\nh}$. The other irreducible component  $\calC^{\hyp}$ parametrizes hyperelliptic curves and is everywhere non-reduced. The two components meet along the locus of hyperelliptic curves with two zeros exchanged by the hyperelliptic involution and for which the line spanned by the differential is invariant under the Cartier operator, i.e. $\varepsilon = \psi = 0$ in the coordinates in the proof.
\end{proposition}
\par
\begin{proof} Genus~$3$ curves near a hyperelliptic curve $C_0$ can be written
as complete intersections of type $(2,4)$ in $\PP(1,1,1,2)$, i.e., in coordinates $(x,y,z,\xi)$, with $\xi$ of weight $2$, as
\begin{equation}\label{eq:CImodel}
  X_t:\qquad t\,\xi \=Q(x,y,z)\= xz+y^2,\qquad
  \xi^2+\beta(x,y,z)\,\xi+\gamma(x,y,z)\=0.
\end{equation}
The abelian differentials on~$X_t$ are given as the intersection points with a line $\ell: c_1x + c_2 y + z = 0$. We will parametrize the quadric~$Q$ by $s\mapsto (1,s,s^2)$ and abuse notation in parametrizations like $\beta(s) = \beta(1,s,s^2)$.
\par
We first exhibit the non-reduced structure near a general hyperelliptic curve $X_0 \= (t_0=0,\beta_0,\gamma_0)$. Choose a 5-dimensional subspace $\Sigma$ in the 21-dimensional space of $(\beta,\gamma)$ that together with $t$ gives an \'etale chart of~$\moduli[3]$ near~$X_0$. Let $s_0$ be the quadric coordinate of the two double zeros of $\eta_0$. I.e., the tangent line to the quadric is $\ell_0: s_0^2x + z=0$ and deformations are tangent lines~$\ell_{c1,c2}$ with $(c_1,c_2)$ near $(s_0^2,0)$. Let $\Xi_i(s)$ for $i=1,2$ be the two solutions of~\ref{eq:CImodel}  near~$s_0$. Then~$\ell_{c1,c2}$ has contact order two at the points $(s_i,\Xi_i(s_i))$ if and only if
\bes
E_i \,:=\, c_1+c_2s_i+s_i^2+t\,\Xi_i(s_i)\=0, \qquad  \wt{E}_i \,:=\, c_2+t\,\Xi_i'(s_i)\=0\,.
\ees
Consequently, the projectivized stratum is cut out by these four equations (for $i=1,2$) in the $10$-dimensional space with parameters $(\Sigma,t,c_1,c_2,s_1,s_2)$. We let
\bes
\varepsilon \coloneqq s_1+s_2, \quad \rho \coloneqq\Xi_1(s_1)+\Xi_2(s_2)+\varepsilon\,\Xi_1'(s_1), \quad \psi\coloneqq\Xi_1'(s_1)+\Xi_2'(s_2).
\ees
Then using that $E_1+ \varepsilon \wt{E}_1 = \varepsilon^2+t\rho$ if $E_2=0$, and that $\wt{E}_1 + \wt{E}_2 = t\psi$, we find that the defining equations are equivalent to
\bes
E_1 \= \wt{E}_1 \= \varepsilon^2+t\rho \= t\psi \= 0\,.
\ees
Since the zeros are distinct, $\rho \neq 0$ at the given point. By the implicit function theorem the first three vanishing conditions can be solved for~$c_1$, $c_2$ and~$t = \varepsilon^2/\rho$. In the resulting smooth $7$-dimensional space locally the projectivized stratum is given by the equations
\be
\PP\omoduli[3,2](2,2)_{\ol{\FF}_2} \= Z(t\psi) \= Z(\varepsilon^2 \psi)
\ee
as indicated in \Cref{fig:stratum22}.
\end{proof}
\par %\sam{confused by this paragraph below}
Informally the condition $\varepsilon = 0$ means that the zeros sit on the same vertical line of the $(y,\xi)$-plane of the surface $t\xi = Q$. While $t=0$ any first order deformation preserves the double zero condition at  $\varepsilon = 0$. In the other direction, the condition $\psi=0$ characterizing the nonhyperelliptic component translates geometrically into the requirement that the curve has parallel tangent lines on this surface.
\par

%%%%%%%%%%%%%%
\subsection{One further example}\label{sec:furtherexample}
%%%%%%%%%%%%%%
In this section we give one further example of pathological behaviour of strata in characteristic 2, to demonstrate that this can happen also for the nonhyperelliptic components. This is the genus 5 stratum $\omoduli[5,2](4,4)$. 

Recall that in characteristic zero this stratum has three disjoint smooth irreducible components (which are thus its connected components): the hyperelliptic component and the two nonhyperelliptic components distinguished by the parity of the theta characteristic. It turns out that in characteristic 2 the theta characteristic $L=\calO_X(2z_1+2z_2)$ generically has three sections ($h^0(L)=3$) on the hyperelliptic component $\omoduli[5,2]^{h}(4,4)_{\ol{\FF}_2}$, which is thus generically non-reduced, similarly to the case of $\omoduli[3,2]^h(2,2)_{\ol{\FF}_2}$. 

On the ``odd'' nonhyperelliptic component $\omoduli[5,2]^{-}(4,4)_{\ol{\FF}_2}$ in characteristic 2 generically $h^0(L)=1$, and thus this irreducible component is generically reduced. However, on the ``even'' nonhyperelliptic component $\omoduli[5,2]^{+}(4,4)_{\ol{\FF}_2}$ in characteristic 2 generically $h^0(L)=2$,
%(recall that on it generically $h^0(L)=0$ over the complex numbers),
and thus $\omoduli[5]^{+}(4,4)_{\ol{\FF}_2}$ is also generically non-reduced. Moreover, a general curve in each of these three components is ordinary, and furthermore the component $\omoduli[5,2]^{+}(4,4)_{\ol{\FF}_2}$ intersects the other two components at the loci whose generic point sits over an ordinary curve --- so in particular the locus of curves in the total stratum $\omoduli[5,2](4,4)_{\ol{\FF}_2}$ where the underlying curve is ordinary is itself connected.

%%%%%%%%%%%%%%%%%%%%%%%%%%%%%%%%

\printbibliography
\end{document}